\documentclass{article}
\usepackage[utf8]{inputenc}
\usepackage{amsmath,amsfonts,amssymb,amsthm,mathrsfs,mathtools,enumitem}

\IfFileExists{libertine.sty}{%
  \IfFileExists{libertinust1math.sty}{\usepackage{libertine,libertinust1math}}{}%
}{}
\usepackage{tikz}
\usepackage{xcolor}
\usepackage{hyperref}
\hypersetup{
    colorlinks=true,
    linkcolor={black},
    citecolor={black},
    urlcolor={black},
    pdfauthor={Ionuț Chifan, Zachary Flood, Yuhei Suzuki},
    pdftitle={W*-superrigidity of mapping class groups of closed surfaces and central quotients of pure and full braid groups}
}

\newif\ifshowchanges
\showchangestrue
\newcommand{\markadditions}{%
  \ifshowchanges\color{black}\hypersetup{allcolors=black}\fi}
\newcommand{\added}[1]{{\markadditions #1}}
\newcommand{\clarification}[1]{{%
  \ifshowchanges\color{black}\hypersetup{allcolors=black}\fi #1}}
\newenvironment{additions}{\par\markadditions}{\par}
\newcommand{\PMod}{\operatorname{PMod}}
\newcommand{\Modpm}{\operatorname{Mod}^{\pm}}
\newcommand{\two}{\CC_2}

\numberwithin{equation}{section}
\theoremstyle{plain}
\newtheorem{maintheorem}{Theorem}

\newtheorem{theorem}{Theorem}[section]
\newtheorem{lemma}[theorem]{Lemma}
\newtheorem{proposition}[theorem]{Proposition}
\newtheorem{corollary}[theorem]{Corollary}
\newcounter{stepclaim}

\theoremstyle{definition}

\theoremstyle{remark}

\newcommand{\stepheading}[2]{{\bfseries Step~#1} (#2).}
\makeatletter
\newenvironment{mainstep}[1]{%
  \par\medskip\noindent
  \refstepcounter{stepclaim}%
  \def\@currentlabelname{#1}%
  \label{stage:\thestepclaim}%
  \addcontentsline{toc}{subsection}{Step \thestepclaim\space (#1)}%
  \stepheading{\thestepclaim}{#1}\enspace\ignorespaces
}{\par}
\makeatother

\newenvironment{stepproof}{%
  \begin{proof}[Proof of Step~\thestepclaim]%
}{\end{proof}}

\newcommand{\fitdisplay}[3][]{%
  \begingroup
  \sbox{0}{$\displaystyle #2#1#3$}%
  \ifdim\wd0>\linewidth\relax
    \begin{gathered}#2\\#3\end{gathered}%
  \else
    #2#1#3%
  \fi
  \endgroup}

\newcommand{\FC}{\operatorname{FC}}
\newcommand{\supp}{\operatorname{supp}}
\newcommand{\id}{\mathrm{id}}
\newcommand{\step}[1]{\par\smallskip\noindent\textit{#1.}\enspace}
\newcommand{\M}{\mathcal M}
\newcommand{\N}{\mathcal N}
\newcommand{\B}{\mathcal B}
\newcommand{\A}{\mathcal A}
\newcommand{\Q}{\mathcal Q}
\newcommand{\PP}{\mathcal P}

\newcommand{\CC}{\mathcal C}
\newcommand{\HH}{\mathcal H}

\newcommand{\vN}{\mathrm L}
\newcommand{\bt}{\mathbin{\overline\otimes}}
\newcommand{\Mod}{\operatorname{Mod}}
\newcommand{\Stab}{\operatorname{Stab}}
\newcommand{\Tr}{\operatorname{Tr}}
\newcommand{\Ran}{\operatorname{Ran}}
\newcommand{\Ad}{\operatorname{Ad}}
\newcommand{\U}{\mathscr U}
\newcommand{\Om}{\omega}
\newcommand{\C}{\mathbb C}
\newcommand{\Z}{\mathbb Z}
\newcommand{\T}{\mathbb T}
\newcommand{\arx}[1]{\href{https://arxiv.org/abs/#1}{arXiv:#1}}

\newcommand{\outlineitem}[2]{\par\bigskip\noindent
  \hyperref[stage:#1]{\stepheading{#1}{#2}}\enspace}

\title{$W^*$-superrigidity of mapping class groups of closed surfaces
\added{and central quotients of braid groups}}
\author{Ionuț Chifan\thanks{The first author was partially supported by NSF grants
DMS-2154637 and DMS-2452247.}\qquad
Zachary Flood\thanks{The second author was partially supported by NSF grant DMS-2452247 and the Erwin and Peggy Kleinfeld Graduate Fellowship.} \qquad
Yuhei Suzuki\thanks{ The third author was partially supported by JSPS KAKENHI Grant-in-Aid for Scientific Research
(C) 26K06820 and the Distinguished Researcher Grant of Hokkaido University.}}
\date{}

\begin{document}
\maketitle
\vspace{-2.3em}

\begin{abstract}
\noindent Let $S$ be a closed orientable surface of genus at least three.
We show that the mapping class group $\Mod(S)$ is $W^*$-superrigid.
More precisely, for any countable group $\Lambda$, every
$*$-isomorphism $\vN(\Mod(S))\to\vN(\Lambda)$ is induced, up to
unitary conjugacy, by a group isomorphism $\Mod(S)\to\Lambda$.
\added{We also show that the quotients of the pure braid group $P_n$
and the full braid group $B_n$ by their respective centers are
$W^*$-superrigid for $n\geqslant5$.}
Our proof combines techniques from Popa's deformation/rigidity
theory with geometric properties of the \added{corresponding curve complexes}.

\end{abstract}

\section{Introduction}

Following Murray and von Neumann \cite{MvN36,MvN43}, to every
countable discrete group $\Gamma$ one associates a finite von
Neumann algebra $\vN(\Gamma)$. Namely, if we let the complex group
algebra $\C[\Gamma]$ act by left convolution on $\ell^2(\Gamma)$,
then $\vN(\Gamma)$ is its weak operator closure. One of the main
problems in the theory of operator algebras is to classify group
von Neumann algebras and, in particular, to understand how much of
the algebraic structure of $\Gamma$ can be recovered from
$\vN(\Gamma)$. This problem has been studied most extensively when
$\vN(\Gamma)$ is a $\mathrm{II}_1$ factor. For an infinite group
$\Gamma$, this amounts to requiring that $\Gamma$ be icc, i.e.,
that every nontrivial element of $\Gamma$ have infinite conjugacy
class. In the amenable case, Connes' classification of injective
factors \cite{Co76} settles this problem completely, as all countable
amenable icc groups give rise to the hyperfinite $\mathrm{II}_1$ factor.

In the nonamenable case, much of the progress on this problem over
the past two decades is due to Popa's deformation/rigidity theory
\cite{Po07}. We highlight here two results concerning wreath products
and refer the reader to the surveys \cite{Va10a,Io12,Io17} for a
more detailed account of these developments. In \cite{Po,Po04},
Popa showed that for any two icc groups $\Gamma$ and $\Lambda$ with
Kazhdan's property~(T), we have
\[
 \vN\big((\Z/2\Z)\wr\Gamma\big)\cong
 \vN\big((\Z/2\Z)\wr\Lambda\big)
 \quad\Longleftrightarrow\quad \Gamma\cong\Lambda.
\]
More recently, in their study of embeddings of $\mathrm{II}_1$
factors, Popa and Vaes \cite{PV21} associated to every countably
infinite group $\Gamma$ an icc generalized wreath product $H_\Gamma$
so that, for any two such groups $\Gamma$ and $\Lambda$,
$\vN(H_\Gamma)$ embeds into $\vN(H_\Lambda)$ if and only if
$\Gamma$ embeds into $\Lambda$.

In both results one assumes a priori that the two group von Neumann
algebras arise from a prescribed class of groups. It is therefore
natural to ask for which groups $\Gamma$ one can recover $\Gamma$
from $\vN(\Gamma)$ without imposing any restrictions on the other
group. More precisely, a countable group $\Gamma$ is called
\emph{$W^*$-superrigid} if $\vN(\Gamma)\cong\vN(\Lambda)$ implies
$\Gamma\cong\Lambda$ for every countable group $\Lambda$. Ioana,
Popa and Vaes \cite{IPV} discovered the first examples of
$W^*$-superrigid groups among generalized wreath products.
Subsequently, several other classes of $W^*$-superrigid groups
were found in \cite{BV,Be,CI,CDD,Dr20b,CDDco}.

Of particular interest in this context is the longstanding rigidity
conjecture of Connes \cite{Co82}. In view of a result of Connes and
Jones \cite{CJ85}, this conjecture amounts to the assertion that
every icc group with property~(T) is $W^*$-superrigid. The first
examples of $W^*$-superrigid groups with property~(T) were obtained
in \cite{CIOS}. Using a new class
of groups, called \emph{wreath-like products}, the authors
constructed $2^{\aleph_0}$ pairwise nonisomorphic such groups.

More recently, by studying central extensions of wreath-like
products, in \cite{CFQOT}
were obtained the first examples of $W^*$-superrigid groups with
property~(T) and infinite center. In fact, for every $n\geqslant1$
they constructed such a group $\Gamma$ with center isomorphic to
$\Z^n$ for which every $*$-isomorphism $\vN(\Gamma)\to\vN(\Lambda)$,
with $\Lambda$ an arbitrary countable group, is induced, up to
unitary conjugacy, by a group isomorphism $\Gamma\to\Lambda$.
Independently and at about the same time, Donvil and Vaes \cite{DV}
constructed $W^*$-superrigid groups with infinite center and without
property~(T) as central extensions of left--right wreath products.

In August 2026, Connes' rigidity conjecture was disproved in two
independent works. An AI model developed by OpenAI
\cite[Chapter~4, Theorem~1.2]{OAI} produced an infinite family of
pairwise nonisomorphic icc groups with property~(T) whose group
von Neumann algebras are all isomorphic. With the aid of AI, Zhou
\cite[Theorem~A]{Zho} gave a different construction of a pair
of such groups. These counterexamples make it all the
more interesting to determine which icc groups with property~(T)
are $W^*$-superrigid.

Our first result establishes the following strong form of
$W^*$-superrigidity for mapping class groups of closed surfaces.
We consider only orientation-preserving mapping classes.

\begin{maintheorem}\label{thm:main}
Let $\Gamma=\Mod(S_g)$, where $S_g$ is a closed connected orientable
surface of genus $g\geqslant3$. Let $\Lambda$ be a countable group
and let $\theta:\vN(\Gamma)\to\vN(\Lambda)$ be a $*$-isomorphism.
Then there exist a group isomorphism $\delta:\Gamma\to\Lambda$ and
a unitary $w\in\vN(\Lambda)$ such that
\begin{equation*}
 \theta(u_h)=w\lambda_{\delta(h)}w^*,\, \text{ for all }\, h\in\Gamma.
\end{equation*}
\end{maintheorem}

Our proof of Theorem~\ref{thm:main} does not use property~(T).
In a recent preprint, Yang \cite[Theorem~A]{Y26} claims that
$\Mod(S_g)$ has Kazhdan's property~(T) for every $g\geqslant5$.
If Yang's claim is confirmed, Theorem~\ref{thm:main} will thus
provide new instances of Connes' rigidity conjecture in all these
genera.

We next turn to the case of punctured spheres. Let $B_n$ be the
braid group on $n$ strands and let $P_n$ be its pure braid subgroup.
Recall that for $n\geqslant3$ the groups $P_n$ and $B_n$ have the
same center, generated by the full twist. Capping the boundary of
the $n$-punctured disk by a disk with a marked point $p_\infty$
gives the identifications
\[
 P_n/\mathcal Z(P_n)\cong\PMod(S_{0,n+1}),\qquad
 B_n/\mathcal Z(B_n)\cong\Stab_{\Mod(S_{0,n+1})}(p_\infty).
\]
Here $\PMod(S_{0,n+1})$ denotes the subgroup of $\Mod(S_{0,n+1})$
consisting of mapping classes that fix each puncture. See
\cite[Section~9.2]{FM} and \cite[Section~2]{LM}.

In \cite[Theorem~A]{CIK}, the authors showed that for
$n\geqslant4$ every free ergodic probability measure preserving
(p.m.p.) action of either of these central quotients is stably
$W^*$-superrigid. More recently, the first author
\cite[Corollary~F]{Ch} obtained the same conclusion for $\Mod(S_g)$
and its finite-index subgroups, as well as for the Torelli group
and the Johnson kernel, for every $g\geqslant3$. In both results,
the associated group measure space $\mathrm{II}_1$ factor determines
the action, among all free ergodic p.m.p.\ actions of countable
groups, up to stable conjugacy. If the action is aperiodic, one
obtains conjugacy. For two free ergodic p.m.p.\ actions of
$\Mod(S_g)$, the first author further showed that the crossed
products are isomorphic if and only if the actions are conjugate,
without any aperiodicity assumption.

We now show that for $n\geqslant5$ the central quotients of $P_n$
and $B_n$ are themselves $W^*$-superrigid.

\begin{maintheorem}\label{thm:braid}\label{thm:full-braid}
Let $n\geqslant5$ and let $\Gamma$ be either $P_n/\mathcal Z(P_n)$
or $B_n/\mathcal Z(B_n)$. Let $\Lambda$ be a countable group and
let $\theta:\vN(\Gamma)\to\vN(\Lambda)$ be a $*$-isomorphism.
Then there exist a group isomorphism $\delta:\Gamma\to\Lambda$,
a character $\chi:\Gamma\to\T$ and a unitary $w\in\vN(\Lambda)$
such that
\begin{equation*}
 \theta(u_h)=\chi(h)w\lambda_{\delta(h)}w^*,\,
 \text{ for all }\, h\in\Gamma.
\end{equation*}
\end{maintheorem}

Our approach is inspired by Kida's work on orbit and measure
equivalence rigidity of mapping class groups \cite{KiOE,KiME}.
Given a measure equivalence coupling $\Omega$ of $\Mod(S_g)$ with
itself, where $g\geqslant3$, Kida constructs an equivariant
measurable map $\Phi$ from $\Omega$ into the automorphism group
of the curve complex. Adapting an idea of Ivanov
\cite[Section~8.5]{Iv}, he uses amenability and normality to
recognize the subgroupoids associated with Dehn twists. In this
way he recovers the vertices of the curve complex and then shows
that the resulting correspondence preserves disjointness in both
directions. For our purposes it is useful to consider the sets
$E_{a,b}=\{x\in\Omega\mid\Phi(x)b=a\}$. For fixed $a$ or fixed $b$,
these sets partition $\Omega$ up to null sets.

Starting with an identification $\M=\vN(\Gamma)=\vN(\Lambda)$,
we construct projections $q_{a,b}$ which play the role of the
characteristic functions of the sets $E_{a,b}$. Since Dehn twists
have nonamenable centralizers, we can apply relative solidity
\cite[Corollary~5.17]{Ch} to the images of the twist algebras
$\A_a=\vN(\langle T_a\rangle)$ under the comultiplication
associated with $\Lambda$. Using Fourier coefficients and
ultrapowers, we then find, for each curve $a$, infinite abelian
subgroups $C\leqslant\Lambda$ such that a corner of $\vN(C)$ embeds
into $\A_a$ inside $\M$ in the sense of Popa. The key point is
that we need not single out one such subgroup for each curve.
We construct $q_{a,b}$ by pairing intertwiners for $\A_a$ and
$\A_b$ over the \emph{same} subgroup $C$, allowing $C$ to vary.
We recover disjointness of curves from the orthogonality relations
among these projections and use filling pairs to show that each
row and each column of $(q_{a,b})$ forms a partition of unity.
Matching several curves simultaneously presents a further
difficulty since the projections need not commute a priori.
We use the Farey graph to establish the commutation relations
needed for a Humphries system
\added{on a closed surface and for a cycle of arcs together with
one diagonal on a punctured sphere}. This leads to the uniform
lower bound on the height required by \cite[Theorem~3.1]{IPV}.

\noindent{\bf Acknowledgements.}

\noindent{\bf AI Use.} The authors used Claude and ChatGPT to explore various proof
strategies and to assist in the development of some of the
mathematical methods and arguments presented in this paper.
ChatGPT was also used to help check details of the proofs,
edit the manuscript, improve the exposition and assist with
\LaTeX{} typesetting. The authors take full responsibility for
the mathematical content, correctness and final presentation
of the paper.

\subsection*{Structure of the proof of Theorem~\ref{thm:main}}
\addcontentsline{toc}{subsection}{Structure of the proof of Theorem~\ref{thm:main}}

Using $\theta$, we identify $\M=\vN(\Gamma)=\vN(\Lambda)$ and let
$v_t=\theta^{-1}(\lambda_t)$ for $t\in\Lambda$. Set $\N=\M\bt\M$
and $\mathcal D=\Delta(\M)$, where $\Delta(v_t)=v_t\otimes v_t$.
Our goal is to show that
\begin{equation*}
 \inf_{h\in\Gamma}h_\Lambda(u_h)>0,\qquad
 h_\Lambda(u_h)=\max_{t\in\Lambda}|\tau(v_t^*u_h)|.
\end{equation*}
For each curve $a$ set $D_a=\langle T_a\rangle$, $G_a=\Stab_\Gamma(a)$,
$\A_a=\vN(D_a)$ and $\Q_a=\vN(G_a)$, where $T_a$ is the Dehn twist about $a$.

\outlineitem{1}{Intertwining into a curve stabilizer}
Since $\A_d\subset\mathcal Z(\Q_d)$, the relative commutant of
$\Delta(\A_d)$ contains the nonamenable algebra $\Delta(\Q_d)$.
By relative solidity, the tensor flip and conjugacy of nonseparating
twists, there exists a curve $a$ such that
\begin{equation*}
 \Delta(\A_d)\prec_\N\Q_a\bt\M,\, \text{ for all nonseparating curves }\, d.
\end{equation*}

\outlineitem{2}{Passing to two stabilizers}
Let $z_d=z_{G_a}(\Delta(\A_d))$ be the support of the intertwining in Step~1.
If the translates of $z_d$ over $\Gamma/G_a$ were pairwise orthogonal
for every $d$, each $z_d$ would have finite trace. Commutation of
twists about disjoint curves would give $z_d=z_e$ for disjoint $d,e$.
By connectedness, the common projection would yield
$\Delta(\M)\prec_\N\Q_a\bt\M$, contradicting $[\Gamma:G_a]=\infty$.
Thus two translates overlap. Intersecting stabilizers and passing to
a finite-index subgroup gives $b\ne a$ disjoint from $a$ such that
$\Delta(\A_d)\prec_\N\vN(G_a\cap G_b)\bt\M$ for all nonseparating $d$.

\outlineitem{3}{Concentration of Fourier coefficients}
Since $\Delta(v_t)=v_t\otimes v_t$, orthogonality in the second
tensor factor and Popa's intertwining criterion give
\begin{equation*}
 \limsup_{t\to\infty}\|{\mathbb E}_{\vN(G_a\cap G_b)}(v_t)\|_2>0.
\end{equation*}

\outlineitem{4}{Isolating a twist}
We choose a multicurve of maximal size subject to the above inequality
for its stabilizer, requiring a nonseparating member whenever possible.
An ultrapower argument preserves the inequality for suitable intersections
of conjugates. This rules out the case where all members are separating.
Moving curves to fill the complement of a nonseparating member $d$
leaves only $D_d$ up to finite index. By conjugacy,
\begin{equation*}
 \limsup_{t\to\infty}\|{\mathbb E}_{\A_d}(v_t)\|_2>0,\,
 \text{ for all nonseparating curves }\, d.
\end{equation*}

\outlineitem{5}{Composing conditional expectations}
Fix any curve $d$ and a nonzero projection $p\in\Q_d'\cap\M$.
Choose a filling pair of nonseparating curves in each component of
$S_g\setminus d$. Let $a_1,\ldots,a_m$ be these curves and
$J=\bigcap_i G_{a_i}$. Then $D_d\leqslant J$ and $[J:D_d]<\infty$.
Let $\PP\subset\M^\Om$ be the algebra generated by all $(v_{s_n})_\Om$.
By Step~4 we can choose $X_i\in\U(\A_{a_i}^\Om)$ with
${\mathbb E}_\M(X_i)=0$ and $Y_i={\mathbb E}_\PP(X_i)\ne0$.
By Corollary~\ref{lem:weak} and Theorem~\ref{thm:weakmixing},
\begin{equation*}
 {\mathbb E}_\M(X_i^*zX_i)={\mathbb E}_{\Q_{a_i}}(z),\qquad
 {\mathbb E}_\M(X_i^*zY_i)={\mathbb E}_{\Q_{a_i}}(z)b_i,
 \qquad 0\ne b_i\in\A_{a_i}^+.
\end{equation*}
The first maps compose to ${\mathbb E}_{\vN(J)}$. For each filling
pair $(a_i,a_j)$ we have ${\mathbb E}_{\Q_{a_j}}(b_i)=\tau(b_i)1$.
Thus the mixed maps, composed and evaluated at $1$, pair with $p$
to give $\tau(p)\prod_i\tau(b_i)>0$. By separate normality we can
replace the $Y_i$ by sequences of group unitaries keeping the pairing nonzero.
Successive weak limits and diagonalization give $X\in\U(\M^\Om)$
and $V=(v_{t_n})_\Om$ with
\begin{equation*}
 {\mathbb E}_\M(X^*zX)={\mathbb E}_{\vN(J)}(z),\, \text{ for all }\, z\in\M,\qquad \tau(pX^*V)\ne0.
\end{equation*}

\outlineitem{6}{Intertwining in both directions}
Let $t=(t_n)_\Om$ and $\Sigma=\Lambda\cap t^{-1}\Lambda t$.
Since $Xp$ commutes with $\A_dp$, Ioana's ultrapower argument gives
$\A_dp\prec_\M\vN(\Sigma)$. In particular, $\Sigma$ is infinite.
Interchanging the roles of $Xp$ and $V$ gives the reverse intertwining
$\vN(\Sigma)\prec_\M\A_dp$, since $L^2(\vN(J))p$ has finite right
$\A_dp$-dimension. Thus $\vN(\Sigma)$ has a nonzero abelian corner,
so its center is infinite dimensional. Hence infinitely many elements of
$\Sigma$ have finite conjugacy class, and we can inductively choose
an infinite abelian subgroup $C\leqslant\Sigma$. Since $\vN(C)$ is
abelian, Popa's corner criterion applied to $\vN(C)\prec_\M\A_dp$ gives
\begin{equation*}
 0\ne\xi\in p\M,\qquad \xi v_s=\alpha_s\xi,\, \text{ for all }\, s\in C,
 \qquad \alpha:C\to\U(\A_d).
\end{equation*}
As $C$ and the homomorphism $\alpha$ vary, the closed span of all
$L^2$-solutions is a $\Q_d$--$\M$-bimodule. Since $p$ was arbitrary,
this span is all of $L^2(\M)$.

\outlineitem{7}{Comparing two curves}
For curves $a,b$ let $q_{a,b}$ project onto the closed span of
tensors of $L^2$-solutions for $a,b$ over the \emph{same} subgroup $C$.
Right multiplication by $\Delta(v_t)$ replaces $C$ by $t^{-1}Ct$
in both coordinates. Thus $q_{a,b}\in R(\mathcal D)'$. To see what
these projections measure, observe that when the group bases coincide,
\begin{equation*}
 q_{a,b}(\widehat{u_g}\otimes\widehat{u_h})
 =1_{\{g^{-1}a=h^{-1}b\}}\,\widehat{u_g}\otimes\widehat{u_h}.
\end{equation*}
In general, we show that $q_{a,b}q_{c,f}\ne0$ implies that $a=c$
if and only if $b=f$, and $i(a,c)=0$ if and only if $i(b,f)=0$.
Moreover, rows corresponding to disjoint curves commute.

\outlineitem{8}{Completeness}
Let $r_a=\sum_b q_{a,b}$. For $d$ nonseparating and $x,y$ filling
$S_g\setminus d$, the dimension estimate for intersections of finite
modules and simultaneous diagonalization give $(1-r_d)r_xr_y=0$.
For a nonseparating curve $a\ne d$ disjoint from $d$, we choose
infinitely many $G_d$-translates of $a$ any two of which fill
$S_g\setminus d$. This gives pairwise orthogonal conjugates of
$(1-r_d)r_a$ in a finite von Neumann algebra. Hence $r_a\leqslant r_d$
and, by symmetry, $r_a=r_d$. Connectedness and irreducibility give
$r_a=1$. Filling on both sides of a separating curve and applying the
flip yield $\sum_b q_{a,b}=1=\sum_b q_{b,a}$ for every $a$.

\outlineitem{9}{Matching of the generating twists}
Using the Farey graph of a one-holed torus, we show that the rows
corresponding to curves meeting once commute and that nonzero overlaps
preserve intersection number one. Thus the rows of a Humphries system
$F$ commute pairwise. The twist signs agree on adjacent edges of the
intersection tree of $F$. Irreducibility forces a common sign
$\varepsilon\in\{-1,1\}$. By Step~8 we can choose curves $c_a$ so that
\begin{equation*}
 0\ne P=\prod_{a\in F}q_{a,c_a},\qquad
 [P,L(u_{T_a}\otimes u_{T_{c_a}^{\varepsilon}})]=0,\,
 \text{ for all }\, a\in F.
\end{equation*}
The translates of $P$ in the first coordinate are pairwise orthogonal,
so $\Tr_{\mathcal D}(P)\leqslant1$.

\outlineitem{10}{A uniform lower bound on the height}
The paired twists generate a subgroup $\mathscr G\leqslant\Gamma\times\Gamma$
projecting onto $\Gamma$ in the first coordinate. The projection $P$
gives $\vN(\mathscr G)\prec_\N\mathcal D$. For every $(h,k)\in\mathscr G$
and all $x,y$ in the $\Lambda\times\Lambda$ group basis, we have
\begin{equation*}
 \|{\mathbb E}_{\mathcal D}(x(u_h\otimes u_k)y)\|_2
 \leqslant h_\Lambda(u_h).
\end{equation*}
If $h_\Lambda(u_{h_n})\to0$, choosing lifts $(h_n,k_n)\in\mathscr G$
would contradict Popa's criterion. Thus the height is uniformly
bounded below. Since $\Gamma$ is perfect, the character given by
\cite[Theorem 3.1]{IPV} is trivial, proving Theorem~\ref{thm:main}.

\begin{additions}
\subsection*{Structure of the proof of Theorem~\ref{thm:braid}}
\addcontentsline{toc}{subsection}{Structure of the proof of Theorem~\ref{thm:braid}}

We identify $\Gamma$ with $\PMod(S_{0,n+1})$ and follow
the proof of Theorem~\ref{thm:main}. We indicate here the main
changes. The details are given in Section~\ref{sec:braid}.

Every curve on the sphere is separating. We consider the curves
bounding a twice-punctured disk, which we call \emph{2-curves}.
The complement of such a curve has exactly one component of
positive complexity. The twists about 2-curves generate $\Gamma$
and the disjointness graph of 2-curves is connected. However,
two 2-curves enclosing different pairs of punctures belong to
different $\Gamma$-orbits.

To apply relative solidity in Step~\ref{stage:1} we lift $\Gamma$
to the mapping class group of a closed surface using a cyclic
branched cover. In Step~\ref{stage:2} it suffices that one of
the projections $z_d$ be nonzero. We then obtain the conclusion
of Step~\ref{stage:3} and, arguing as in Step~\ref{stage:4}, find
a curve $x$ such that
\[
 \limsup_{t\to\infty}\|{\mathbb E}_{\A_x}(v_t)\|_2>0.
\]
If $d\ne x$ is a 2-curve disjoint from $x$, we apply
Lemma~\ref{lem:intersect-twist} once more, with $J=G_x$ and
$\B_0=\A_d$. Choosing $h\in G_d$ so that $x,hx$ fill the
component of positive complexity of $S_{0,n+1}\setminus d$,
we obtain the same inequality for $G_x\cap G_{hx}=D_d$.
Connectedness now gives the inequality for every 2-curve.

For an arbitrary curve $d$, we choose a filling pair of 2-curves
in each component of positive complexity of $S_{0,n+1}\setminus d$.
Their common stabilizer is precisely $D_d$. With this observation,
Steps~\ref{stage:5}--\ref{stage:8} give the projections $q_{a,b}$
satisfying \eqref{eq:cov}, \eqref{eq:incidence} and \eqref{eq:full}.

Finally, we use the Farey graph of a four-punctured sphere to
recognize intersection number two. Identifying 2-curves with
arcs, we choose a cycle through all the punctures and one diagonal.
The corresponding rows commute. We show that a nonzero product $P$
obtained by choosing one entry in each of these rows determines
a homeomorphism $f$ of the sphere such that
\[
 P\leqslant q_{a,fa},\, \text{ for all 2-curves }\, a.
\]
Thus $P$ is invariant under the graph of the automorphism
$g\mapsto fgf^{-1}$ of $\Gamma$. As in Steps~\ref{stage:9}
and~\ref{stage:10}, we have $\Tr_{\mathcal D}(P)\leqslant1$,
which gives the desired lower bound on the height.
\end{additions}

\section{Preliminaries on intertwining and ultrapowers in group von Neumann algebras}\label{sec:oa}

\subsection{Notation and finite modules}

All groups are countable. All finite von Neumann algebras are equipped
with a faithful normal tracial state $\tau$. Unless otherwise specified,
the algebras we start with have separable predual. We denote by $L(x)$
and $R(x)$ the operators of left and right multiplication by $x$ on
$L^2(\M)$ and by $\widehat{x}$ the vector associated with $x\in\M$.
Our inner products are linear in the first variable.

Let $\B\subset\M$ be a von Neumann subalgebra with unit $q$.
We denote by ${\mathbb E}_\B:q\M q\to\B$ the trace-preserving conditional
expectation and extend it to $\M$ by setting ${\mathbb E}_\B(x)={\mathbb E}_\B(qxq)$.
Let $e_\B$ be the orthogonal projection of $L^2(\M)$ onto $L^2(\B)$,
so that $e_\B\widehat{x}=\widehat{{\mathbb E}_\B(x)}$ for all $x\in\M$.

We denote by $\langle\M,e_\B\rangle$ the commutant of the right
$\B$-action on $L^2(\M)q$ and by $\Tr_\B$ its canonical semifinite
trace associated with $\tau|_\B$, without renormalization. Thus
$\Tr_\B(xe_\B y^*)=\tau(y^*x)$ for all $x,y\in\M q$.
The right $\B$-dimension of a closed right $\B$-submodule of
$L^2(\M)q$ is the trace $\Tr_\B$ of the orthogonal projection onto it.

When $\M=\vN(G)$ and $H\leq G$, the analogous trace for the left
$\vN(H)$-action is given by
\begin{equation}\label{eq:moduletrace}
 \Tr^\ell_H(T)=\sum_{Hg\in H\backslash G}
 \langle T\widehat{u_g},\widehat{u_g}\rangle,\, \text{ for all }\, T\in L(\vN(H))'_+.
\end{equation}
Indeed, each right coset gives one copy of the left regular
representation of $H$. The formula for the right module trace
$\Tr^r_H$ uses left cosets $gH$. Restricting either action to a
finite-index subgroup $H_0\leq H$ multiplies the corresponding
module trace by $[H:H_0]$.

We also recall that the Fourier support of every element of
$\vN(H)'\cap\vN(G)$ consists of elements of $G$ with finite
$H$-conjugacy class. Indeed, its Fourier coefficients are constant
on each $H$-conjugacy class and are square summable.

Fix a free ultrafilter $\Om$ on $\mathbb N$. We identify $\M$ with
the subalgebra of constant sequences in its tracial ultrapower
$\M^\Om$. Under this identification,
${\mathbb E}_\M((x_n)_\Om)=\mathrm{w}\!-\!\lim_{n\to\Om}x_n$.

\subsection{Popa's intertwining techniques}

We recall Popa's intertwining-by-bimodules theorem
\cite[Theorem 2.1 and Corollary 2.3]{Po}.
See also \cite[Theorem 1.1]{Io}.

\begin{theorem}\label{thm:popa}
Let $(\M,\tau)$ be a tracial von Neumann algebra and let
$\PP,\B\subset\M$ be von Neumann subalgebras with respective
units $p$ and $q$. The following conditions are equivalent.
\begin{enumerate}
\item There exist nonzero projections $e\in\PP$ and $f\in\B$,
a normal unital $*$-homomorphism $\theta:e\PP e\to f\B f$ and
a nonzero partial isometry $v\in f\M e$ such that
\[
 \theta(x)v=vx,\, \text{ for all }\, x\in e\PP e.
\]
\item There exists a nonzero positive element
$a\in\PP'\cap p\langle\M,e_\B\rangle p$ with $\Tr_\B(a)<\infty$.

\item The space $pL^2(\M)q$ contains a nonzero closed
$\PP$--$\B$-subbimodule of finite right $\B$-dimension.

\item There is no net $(w_i)_i$ in $\U(\PP)$ satisfying
\[
 \|{\mathbb E}_\B(x^*w_i y)\|_2\to 0,\, \text{ for all }\, x,y\in p\M q.
\]
\end{enumerate}
\end{theorem}

If these conditions hold, we write $\PP\prec_\M\B$ and say that
a corner of $\PP$ embeds into $\B$ inside $\M$. When $\M$ has
separable predual, one may use sequences in place of nets in (4).

\begin{lemma}\label{lem:finiteindex}
Let $H_0\leqslant H\leqslant G$ be countable groups with
$[H:H_0]<\infty$ and let $\PP\subset\vN(G)$ be a von Neumann
subalgebra. If $\PP\prec_{\vN(G)}\vN(H)$, then
$\PP\prec_{\vN(G)}\vN(H_0)$.
\end{lemma}

\begin{proof}
Let $\mathcal K\subset 1_\PP L^2(\vN(G))$ be a nonzero closed
$\PP$--$\vN(H)$-subbimodule of finite right $\vN(H)$-dimension.
Since each left coset of $H$ is the disjoint union of $[H:H_0]$
left cosets of $H_0$, we have
\[
 \dim_{\vN(H_0)}\mathcal K
 =[H:H_0]\dim_{\vN(H)}\mathcal K<\infty.
\]
Thus $\PP\prec_{\vN(G)}\vN(H_0)$.
\end{proof}

\medskip
\noindent\textbf{Intertwining into subgroup crossed products.}
Let $\Gamma\curvearrowright(\A,\tau)$ be a trace-preserving action
and let $\N=\A\rtimes\Gamma$. For every $H\leqslant\Gamma$, set
$\B_H=\A\rtimes H$. We follow the construction of Houdayer, Popa and Vaes
in \cite[Section 4]{HPV}.

Let $\pi(g)=R(u_g^*)$ on $L^2(\N)$, where $(u_g)_{g\in\Gamma}$
are the canonical group unitaries. The canonical operator-valued
weight from $\langle\N,e_{\B_H}\rangle=R(\B_H)'$ to $\N$ is given by
\[
 S_H(T)=\sum_{gH\in\Gamma/H}\pi(g)T\pi(g)^*,\, \text{ for all }\, T\in R(\B_H)'_+.
\]
Here we identify $\N$ with $L(\N)$ and allow $S_H(T)$ to take
values in the extended positive cone of $\N$. In particular,
\begin{equation}\label{eq:supporttrace}
 \Tr_{\B_H}(T)=\tau(S_H(T))
 =\sum_{gH\in\Gamma/H}
 \langle T\widehat{u_g},\widehat{u_g}\rangle.
\end{equation}

Let $\PP\subset\N$ be a unital von Neumann subalgebra. For every
$H\leqslant\Gamma$, let $z_H(\PP)$ be the orthogonal projection onto
the closed linear span of all $\PP$--$\B_H$-subbimodules of $L^2(\N)$
of finite right $\B_H$-dimension. Thus, letting
$\mathcal C_H=L(\PP)'\cap R(\B_H)'$, we have
\[
 z_H(\PP)=\bigvee\{e\in\mathcal C_H\mid e=e^*=e^2,\
                                  \Tr_{\B_H}(e)<\infty\}.
\]
When $\PP$ is quasi-regular in $\N$, we have $z_H(\PP)=R(z(H))$
in the notation of \cite[Section 4]{HPV}. In the following lemma
we work directly with $z_H(\PP)$ on $L^2(\N)$.

\begin{lemma}\label{lem:supports}
For every $H,K\leqslant\Gamma$ and $g\in\Gamma$ we have
\begin{align}
 z_H(\PP)\ne0
 &\ \Longleftrightarrow\ \PP\prec_\N\B_H,\label{eq:zh}\\
 z_H(\PP)&\in L(\PP'\cap\N)',\label{eq:zcomm}\\
 \pi(g)z_H(\PP)\pi(g)^*
 &=z_{gHg^{-1}}(\PP),\label{eq:zcov}\\
 \PP\nprec_\N\B_{H\cap K}
 &\ \Longrightarrow\ z_H(\PP)z_K(\PP)=0.\label{eq:zero}
\end{align}
\end{lemma}

\begin{proof}
Formula \eqref{eq:zh} follows from Theorem~\ref{thm:popa}(3).
For every $v\in\U(\PP'\cap\N)$, conjugation by $L(v)$ preserves
$\mathcal C_H$ and $\Tr_{\B_H}$. This gives \eqref{eq:zcomm}.
Moreover,
\[
 \pi(g)\mathcal C_H\pi(g)^*=\mathcal C_{gHg^{-1}},
 \qquad S_{gHg^{-1}}(\pi(g)T\pi(g)^*)=S_H(T),\, \text{ for all }\, T\in\mathcal C_H^+,
\]
where the second equality follows from the bijection
$k(gHg^{-1})\mapsto kgH$. Thus \eqref{eq:zcov} follows from
\eqref{eq:supporttrace}.

To prove \eqref{eq:zero}, we first observe that
\begin{equation}\label{eq:zbounded}
 z_H(\PP)=\bigvee\{e\in\mathcal C_H\mid e=e^*=e^2,\
                                        \|S_H(e)\|<\infty\}.
\end{equation}
Indeed, the right hand side is dominated by $z_H(\PP)$ by
\eqref{eq:supporttrace}. Conversely, let $e\in\mathcal C_H$ be a
projection with $\Tr_{\B_H}(e)<\infty$. By $\N$-bimodularity of $S_H$,
the operator $S_H(e)$ commutes with $\PP$. Since $\tau(S_H(e))<\infty$,
the projections
$q_n=1_{[0,n]}(S_H(e))\in\PP'\cap\N$ increase strongly to $1$.
Thus $T_n=q_neq_n\in\mathcal C_H^+$ and
\[
 T_n\longrightarrow e\,\text{strongly},\qquad
 S_H(T_n)=q_nS_H(e)q_n\leqslant n1.
\]
For every $\varepsilon>0$ we have
$1_{[\varepsilon,\infty)}(T_n)\leqslant\varepsilon^{-1}T_n$.
Hence the right hand side of \eqref{eq:zbounded} dominates
$\supp(T_n)$ for all $n$ and therefore also $e$.

Assume now that $z_H(\PP)z_K(\PP)\ne0$. By \eqref{eq:zbounded}
there exist projections $e\in\mathcal C_H$ and $f\in\mathcal C_K$
such that $ef\ne0$ and $S_H(e),S_K(f)$ are bounded. Then
$0\ne efe\in\mathcal C_{H\cap K}^+$ and by Lemma~\ref{lem:sum},
\[
 S_{H\cap K}(efe)\leqslant\|S_K(f)\|\,S_H(e).
\]
Thus $\Tr_{\B_{H\cap K}}(efe)<\infty$ by \eqref{eq:supporttrace}.
Theorem~\ref{thm:popa}(2) gives $\PP\prec_\N\B_{H\cap K}$,
proving \eqref{eq:zero}.
\end{proof}

\subsection{Techniques for ultrapowers of von Neumann algebras}

Recall that a unital inclusion $\Q\subset\M$ of tracial von Neumann
algebras is \emph{weakly mixing} if there exists a net
$(u_i)_i\subset\U(\Q)$ such that
\[
 \|{\mathbb E}_\Q(xu_i y)\|_2\to 0,\, \text{ for all }\, x,y\in\M\ominus\Q.
\]

\begin{theorem}\label{thm:weakmixing}
Let $\Q\subset\M\subset\N$ be unital inclusions of tracial von Neumann
algebras and assume that $\Q\subset\M$ is weakly mixing.
Let $X\in\N$ satisfy
\begin{equation}\label{eq:weak}
 {\mathbb E}_\M(X^*xX)={\mathbb E}_\Q(x),\, \text{ for all }\, x\in\M.
\end{equation}
Then $X\in\Q'\cap\N$ and for every $Y\in\Q'\cap\N$ we have
\begin{equation}\label{eq:mixed}
 {\mathbb E}_\M(X^*xY)={\mathbb E}_\Q(x)b,\, \text{ for all }\, x\in\M,
\end{equation}
where $b={\mathbb E}_\M(X^*Y)\in\mathcal Z(\Q)$.
In particular, if $\M\subset\PP\subset\N$ is an intermediate von
Neumann algebra and $Y={\mathbb E}_\PP(X)$, then
$b={\mathbb E}_\M(Y^*Y)\in\mathcal Z(\Q)^+$ and $\tau(b)=\|Y\|_2^2$.
\end{theorem}

\begin{proof}
First, by \eqref{eq:weak}, for every $u\in\U(\Q)$ we have
\[
 \|uX-Xu\|_2^2
 =2\tau(X^*X)-2\operatorname{Re}\tau({\mathbb E}_\M(X^*u^*X)u)=0.
\]
Thus $X\in\Q'\cap\N$ and \eqref{eq:mixed} holds for all $x\in\Q$.

Let $(u_i)_i\subset\U(\Q)$ witness the weak mixing of $\Q\subset\M$.
Fix $x\in\M\ominus\Q$ and $z\in\M$. Let
\[
 \HH=\overline{\operatorname{span}}^{\|\cdot\|_2}
 \{aXy\mid a\in\M\ominus\Q,\ y\in\M\}\subset L^2(\N)
 \quad\text{and}\quad \xi_i=u_i x^*Xz u_i^*.
\]
Since $u_i x^*\in\M\ominus\Q$, we have $\xi_i\in\HH$. Moreover,
for all $a\in\M\ominus\Q$ and $y\in\M$, by \eqref{eq:weak} we get
\[
 |\langle\xi_i,aXy\rangle|
 =|\tau(y^*X^*a^*u_i x^*Xz u_i^*)|
 =|\tau(y^*{\mathbb E}_\Q(a^*u_i x^*)z u_i^*)|
 \leqslant\|y\|_\infty\|z\|_2
       \|{\mathbb E}_\Q(a^*u_i x^*)\|_2\to 0.
\]
Since $\|\xi_i\|_2=\|x^*Xz\|_2$, it follows that $\xi_i\to0$
weakly in $L^2(\N)$. As $Y\in\Q'$, we have
\[
 \tau(z^*{\mathbb E}_\M(X^*xY))
 =\tau(z^*X^*x u_i^*Yu_i)
 =\langle Y,\xi_i\rangle\to 0.
\]
Since $z\in\M$ was arbitrary, this proves \eqref{eq:mixed}.

Clearly, $b\in\Q'\cap\M$. Let $d=b-{\mathbb E}_\Q(b)$.
Since $d\in\Q'\cap(\M\ominus\Q)$, we get
\[
 \|{\mathbb E}_\Q(d^*d)\|_2
 =\|{\mathbb E}_\Q(d^*u_i d)\|_2\to 0.
\]
Thus $d=0$ and hence $b\in\mathcal Z(\Q)$.
Finally, if $Y={\mathbb E}_\PP(X)$, then $Y\in\Q'$ and
\[
 b={\mathbb E}_\M({\mathbb E}_\PP(X^*Y))
  ={\mathbb E}_\M({\mathbb E}_\PP(X)^*Y)
  ={\mathbb E}_\M(Y^*Y).
\]
This finishes the proof.
\end{proof}

We now apply Theorem~\ref{thm:weakmixing} to $\N=\M^\Om$.

\begin{corollary}\label{lem:weak}
Let $D\leqslant H\leqslant G$ be countable groups and let
$\M=\vN(G)$ and $\Q=\vN(H)$. Assume that
\begin{equation}\label{eq:almost}
 |D\cap gDg^{-1}|<\infty,\, \text{ for all }\, g\in G\setminus H.
\end{equation}
Then the following hold.
\begin{enumerate}
\item Let $(w_n)_n,(z_n)_n\subset\vN(D)$ be bounded sequences
such that at least one of them converges weakly to zero. Then
\begin{equation}\label{eq:offH}
 w_n^*xz_n\longrightarrow0\,\text{weakly},\, \text{ for all }\, x\in\M\ominus\Q.
\end{equation}

\item If $X\in\U(\vN(D)^\Om)\cap\Q'$ and ${\mathbb E}_\M(X)=0$, then
\[
 {\mathbb E}_\M(X^*xX)={\mathbb E}_\Q(x),\, \text{ for all }\, x\in\M.
\]
In particular, if $D\leqslant\mathcal Z(H)$ and
$(w_n)_n\subset\U(\vN(D))$ is a sequence converging weakly to zero,
then
\[
 \mathrm{w}\!-\!\lim_{n\to\infty}w_n^*xw_n
 =\mathrm{w}\!-\!\lim_{n\to\infty}w_nxw_n^*
 ={\mathbb E}_\Q(x),\, \text{ for all }\, x\in\M.
\]

\item Assume in addition that $[H:H\cap gHg^{-1}]=\infty$ for all
$g\in G\setminus H$. Then $\Q\subset\M$ is weakly mixing.
In particular, for $X$ as in (2) and every $Y\in\Q'\cap\M^\Om$ we have
\[
 {\mathbb E}_\M(X^*xY)={\mathbb E}_\Q(x){\mathbb E}_\M(X^*Y),\,
 \text{ for all }\, x\in\M.
\]
\end{enumerate}
\end{corollary}

\begin{proof}
(1) Fix $g\in G\setminus H$ and $k\in G$. Let
$F_{g,k}=\{(r,s)\in D\times D\mid r^{-1}gs=k\}$.
If $(r_0,s_0)\in F_{g,k}$, then for all $(r,s)\in F_{g,k}$ we have
\[
 rr_0^{-1}=gss_0^{-1}g^{-1}\in D\cap gDg^{-1}.
\]
Thus $|F_{g,k}|\leqslant |D\cap gDg^{-1}|<\infty$ by \eqref{eq:almost}.
Writing $w_n=\sum_{r\in D}c_{n,r}u_r$ and
$z_n=\sum_{s\in D}d_{n,s}u_s$, we get
\[
 \tau(u_k^*w_n^*u_gz_n)
 =\sum_{(r,s)\in F_{g,k}}\overline{c_{n,r}}d_{n,s}
 \to 0.
\]
By $\|\cdot\|_2$-density and uniform boundedness we get \eqref{eq:offH}.

\smallskip
\noindent (2) The computation in (1) also holds along $\Om$.
Since $X\in\Q'$, for every $x\in\M$ we get
\[
 {\mathbb E}_\M(X^*xX)
 ={\mathbb E}_\M(X^*(x-{\mathbb E}_\Q(x))X)
  +{\mathbb E}_\M(X^*{\mathbb E}_\Q(x)X)
 ={\mathbb E}_\Q(x).
\]
When $D\leqslant\mathcal Z(H)$, the last assertion follows by applying
(1) to $(w_n)_n$ and $(w_n^*)_n$, since $\vN(D)\subset\Q'$.

\smallskip
\noindent (3) Let $I=(G/H)\setminus\{H\}$. For every $gH\in I$ we have
\[
 |H\cdot gH|=[H:H\cap gHg^{-1}]=\infty.
\]
Thus for every finite $F\subset I$ we have
$0\in\overline{\operatorname{co}}^{\|\cdot\|_2}
\{1_{hF}\mid h\in H\}\subset\ell^2(I)$, since the unique element
of minimal norm is $H$-invariant. Hence
\[
 \inf_{h\in H}|hF\cap F|
 =\inf_{h\in H}\langle 1_{hF},1_F\rangle=0.
\]
Let $F_n\subset I$ be finite sets increasing to $I$ and choose
$h_n\in H$ such that $h_nF_n\cap F_n=\varnothing$.
For all $s,t\in G\setminus H$ we get
\[
 \|{\mathbb E}_\Q(u_s^*u_{h_n}u_t)\|_2^2
 =1_{\{h_ntH=sH\}}\longrightarrow 0.
\]
By $\|\cdot\|_2$-density, $\Q\subset\M$ is weakly mixing.
The conclusion follows from (2) and Theorem~\ref{thm:weakmixing}.
\end{proof}

We next show how to realize compositions of the maps considered above
by taking successive weak limits.

\begin{proposition}\label{lem:compose}
Let $(\M,\tau)$ be a tracial von Neumann algebra and let
$X_i=(x_i(n))_\Om$, $Y_i=(y_i(n))_\Om\in\M^\Om$, for
$1\leqslant i\leqslant m$. Set
$\Phi_i(z)={\mathbb E}_\M(X_i^*zY_i)$ for all $z\in\M$.
For $\mathbf n=(n_1,\ldots,n_m)\in\mathbb N^m$, let
\[
 X(\mathbf n)=x_1(n_1)\cdots x_m(n_m)
 \quad\text{and}\quad
 Y(\mathbf n)=y_1(n_1)\cdots y_m(n_m).
\]
Then for every $z\in\M$ we have
\begin{equation}\label{eq:iter}
 \mathrm{w}\!-\!\lim_{n_m\to\Om}\cdots
 \mathrm{w}\!-\!\lim_{n_1\to\Om}X(\mathbf n)^*zY(\mathbf n)
 =(\Phi_m\circ\cdots\circ\Phi_1)(z).
\end{equation}
Moreover, if $\M$ has separable predual, there exists a sequence
$(\mathbf n(k))_k\subset\mathbb N^m$ such that
\[
 \mathrm{w}\!-\!\lim_{k\to\infty}
 X(\mathbf n(k))^*zY(\mathbf n(k))
 =(\Phi_m\circ\cdots\circ\Phi_1)(z),\, \text{ for all }\, z\in\M.
\]
Given countably many identities of the form \eqref{eq:iter} and
a countable family $\mathcal F\subset\ell^\infty(\mathbb N^m)$,
the same sequence can be chosen to realize all these identities
and to satisfy
\[
 \lim_{k\to\infty} f(\mathbf n(k))
 =\lim_{n_m\to\Om}\cdots\lim_{n_1\to\Om}f(\mathbf n),\,
 \text{ for all }\, f\in\mathcal F.
\]
\end{proposition}

\begin{proof}
For $m\geqslant2$, fixing $n_2,\ldots,n_m$, we have for all $z\in\M$
\[
 \mathrm{w}\!-\!\lim_{n_1\to\Om}X(\mathbf n)^*zY(\mathbf n)
 =x_m(n_m)^*\cdots x_2(n_2)^*\Phi_1(z)y_2(n_2)\cdots y_m(n_m).
\]
Repeating this argument gives \eqref{eq:iter}.

Assume now that $\M$ has separable predual and let
$\mathcal D\subset(\M)_1$ be a countable $\|\cdot\|_2$-dense
subset. For each of the given identities consider the functions
\[
 \mathbf n\mapsto\tau(a^*X(\mathbf n)^*zY(\mathbf n)),\,
 \text{ for all }\, a,z\in\mathcal D.
\]
Enumerate these and the elements of $\mathcal F$ as
$(f_j)_j$ and let
$\lambda_j=\lim_{n_m\to\Om}\cdots\lim_{n_1\to\Om}f_j(\mathbf n)$.
By the definition of the iterated limit, for every $k\geqslant1$
we can choose $\mathbf n(k)\in\mathbb N^m$ such that
\[
 \min_{1\leqslant i\leqslant m}n_i(k)\geqslant k
 \quad\text{and}\quad
 \max_{1\leqslant j\leqslant k}
 |f_j(\mathbf n(k))-\lambda_j|<\frac{1}{k}.
\]
The conclusion follows by $\|\cdot\|_2$-density and the uniform
boundedness of the representatives.
\end{proof}

In particular, if $\M=\vN(G)$ and $H_1,\ldots,H_m\leqslant G$,
then ${\mathbb E}_{\vN(H_i)}(u_g)=1_{H_i}(g)u_g$ for all $g\in G$.
Thus the conditional expectations commute and
\begin{equation}\label{eq:subgroupproj}
 {\mathbb E}_{\vN(H_m)}\circ\cdots\circ{\mathbb E}_{\vN(H_1)}
 ={\mathbb E}_{\vN(\bigcap_{i=1}^m H_i)}.
\end{equation}
Notice that in \eqref{eq:iter} one cannot in general take
$n_1=\cdots=n_m$. Indeed, let $(w_n)_n$ be as in
Corollary~\ref{lem:weak}(2) with $D\leqslant\mathcal Z(H)$ and $H\ne G$.
Then for every $x\in\M$ we have
\[
 \mathrm{w}\!-\!\lim_{k\to\infty}\mathrm{w}\!-\!\lim_{n\to\infty}
 (w_nw_k^*)^*x(w_nw_k^*)={\mathbb E}_{\vN(H)}(x),
 \qquad (w_nw_n^*)^*x(w_nw_n^*)=x.
\]

\begin{proposition}\label{lem:unitary}
Let $(\M,\tau)$ be a tracial von Neumann algebra and let
$\A\subset\M$ be a diffuse von Neumann subalgebra.
For every sequence $(v_n)_n\subset(\M)_1$ converging weakly to zero
there exists a sequence $(w_n)_n\subset\U(\A)$ converging weakly
to zero such that
\begin{equation}\label{eq:unitarypairing}
 \tau(w_n^*v_n)=\|{\mathbb E}_\A(v_n)\|_2^2,\, \text{ for all }\, n\in\mathbb N.
\end{equation}
In particular, if $\inf_n\|{\mathbb E}_\A(v_n)\|_2\geqslant\delta>0$,
then $\inf_n\tau(w_n^*v_n)\geqslant\delta^2$.
\end{proposition}

\begin{proof}
We first claim that for every $c\in(\A)_1$ and every finite subset
$F\subset\A$ there exists $w\in\U(\A)$ such that
\[
 \tau(y^*w)=\tau(y^*c),\, \text{ for all }\, y\in F.
\]
Indeed, let
\[
 K=\{x\in(\A)_1\mid\tau(y^*x)=\tau(y^*c),\, \text{ for all }\, y\in F\}.
\]
Since $K$ is nonempty, weak$^*$-compact and convex, by the
Krein--Milman theorem it admits an extreme point $a$.
Since $\A$ is finite, write $a=u|a|$ with $u\in\U(\A)$.
If $a\notin\U(\A)$, then $e=1_{[0,1-\varepsilon]}(|a|)\ne0$
for some $0<\varepsilon<1$. Since $e\A e$ is infinite dimensional,
there exists $0\ne d\in e\A e$ such that
$\|d\|_\infty\leqslant\varepsilon$ and $\tau(y^*ud)=0$ for all $y\in F$.
Thus
\[
 \|a\pm ud\|_\infty
 =\max\{\||a|(1_\A-e)\|_\infty,\ \||a|e\pm d\|_\infty\}
 \leqslant1.
\]
Hence $a\pm ud\in K$, contradicting the extremality of $a$.
This proves the claim.

Let $c_n={\mathbb E}_\A(v_n)$. Applying the claim successively to
$c_n$ and $F_n=\{c_n\}\cup\{w_j-c_j\mid 1\leqslant j<n\}$, we obtain
$(w_n)_n\subset\U(\A)$ satisfying
\[
 \tau(c_n^*(w_n-c_n))=0,\qquad
 \tau((w_j-c_j)^*(w_n-c_n))=0,\, \text{ for all }\, j<n.
\]
Thus $(w_n-c_n)_n$ is a bounded orthogonal sequence in $L^2(\M)$.
Since $\|w_n-c_n\|_\infty\leqslant2$, it follows that
$w_n-c_n\to0$ in the weak operator topology.
As $c_n\to0$ weakly, so does $w_n$. Finally,
\[
 \tau(w_n^*v_n)=\tau(w_n^*c_n)=\tau(c_n^*c_n)
 =\|{\mathbb E}_\A(v_n)\|_2^2,
\]
as desired.
\end{proof}

\medskip
\noindent\textit{Intersections of subgroups.}
Let $\M=\vN(\Lambda)$ with canonical unitaries $(v_s)_{s\in\Lambda}$.
For $t=(t_j)_\Om\in\Lambda^\Om$ and $V=(v_{t_j})_\Om$, let
\[
 \Sigma=\Lambda\cap t^{-1}\Lambda t,\qquad
 \sigma:\Sigma\to\Lambda,\quad \sigma(s)=tst^{-1}.
\]
Thus $s\in\Sigma$ if and only if $t_jst_j^{-1}$ is constant on a
set in $\Om$. Let $\sigma_*:\vN(\Sigma)\to\M$ be the trace-preserving
embedding induced by $\sigma$. Then
\begin{equation}\label{eq:stable}
 \sigma_*(a)V=Va,\qquad
 {\mathbb E}_\M(VxV^*)=\sigma_*({\mathbb E}_{\vN(\Sigma)}(x)),\,
 \text{ for all }\, a\in\vN(\Sigma),\ x\in\M.
\end{equation}
Indeed, if $s\notin\Sigma$, then $t_jst_j^{-1}$ leaves every finite
subset of $\Lambda$ along $\Om$. Taking adjoints of the corresponding
maps on $L^2(\M)$ gives
\begin{equation}\label{eq:stable-adjoint}
 {\mathbb E}_\M(V^*xV)
 =\sigma_*^{-1}({\mathbb E}_{\vN(\sigma(\Sigma))}(x))
 \in\vN(\Sigma),\, \text{ for all }\, x\in\M.
\end{equation}

Assume that $\M=\vN(\Gamma)=\vN(\Lambda)$ as tracial von Neumann
algebras, with canonical unitaries
$(u_g)_{g\in\Gamma}$ and $(v_s)_{s\in\Lambda}$, respectively.
For $G\in\{\Gamma,\Lambda\}$ and $S\subset G$, denote by $P_S^G$ the
orthogonal projection of $L^2(\M)$ onto $\ell^2(S)$ in the
corresponding group basis. 

\begin{lemma}\label{lem:intersect-twist}
Let $\M=\vN(\Gamma)=\vN(\Lambda)$ with canonical unitaries
$(u_g)_{g\in\Gamma}$ and $(v_s)_{s\in\Lambda}$, respectively.
Let $V,\Sigma$ and $\sigma$ be as above. Let $X\in\M^\Om$ and set
$F={\mathbb E}_\M(X^*V)$. Assume that $J\leqslant\Gamma$ satisfies
\begin{equation}\label{eq:twist-support}
 {\mathbb E}_\M(X^*yX)\in\vN(J),\, \text{ for all }\, y\in\M.
\end{equation}
Let $h\in\Gamma$ and assume that there exists a diffuse unital
von Neumann subalgebra $\B_0\subset\M$ commuting with both $X$
and $u_h$. If $F^*u_hF\ne0$, then
\[
 \limsup_{s\to\infty}
 \|{\mathbb E}_{\vN(J\cap hJh^{-1})}(v_s)\|_2>0.
\]
\end{lemma}

\begin{proof}
Fix $k\in\Lambda$ such that
$\alpha=\tau(v_k^*F^*u_hF)\ne0$ and set $I=\Sigma\cap k^{-1}\Sigma k$.
For all $b\in\U(\B_0)$ and $r\in I$ we have
\[
 \langle b u_hF,bFv_k\rangle
 =\langle u_hF,Fv_k\rangle
 =\langle u_hFv_r,Fv_kv_r\rangle=\alpha.
\]
We use left multiplication by $b$ in the $\Lambda$-basis to show
that $I$ is infinite. We then use right multiplication by $v_r$
in the $\Gamma$-basis to obtain the conclusion.

We first record the estimate common to both arguments.
For $G\in\{\Lambda,\Gamma\}$, denote by $(w_g)_{g\in G}$ the
corresponding group unitaries and by $P_S^G$ the orthogonal
projection onto $\ell^2(S)$ for $S\subset G$.
Let $K\leqslant G$ and $W,Z\in\M^\Om$ satisfy
${\mathbb E}_\M(W^*\M W)\subset\vN(K)$.
Then for every $\varepsilon>0$ there exists a finite $D\subset G$
such that
\begin{equation}\label{eq:uniform-cosets}
 \sup_{a\in(\M)_1}
 \|(1-P_{KD}^G){\mathbb E}_\M(W^*aZ)\|_2<\varepsilon.
\end{equation}
Indeed, let $Z_0$ be the orthogonal projection of $Z$ onto
$\overline{\operatorname{span}}^{\|\cdot\|_2}\M W\M$.
Since $\langle Z-Z_0,a^*Wy\rangle=0$ for all $a,y\in\M$, we have
${\mathbb E}_\M(W^*aZ)={\mathbb E}_\M(W^*aZ_0)$.
By Fourier approximation in the right factor, choose a finite
$D\subset G$ and $y_d\in\M$, $d\in D$, such that
\[
 (1+\|W\|_\infty)
 \left\|Z_0-\sum_{d\in D}y_dWw_d\right\|_2<\varepsilon.
\]
As ${\mathbb E}_\M(W^*ay_dW)\in\vN(K)$, we get
\[
 \sup_{a\in(\M)_1}
 \left\|{\mathbb E}_\M(W^*aZ)-
 \sum_{d\in D}{\mathbb E}_\M(W^*ay_dW)w_d\right\|_2
 \leqslant\|W\|_\infty
 \left\|Z_0-\sum_{d\in D}y_dWw_d\right\|_2<\varepsilon.
\]
This proves \eqref{eq:uniform-cosets}.

Set $\varepsilon=|\alpha|/(4\|F\|_2)$.
If $\|\xi\|_2=\|\eta\|_2=\|F\|_2$,
$\langle\xi,\eta\rangle=\alpha$ and $A,B\subset G$ satisfy
$\|(1-P_A^G)\xi\|_2,\|(1-P_B^G)\eta\|_2<\varepsilon$, then
\begin{equation}\label{eq:coset-overlap}
 \|P_{A\cap B}^G\xi\|_2\|F\|_2
 \geqslant|\langle P_A^G\xi,P_B^G\eta\rangle|
 \geqslant|\alpha|-2\varepsilon\|F\|_2=\frac{|\alpha|}{2}.
\end{equation}

\smallskip
\noindent\textit{The $\Lambda$-basis.}
Since $\B_0$ is diffuse, we can choose a sequence
$(b_n)_n\subset\U(\B_0)$ converging weakly to zero.
As $b_n$ commutes with $X$ and $u_h$, we have
\[
 \xi_n=b_nu_hF=u_hb_nF
       ={\mathbb E}_\M(V^*b_n^*Xu_h^*)^*,\qquad
 \eta_n=b_nFv_k
       ={\mathbb E}_\M(V^*b_n^*X)^*v_k.
\]
By \eqref{eq:stable-adjoint}, we may apply \eqref{eq:uniform-cosets}
with $W=V$, $K=\Sigma$ and $Z\in\{Xu_h^*,X\}$. Taking adjoints,
we obtain a finite $D\subset\Lambda$ such that
\[
 \|(1-P_{D\Sigma}^\Lambda)\xi_n\|_2<\varepsilon,\qquad
 \|(1-P_{D\Sigma k}^\Lambda)\eta_n\|_2<\varepsilon,\,
 \text{ for all }\, n.
\]
Since $D\Sigma k=Dk(k^{-1}\Sigma k)$, the set
$S=D\Sigma\cap D\Sigma k$ is a finite union of left cosets of $I$.
By \eqref{eq:coset-overlap},
\[
 \inf_n\|P_S^\Lambda\xi_n\|_2
 \geqslant\frac{|\alpha|}{2\|F\|_2}>0.
\]
As $\xi_n$ converges weakly to zero, $P_S^\Lambda$ has infinite rank.
Hence
\begin{equation}\label{eq:twist-mixing}
 |I|=|\Sigma\cap k^{-1}\Sigma k|=\infty.
\end{equation}

\smallskip
\noindent\textit{The $\Gamma$-basis.}
For every $r\in I$, both $r$ and $s=krk^{-1}$ belong to $\Sigma$.
Thus, by \eqref{eq:stable},
\[
 \xi_r'=u_hFv_r
      =u_h{\mathbb E}_\M(X^*v_{\sigma(r)}V),\qquad
 \eta_r'=Fv_kv_r=Fv_sv_k
      ={\mathbb E}_\M(X^*v_{\sigma(s)}Vv_k).
\]
By \eqref{eq:twist-support}, we may apply \eqref{eq:uniform-cosets}
with $W=X$, $K=J$ and $Z\in\{V,Vv_k\}$. We obtain a finite
$D\subset\Gamma$ such that
\[
 \|(1-P_{hJD}^\Gamma)\xi_r'\|_2<\varepsilon,\qquad
 \|(1-P_{JD}^\Gamma)\eta_r'\|_2<\varepsilon,\, \text{ for all }\, r\in I.
\]
Let $L=J\cap hJh^{-1}$. Since $hJD=(hJh^{-1})hD$, we can write
$hJD\cap JD=\bigsqcup_{d\in D_0}Ld$ for some finite
$D_0\subset\Gamma$. Hence, by \eqref{eq:coset-overlap}, for all $r\in I$,
\[
 \frac{|\alpha|^2}{4\|F\|_2^2}
 \leqslant\|P_{hJD\cap JD}^\Gamma\xi_r'\|_2^2
 =\sum_{d\in D_0}
   \|{\mathbb E}_{\vN(L)}(u_hFv_ru_d^*)\|_2^2.
\]
If $\|{\mathbb E}_{\vN(L)}(v_r)\|_2\to0$ as $r\to\infty$ in $\Lambda$,
then, since $prq\to\infty$ for all fixed $p,q\in\Lambda$,
Fourier approximation in the $\Lambda$-basis gives
\[
 \lim_{r\to\infty}\|{\mathbb E}_{\vN(L)}(xv_ry)\|_2=0,\,
 \text{ for all }\, x,y\in\M.
\]
This contradicts the preceding inequality since $I$ is infinite
by \eqref{eq:twist-mixing}.
\end{proof}

\subsection{Intersections of finite modules}

We record the following estimate from the proof of
\cite[Proposition 6]{HPV}. We give the argument for arbitrary unitary
representations, as we will apply it to both the left and the right
regular representations. No quasi-regularity assumption is needed.

\begin{lemma}\label{lem:sum}
Let $\pi:G\to\U(\HH)$ be a unitary representation of a countable
group $G$. For every subgroup $H\leqslant G$ and every
$T\in\pi(H)'_+$, let
\[
 S_H(T)=\sum_{gH\in G/H}\pi(g)T\pi(g)^*.
\]
We say that $S_H(T)$ is bounded if its finite partial sums are
uniformly bounded. In this case the sum converges in the strong
operator topology.

Let $H,K\leqslant G$, $X\in\pi(H)'$ and $Y\in\pi(K)'_+$.
If $S_H(X^*X)$ and $S_K(Y)$ are bounded, then
\begin{equation}\label{eq:sum}
 S_{H\cap K}(X^*YX)\leqslant\|S_K(Y)\|\,S_H(X^*X).
\end{equation}
In particular, let $H_1,\ldots,H_m\leqslant G$ and let
$p_i\in\pi(H_i)'$ be projections satisfying $S_{H_i}(p_i)\leqslant1$
for all $1\leqslant i\leqslant m$. Then for $U=p_1\cdots p_m$ and
$H=\bigcap_{i=1}^m H_i$ we have
\[
 S_H(U^*U)\leqslant1\qquad\text{and}\qquad S_H(UU^*)\leqslant1.
\]
\end{lemma}

\begin{proof}
Let $J=H\cap K$ and choose $g_i\in G$ and $h_j\in H$ such that
\[
 G=\bigsqcup_i g_iH,\qquad H=\bigsqcup_j h_jJ.
\]
Then $G=\bigsqcup_{i,j}g_ih_jJ$. Moreover, since
$h_k^{-1}h_j\in K$ implies $h_k^{-1}h_j\in J$, the cosets $h_jK$
are pairwise disjoint. Thus
\[
 \sum_j\pi(h_j)Y\pi(h_j)^*
 \leqslant S_K(Y)\leqslant\|S_K(Y)\|1.
\]
Using $X\in\pi(H)'$, we get
\[
 \begin{aligned}
 S_J(X^*YX)
 &=\sum_{i,j}\pi(g_ih_j)X^*YX\pi(g_ih_j)^*
   =\sum_i\pi(g_i)X^*
   \left(\sum_j\pi(h_j)Y\pi(h_j)^*\right)X\pi(g_i)^*\\
 &\leqslant\|S_K(Y)\|\sum_i\pi(g_i)X^*X\pi(g_i)^*
 =\|S_K(Y)\|\,S_H(X^*X).
 \end{aligned}
\]

For the last assertion, let $U_j=p_1\cdots p_j$ and
$K_j=\bigcap_{i=1}^jH_i$. Since $U_j\in\pi(K_j)'$, by
\eqref{eq:sum} we have for every $2\leqslant j\leqslant m$
\[
 S_{K_j}(U_j^*U_j)
 =S_{H_j\cap K_{j-1}}(p_jU_{j-1}^*U_{j-1}p_j)
 \leqslant\|S_{K_{j-1}}(U_{j-1}^*U_{j-1})\|\,S_{H_j}(p_j).
\]
Since $S_{H_1}(p_1)\leqslant1$, by induction we get
$S_H(U^*U)\leqslant1$. Applying the same argument to
$U^*=p_m\cdots p_1$ gives $S_H(UU^*)\leqslant1$.
\end{proof}

Let $\pi_\ell(g)=L(u_g)$ and $\pi_r(g)=R(u_g^*)$ on $L^2(\vN(G))$.
For $\varepsilon\in\{\ell,r\}$, denote by $S_H^\varepsilon$ the
sum associated with $\pi_\varepsilon$. By \eqref{eq:moduletrace},
for every $T\in\pi_\varepsilon(H)'_+$ with $S_H^\varepsilon(T)$
bounded we have
\[
 \Tr_H^\varepsilon(T)
 =\sum_{gH\in G/H}
 \langle T\pi_\varepsilon(g)^*\widehat1,
           \pi_\varepsilon(g)^*\widehat1\rangle
 =\langle S_H^\varepsilon(T)\widehat1,\widehat1\rangle.
\]

\subsection{Ultrapower intertwiners in both directions}

Let $\M=\vN(\Lambda)$, $t=(t_n)_\Om\in\Lambda^\Om$ and
$V=(v_{t_n})_\Om$. We retain the notation $\Sigma,\sigma,\sigma_*$
from \eqref{eq:stable}. Notice that for every $s\in\Lambda$,
\begin{equation*}
 s\in\Sigma
 \quad\Longleftrightarrow\quad
 \text{there exists }I\in\Om\text{ such that }
 s(t_m^{-1}t_n)=(t_m^{-1}t_n)s,\, \text{ for all }\, m,n\in I.
\end{equation*}

The first assertion of the following proposition uses Ioana's
ultrapower argument in the proof of \cite[Theorem 3.1]{Io}, in the
form due to Vaes. See also the proof of \cite[Theorem 4.1]{DHI}.
Here we use $t^{-1}$ in place of the group sequence in those proofs.
When $\PP=\B$, the second assertion gives the reverse intertwining
by interchanging the roles of $V$ and $W$.

\begin{proposition}\label{lem:transfer}
Let $p\in\M$ be a nonzero projection and let $\PP,\B\subset p\M p$
be von Neumann subalgebras with unit $p$. Assume that
$W\in p\M^\Om p$ satisfies $\tau(W^*V)\ne0$. Then the following hold.
\begin{enumerate}
\item If $[W,\PP]=0$, then $\PP\prec_\M\vN(\Sigma)$. In particular,
if $\PP$ is diffuse, then $\Sigma$ is infinite.
\item If ${\mathbb E}_\M(W^*\M W)$ is contained in a closed right
$\B$-submodule of $L^2(\M)p$ of finite right $\B$-dimension, then
$\vN(\Sigma)\prec_\M\B$.
\end{enumerate}
\end{proposition}

\begin{proof}
We use twice the observation that a bounded sequence $(\eta_n)_n$
in a Hilbert space converges weakly to zero whenever
$\lim_{n\to\infty}\langle\eta_n,\eta_m\rangle=0$ for every fixed $m$.
Indeed, it suffices to test against the linear span of the $\eta_m$
and its orthogonal complement.

\smallskip
\noindent (1) Assume that $\PP\nprec_\M\vN(\Sigma)$.
By Theorem~\ref{thm:popa}(4), there exists a sequence
$(a_n)_n\subset\U(\PP)$ such that
\begin{equation*}
 \lim_{n\to\infty}\|{\mathbb E}_{\vN(\Sigma)}(xa_ny)\|_2=0,\,
 \text{ for all }\, x,y\in\M.
\end{equation*}
Let $\eta_n=a_nVa_n^*$. Since $a_n^*Wa_n=W$, we have
\begin{equation*}
 \langle\eta_n,W\rangle=\langle V,W\rangle=\tau(W^*V)\ne0.
\end{equation*}
On the other hand, by \eqref{eq:stable}, for every fixed $m$ we get
\begin{equation*}
 |\langle\eta_n,\eta_m\rangle|
 =\big|\tau\big({\mathbb E}_\M(Va_n^*a_mV^*)a_m^*a_n\big)\big|
 \leqslant\|{\mathbb E}_{\vN(\Sigma)}(a_n^*a_m)\|_2
 =\|{\mathbb E}_{\vN(\Sigma)}(a_m^*a_n)\|_2\to0.
\end{equation*}
Thus $(\eta_n)_n$ converges weakly to zero, a contradiction.
If $\PP$ is diffuse and $\Sigma$ is finite, any sequence in
$\U(\PP)$ converging weakly to zero gives the same contradiction
since $\vN(\Sigma)$ is finite dimensional.

\smallskip
\noindent (2) Assume that $\vN(\Sigma)\nprec_\M\B$.
By Theorem~\ref{thm:popa}(4), there exists a sequence
$(w_n)_n\subset\U(\vN(\Sigma))$ such that
\begin{equation*}
 \lim_{n\to\infty}\|{\mathbb E}_\B(xw_ny)\|_2=0,\, \text{ for all }\, x,y\in\M.
\end{equation*}
Let $\eta_n=\sigma_*(w_n)Ww_n^*$. By \eqref{eq:stable},
$\sigma_*(w_n)Vw_n^*=V$, and hence
\begin{equation*}
 \langle\eta_n,V\rangle=\langle W,V\rangle\ne0.
\end{equation*}
Let $\mathcal K$ be the right $\B$-module in (2) and let
$e\in\langle\M,e_\B\rangle$ be the orthogonal projection onto
$\mathcal K$. We claim that
\begin{equation}\label{eq:escapemodule}
 \lim_{n\to\infty}\|e\widehat{xw_np}\|_2=0,\, \text{ for all }\, x\in\M.
\end{equation}
Indeed, fix $x\in\M$ and set $b_n=xw_np$ and $T_n=b_ne_\B b_n^*$.
For every $y\in\M p$ we have
\begin{equation*}
 \|T_n\widehat y\|_2
 =\|b_n{\mathbb E}_\B(b_n^*y)\|_2
 \leqslant\|x\|_\infty\|{\mathbb E}_\B(y^*xw_np)\|_2
 \to0.
\end{equation*}
Since $\|T_n\|\leqslant\|x\|_\infty^2$, we get $T_n\to0$ strongly
on $L^2(\M)p$. As $\Tr_\B(e)<\infty$, the functional
$T\mapsto\Tr_\B(eTe)$ is normal. Moreover, on
$e_\B\langle\M,e_\B\rangle e_\B=\B e_\B$ the trace $\Tr_\B$
is given by the vector $\widehat p$. Hence
\begin{equation*}
 \|e\widehat{b_n}\|_2^2
 =\Tr_\B(e_\B b_n^*e b_ne_\B)
 =\Tr_\B(eT_ne)\to0,
\end{equation*}
proving \eqref{eq:escapemodule}.

Finally, fix $m$ and set
$z_{m,n}={\mathbb E}_\M(W^*\sigma_*(w_m^*w_n)W)$.
Since $z_{m,n}\in p\M p$ and $\widehat{z_{m,n}}\in\mathcal K$,
by \eqref{eq:escapemodule} we obtain
\begin{equation*}
 |\langle\eta_n,\eta_m\rangle|
 =|\tau(z_{m,n}w_n^*w_m)|
 =|\langle\widehat{z_{m,n}},e\widehat{w_m^*w_np}\rangle|
 \leqslant\|W\|_\infty^2\|e\widehat{w_m^*w_np}\|_2
 \to0.
\end{equation*}
Thus $(\eta_n)_n$ converges weakly to zero, a contradiction.
\end{proof}

\subsection{Spanning a prescribed module}

For a unital von Neumann subalgebra $\A\subset\M$, denote by
$\Tr_\A^\ell$ the canonical semifinite trace on $L(\A)'$ associated
with $\tau|_\A$. In the following lemma the group $C$ is fixed,
while the homomorphism $\alpha$ may depend on the vector.

\begin{lemma}\label{lem:spectral}
Let $\A\subset\M$ be a unital abelian von Neumann subalgebra and let
$C$ be a countable abelian group with a unitary representation
$s\mapsto v_s\in\U(\M)$. Let $T$ be a positive operator
on $L^2(\M)$ commuting with $L(\A)$ and $R(v_s)$ for all $s\in C$.
If $\Tr_\A^\ell(T)<\infty$, then
\begin{equation*}
 \overline{\Ran T}
 =\overline{\operatorname{span}}^{\|\cdot\|_2}
 \bigcup_{\alpha\in\operatorname{Hom}(C,\U(\A))}
 \left\{\xi\in\overline{\Ran T}\ \middle|\
 \xi v_s=\alpha_s\xi,\, \text{ for all }\, s\in C\right\}.
\end{equation*}
\end{lemma}

\begin{proof}
Let $\A=L^\infty(Z,\mu)$, where $\mu$ corresponds to $\tau|_\A$,
and consider the direct integral decomposition
\begin{equation*}
 L^2(\M)=\int_Z^\oplus\HH_z\,d\mu(z)
\end{equation*}
associated with the left action of $\A$. For $\varepsilon>0$, let
$e=1_{[\varepsilon,\infty)}(T)$. Then
\begin{equation*}
 \int_Z\operatorname{rank}(e(z))\,d\mu(z)
 =\Tr_\A^\ell(e)\leqslant\varepsilon^{-1}\Tr_\A^\ell(T)<\infty.
\end{equation*}
Since $e$ increases strongly to $\supp(T)$ as $\varepsilon\searrow0$,
it suffices to prove the assertion for $e$.

Let $\mathcal K$ be the closed linear span of the vectors
$\xi\in eL^2(\M)$ satisfying $\xi v_s=\alpha_s\xi$ for all $s\in C$
and some homomorphism $\alpha:C\to\U(\A)$. Since $\A$ and $C$ are
abelian, $\mathcal K$ is invariant under $L(\A)$ and all $R(v_s)$.
Thus the orthogonal projection $q$ onto $eL^2(\M)\ominus\mathcal K$
belongs to
\begin{equation*}
 \mathcal R=L(\A)'\cap\{R(v_s)\mid s\in C\}'.
\end{equation*}

Assume that $q\ne0$. Since $q(z)$ has finite rank almost everywhere,
by restricting to a set of positive measure we can find a nonzero
projection $f\in\mathcal R$, $f\leqslant q$, such that
$\operatorname{rank}(f(z))=k$ almost everywhere on
$Y=\{z\in Z\mid f(z)\ne0\}$ for some $k\geqslant1$.
Choose $f$ with $k$ minimal.

We claim that for every $s\in C$ the restriction of $R(v_s)(z)$
to $f(z)\HH_z$ is scalar for almost every $z\in Y$. Otherwise,
using a countable basis of open arcs in $\T$, we can find an arc
$I\subset\T$ such that the projection $f_0=f1_I(R(v_s))$ satisfies
\begin{equation*}
 0<\operatorname{rank}(f_0(z))<k
\end{equation*}
on a set of positive measure. Since $C$ is abelian,
$f_0\in\mathcal R$. Restricting $f_0$ to a set of positive measure
on which its rank is constant and strictly between $0$ and $k$
contradicts the minimality of $k$.

For $s\in C$, let $\alpha_s(z)$ be this scalar on $Y$ and set
$\alpha_s(z)=1$ on $Z\setminus Y$. These functions are measurable
since on $Y$ we have
\begin{equation*}
 \alpha_s(z)=\frac{1}{k}\Tr_{\HH_z}\big(R(v_s)(z)f(z)\big).
\end{equation*}
Thus $\alpha_s\in\U(\A)$ and $R(v_s)f=L(\alpha_s)f$ for every
$s\in C$. Since $R(v_{st})=R(v_t)R(v_s)$, we get
$\alpha_{st}=\alpha_s\alpha_t$ for all $s,t\in C$. Hence
$fL^2(\M)\subset\mathcal K$, contradicting $0\ne f\leqslant q$.
\end{proof}

\section{Comultiplication and height}\label{sec:delta}

Let $\Gamma$ and $\Lambda$ be countable icc groups such that
$\M=\vN(\Gamma)=\vN(\Lambda)$. Denote by $(u_g)_{g\in\Gamma}$ and
$(v_t)_{t\in\Lambda}$ the corresponding canonical unitaries.
Let $\N=\M\bt\M=\vN(\Gamma\times\Gamma)$ and denote by
$\Delta=\Delta_\Lambda:\M\to\N$ the comultiplication associated
with $\Lambda$, i.e., the normal unital $*$-homomorphism given by
\[
 \Delta(v_t)=v_t\otimes v_t,\, \text{ for all }\, t\in\Lambda.
\]
Similarly, $\Delta_\Gamma(u_g)=u_g\otimes u_g$ for all $g\in\Gamma$.

We recall the following consequences of
\cite[Proposition 7.2(2) and (3)]{IPV}. For (1) we also use the flip
and the equivalence $\M\prec_\M\vN(H)\Longleftrightarrow
[\Gamma:H]<\infty$.

\begin{lemma}\label{lem:slice}
With the above notation, the following hold.
\begin{enumerate}
\item If $H\leqslant\Gamma$ and
$\Delta(\M)\prec_\N\vN(H)\bt\M$, then $[\Gamma:H]<\infty$.
\item We have
\begin{equation}\label{eq:diagcomm}
 \Delta(\M)'\cap\N=\C1,\qquad
 L(\N)'\cap R(\Delta(\M))'=R(\Delta(\M)'\cap\N)=\C1.
\end{equation}
\end{enumerate}
\end{lemma}

We also note that
\begin{equation}\label{eq:finiteR}
 \big(R(\Delta(\M))\cup L(1\otimes\M)\big)'
 \quad\text{is a finite von Neumann algebra}.
\end{equation}
Indeed, the unitary $W$ on $L^2(\N)$ given by
$W(\widehat{v_s}\otimes\widehat{v_t})
=\widehat{v_s}\otimes\widehat{v_{ts^{-1}}}$ satisfies
\[
 WR(\Delta(v_r))W^*=R(v_r)\otimes1,\qquad
 WL(1\otimes v_r)W^*=1\otimes L(v_r),\, \text{ for all }\, r\in\Lambda.
\]
Thus conjugation by $W$ identifies the algebra in
\eqref{eq:finiteR} with $L(\M)\bt R(\M)$.

Following \cite[Section 3]{IPV}, we define the \emph{height} of
$x\in\M$ with respect to $\Lambda$ by
\[
 h_\Lambda(x)=\max_{t\in\Lambda}|\tau(v_t^*x)|.
\]
The next proposition gives an intertwining criterion for the
uniform positivity of $h_\Lambda$ on $\Gamma$. The equivalence
of (1) and (4) is due to Ioana, Popa and Vaes
\cite[Theorem 3.1]{IPV}.

\begin{proposition}\label{prop:height}
With the above notation, the following conditions are equivalent.
\begin{enumerate}
\item There exist a group isomorphism $\delta:\Gamma\to\Lambda$,
a character $\chi:\Gamma\to\T$ and a unitary $z\in\U(\M)$ such that
\[
 u_g=\chi(g)zv_{\delta(g)}z^*,\, \text{ for all }\, g\in\Gamma.
\]
\item The von Neumann algebras $\Delta_\Gamma(\M)$ and
$\Delta_\Lambda(\M)$ are unitarily conjugate inside $\N$.
\item There exists a subgroup $\mathscr G\leqslant\Gamma\times\Gamma$
whose projection onto the first coordinate is $\Gamma$ and such that
\[
 \vN(\mathscr G)\prec_\N\Delta_\Lambda(\M).
\]
\item $\displaystyle\inf_{g\in\Gamma}h_\Lambda(u_g)>0$.
\end{enumerate}
\end{proposition}

\begin{proof}
$(1)\Rightarrow(2)$. For all $g\in\Gamma$ we have
\[
 u_g\otimes u_g
 =\chi(g)^2(z\otimes z)\Delta_\Lambda(v_{\delta(g)})(z\otimes z)^*.
\]
Since $\delta$ is onto, we get
$\Delta_\Gamma(\M)=(z\otimes z)\Delta_\Lambda(\M)(z\otimes z)^*$.

\smallskip
\noindent $(2)\Rightarrow(3)$. Take
$\mathscr G=\{(g,g)\mid g\in\Gamma\}$.

\smallskip
\noindent $(3)\Rightarrow(4)$. Assume by contradiction that there
exists a sequence $(g_n)_n\subset\Gamma$ such that
$h_\Lambda(u_{g_n})\to0$. For each $n$, choose $k_n\in\Gamma$
such that $(g_n,k_n)\in\mathscr G$. Since
\[
 {\mathbb E}_{\Delta(\M)}(v_s\otimes v_t)
 =\delta_{s,t}\Delta(v_s),\, \text{ for all }\, s,t\in\Lambda,
\]
for $x=v_a\otimes v_b$ and $y=v_c\otimes v_d$, with
$a,b,c,d\in\Lambda$, we get
\[
 \fitdisplay{%
   \|{\mathbb E}_{\Delta(\M)}
       (x(u_{g_n}\otimes u_{k_n})y)\|_2^2 =\sum_{t\in\Lambda}
     |\tau(v_t^*v_a u_{g_n}v_c)|^2
     |\tau(v_t^*v_b u_{k_n}v_d)|^2%
 }{%
   \leqslant h_\Lambda(u_{g_n})^2
     \sum_{t\in\Lambda}|\tau(v_t^*v_b u_{k_n}v_d)|^2
     =h_\Lambda(u_{g_n})^2.%
 }
\]
By linearity and $\|\cdot\|_2$-approximation, we obtain
\[
 \lim_{n\to\infty}
 \|{\mathbb E}_{\Delta(\M)}(x(u_{g_n}\otimes u_{k_n})y)\|_2=0,\,
 \text{ for all }\, x,y\in\N.
\]
Since $u_{g_n}\otimes u_{k_n}\in\U(\vN(\mathscr G))$, this
contradicts (3) by Theorem~\ref{thm:popa}(4).

\smallskip
\noindent $(4)\Rightarrow(1)$ follows from \cite[Theorem 3.1]{IPV}.
\end{proof}

\section{Curves and their stabilizers}\label{sec:geometry}

We recall some definitions and facts from low-dimensional topology that are necessary to prove our main results.

Let $Y$ be a surface of genus $k$ with $n$ punctures. By a \emph{curve} $a$ in $Y$, we always mean a simple closed curve (a smooth embedding $S^1\hookrightarrow Y$) that is \emph{essential} (not nulhomotopic) and \emph{nonperipheral} (not isotopic to a component of $\partial Y$ after replacing punctures in $Y$ with circles). We write $\CC(Y)$ for the isotopy classes of curves in $Y$. A curve $a$ in $Y$ is \emph{separating} (resp. \emph{nonseparating}) if $Y\setminus a$ is disconnected (resp. connected). The \emph{geometric intersection number} of curves $a$ and $b$ in $Y$ is given by
\begin{equation*}
    i(a,b) =\min\{|a'\cap b'|:a'\sim a,b'\sim b\},
\end{equation*}
where $\sim$ denotes isotopy in $Y$. In particular, $i(a,a)=0$, and $i(a,b)$ is even if $a$ is separating. We say $a$ and $b$ are in \emph{minimal position} if they intersect transversely and realize exactly $i(a,b)$ intersection points. A \emph{chain} in $Y$ is a collection of curves $c_1,\dots,c_n$ in $Y$ so that $i(c_j,c_k)=1$ when $|j-k|=1$ and $0$ otherwise. 

A \emph{multicurve} in $Y$ is a finite set of isotopy classes of curves with pairwise-disjoint representatives. When \emph{cutting} along a multicurve, we replace the boundary circles by punctures. For a component $Z$ obtained from $Y$ after cutting along a multicurve, we identify $\mathcal{C}(Z)$ with the subset of curves in $\mathcal{C}(Y)$ with essential and nonperipheral representatives in $Z$, so geometric intersection numbers are consistent when computed in $Y$ or $Z$. We say $Y$ has \emph{complexity} given by $3k-3+n$; when $Y$ has negative Euler characteristic, its complexity records the size of the multicurve needed to cut $Y$ into disjoint \emph{pants} (3-punctured 2-spheres). Such a multicurve is called a \emph{pants decomposition} for $Y$. 

Let $S=S_g$ be a closed, connected and orientable surface with genus $g\geqslant3$ and $\Gamma=\Mod(S)$ the group of orientation-preserving mapping classes of $S$. Write $\CC=\CC(S)$. For a curve $a$ in $S$, there is an element $T_a\in \Gamma$ called the \emph{(positive) Dehn twist} about $a$. Given an annular neighborhood $N\simeq S^1\times [0,1]$ containing $a$, $T_a$ acts on $N$ via $(e^{ i\theta},t)\mapsto (e^{i(\theta+2\pi t)},t)$ and on $S\setminus N$ via the identity map. A product of powers of Dehn twists about the curves in a multicurve is called a \emph{multitwist}. We use the related notations
\[
 D_a=\langle T_a\rangle\leqslant \Gamma,\qquad G_a=\{h\in\Gamma:ha=a\},\qquad
 G_E=\bigcap_{a\in E}G_a.
\]
Cutting $S$ along a multicurve $E$ induces the \emph{cutting homomorphism} $G_E\rightarrow \Mod\left(S\setminus\bigcup_{a\in E}a\right)$, which has kernel generated by the Dehn twists about its members \cite[Proposition~3.20]{FM}. In particular, the kernel for $G_a$ is $D_a$.

\subsection{Twists and finite orbits}

\begin{lemma}\label{lem:surface}
The group $\Gamma$ is icc, exact, centerless and perfect. Moreover, the following
properties hold.
\begin{enumerate}
    \item There is a \emph{Humphries system} $F=\{x_0,x_1,\ldots,x_{2g}\}$ of nonseparating curves whose twists generate $\Gamma$. The curves $x_1,\ldots,x_{2g}$ form a chain and $x_0$ meets just $x_4$ with $i(x_0,x_4)=1$. The pointwise stabilizer $G_F$ is trivial. The action on nonseparating curves is transitive, and their disjointness graph (whose vertices are isotopy classes of curves and whose edges are pairs of curves with geometric intersection number 0) is connected.
    \item Each $G_a$ is nonamenable and has infinite index in $\Gamma$. The only finite $G_a$-orbit in $\CC$ is $\{a\}$. We have $D_a\cong\Z$, $D_a\leqslant \mathcal Z(G_a)$ and $D_a\cap D_b=\{1\}$ for $a\ne b$. Moreover, $D_a\leqslant G_b$ if $i(a,b)=0$, while $D_a\cap G_b=\{1\}$ otherwise.
    \item Let $\FC_{G_a}(\Gamma)$ consist of the elements of $\Gamma$ with finite $G_a$-conjugacy class. Each such element fixes every $b$ with $i(a,b)=0$. If $a$ is nonseparating, then $\FC_{G_a}(\Gamma)=D_a$.
\end{enumerate}
\end{lemma}

\begin{proof}
We use the conjugacy formula $hT_ah^{-1}=T_{ha}$ and the twist estimate from \cite[Proposition~3.4]{FM}
\begin{equation}\label{eq:twist-estimate}
 \big|i(T_a^m b,c)-|m|\,i(a,b)i(a,c)\big|\leqslant i(b,c).
\end{equation}
Taking $c=b$ gives the fixed curves of any nonzero power of $T_a$. Powers of a twist about a transversal to $a$ give infinitely many images of $a$. For distinct disjoint $a,b$ one may choose a transversal to $a$ missing $b$ by extending $\{a,b\}$ to a pants decomposition. This proves the assertions about $D_a$, including the trivial intersection of distinct twist groups. For $b\ne a$, twist $b$ about $a$ if they cross, and about a transversal to $b$
missing $a$ otherwise. This gives the finite orbit assertion. The complement of $a$ contains a handle with two curves meeting at least twice. Their twists generate a free group of rank two \cite[Theorem~3.14]{FM}.

An element of $\FC_{G_a}(\Gamma)$ commutes with some nonzero power of each $T_b$ in $G_a$, so fixes $b$ by the conjugacy formula and the trivial intersection just proved. If $a$ is nonseparating, it therefore induces a mapping class fixing every curve on the cut surface of genus $k=g-1\geqslant2$ with two punctures. To see that this class is trivial, take a pants decomposition with the following dual graph. Start with the theta graph for $k=2$, the tetrahedron for $k=3$, or the prism on two $(k-1)$-cycles for $k\geqslant4$. Subdivide two distinct edges once each, attaching a puncture at each new vertex. The resulting graph of pants has no loops or multiple edges and every vertex has at least two incident internal edges. Fixing each internal edge thus fixes each vertex, each cut side and both punctures. On each pair of pants the induced class fixing its three ends is trivial. Only a multitwist remains, and fixing a transversal to each pants curve forces all exponents to vanish. The cutting
homomorphism for $a$ now gives the claim.

The center, the Humphries system and perfectness are as in \cite[Theorems~3.10, 4.14 and 5.2]{FM}. Both an element fixing $F$ pointwise and an element with finite conjugacy class centralize the generating twists, the latter by first commuting with powers. This proves $G_F=\{1\}$ and the icc assertion. Nonseparating curves are equivalent by the classification of surfaces. The disjointness graph on $F$ is connected since its complement is a tree that is not a star. The component containing $F$ in the full disjointness graph of nonseparating curves in $S$ is invariant under each generating twist since it fixes its own curve. Transitivity proves connectedness. Exactness is due to Kida \cite{Ki}.
\end{proof}

\subsection{Projections and filling}

An \emph{essential arc} in a surface $Y$ with boundary $\partial Y$ is a smooth proper embedding $[0,1]\hookrightarrow Y$ with endpoints in $\partial Y$ that cannot be homotoped into $\partial Y$ relative to its endpoints. 
\begin{lemma}\label{lem:projection}
Let $Y$ be a positive-complexity component of the surface $S$ cut along a multicurve. If $b$ lies essentially in $Y$ or crosses $Y$ in an essential arc after replacing punctures with circles, then its subsurface projection $\pi_Y(b)\subset\CC(Y)$ is finite and nonempty. It is equivariant under homeomorphisms of the pair and every curve in $\CC(Y)$ disjoint from $b$ has zero intersection with each member of $\pi_Y(b)$.
\end{lemma}

\begin{proof}
Use the projection of \cite[Section~2]{MM2}. In the first case take $\{b\}$. Otherwise take representatives in minimal position and for each arc retain the essential nonperipheral boundary curves of a small regular neighborhood of the arc and the boundary circles it meets. An essential arc gives at least one such curve since $Y$ has positive complexity. The construction is equivariant, and the neighborhoods may be chosen to miss any given interior curve disjoint from $b$.
\end{proof}

\begin{lemma}\label{lem:pair-geometry}
For any two distinct curves $a,b$ there is a curve $q\ne a$ disjoint from $a$ such that $G_a\cap G_b$ has a finite-index subgroup contained in $G_a\cap G_q$.
\end{lemma}
\begin{proof}
Take $q=b$ if they are disjoint. Otherwise pass to the subgroup preserving the components of $S\setminus a$ and fix a member of the finite nonempty projection of $b$ in one such component.
\end{proof}

A finite family \emph{fills} $Y$ if every curve of $\CC(Y)$ has positive intersection with a member.
\begin{lemma}\label{lem:filling}
\begin{enumerate}
    \item On a positive-complexity component $Y$, or on $S$, a filling family has finite stabilizer in the mapping class group of the capped surface. Every interior curve has infinitely many translates by mapping classes supported in $Y$ such that any two fill $Y$.
    \item Let $a_1,\dots,a_m$ lie in the interiors of the components of $S\setminus d$ and fill each component there. Then $d$ is the unique curve disjoint from all $a_i$, and for $J=\bigcap_iG_{a_i}$,
    \[
     D_d\leqslant J\leqslant G_d,\qquad [J:D_d]<\infty,\qquad
     \FC_{G_d}(\Gamma)\leqslant J.
    \]
    \item One can choose a filling pair $(a,b)$ of nonseparating curves
    in each component of $S\setminus d$. The members of each pair intersect. For this choice the group generated by the twists about the second members of the pairs intersects $J$ trivially.
\end{enumerate}
\end{lemma}
\begin{proof}
A filling family in minimal position cuts the punctured surface into disks and once-punctured disks. There are only finitely many curves with bounded total intersection with it. Indeed, the number of arcs in the complementary regions is bounded, with finitely many endpoint orders and pairings and finitely many choices of the side of each arc containing a puncture. Thus its stabilizer has finite orbits on a pants decomposition and its transversals. Fixing all these curves and all cut sides and punctures leaves only the identity by the cutting argument above. For the translates \clarification{in complexity at least two,} take sufficiently spaced powers of a pseudo-Anosov fixing the punctures. It has positive translation length on the curve graph \cite{MM1}, and distance at least three implies filling. In complexity one any two distinct interior curves fill. \clarification{To obtain the translates in this case, fix an interior curve $x$ and a transversal $z$ to $x$ in $Y$. By \eqref{eq:twist-estimate}, we have
\[
 i(T_z^j x,T_z^k x)=|j-k|\,i(z,x)^2>0,\, \text{ for all }\, j\ne k.
\]
Thus the curves $T_z^j x$, $j\in\Z$, are pairwise distinct and any two of them fill $Y$.} A mapping class fixing the ends can be represented by a homeomorphism fixing the boundary before capping, and extended by the identity.

A curve crossing $d$ and avoiding the family would project by Lemma~\ref{lem:projection} to an interior curve avoiding a filling family. Thus only $d$ is disjoint from the family. Its common stabilizer fixes $d$ and has finite image on the cut surface by part (1), proving the finite-index assertion. The last inclusion follows from Lemma~\ref{lem:surface}(3). Finally every component has positive genus. Start with a nonseparating curve in it and take two translates as above. Both are nonseparating in $S$. A multitwist on the second members fixes the first members only when every exponent is zero, by \eqref{eq:twist-estimate}.
\end{proof}

\subsection{Two intersections of stabilizers}

For a multicurve $E$, set $T_E=\langle T_e:e\in E\rangle$ and $J_E=\{s\in\Gamma:sE=E\}$. We say that a subgroup is \emph{virtually contained} in another if its intersection with the latter has finite index in the former. The next two lemmas identify the subgroups needed to pass from a multicurve to one twist.

\begin{lemma}\label{lem:multicurve}
Let $C$ be a multicurve with $|C|\geqslant2$.
\begin{enumerate}
    \item If $C$ is not a pants decomposition, let $E$ consist of those members of $C$ bounding a component of positive complexity. Let $H$ be the subgroup of all elements of $G_C$ preserving each component and cut side. Then $E\ne\varnothing$, $[G_C:H]<\infty$, and for $s\notin J_E$ the group $H\cap sHs^{-1}$ is virtually contained in a conjugate of $G_{C\cup\{q\}}$ for some $q\notin C$ disjoint from $C$.
    \item If $C$ is a pants decomposition, $[G_C:T_C]<\infty$. For any nonempty $E\subseteq C$ and $H=T_E$ one has $H\cap sHs^{-1}=T_{E\cap sE}$ for every $s\in\Gamma$.
\end{enumerate}
\end{lemma}
\begin{proof}
In (1) the component and side conditions have finite index. If $sc$ for some $c\in C$ meets the interior of a positive-complexity component $Y$ essentially, then $H\cap sHs^{-1}$ preserves $Y$ and fixes $sc$. It has a finite orbit on any $q\in\pi_Y(sc)$ by Lemma~\ref{lem:projection}, as desired. If this happens with $s^{-1}$ in place of $s$, conjugate the conclusion by $s$.

If neither occurs, realize $C,sC$ by geodesics. Each positive-complexity component of $S\setminus C$ lies in one of $S\setminus sC$ of positive complexity, since its interior contains intersecting curves and misses $sC$. The condition for $s^{-1}$ gives the reverse containments after applying $s$. Thus the collections of positive-complexity components coincide, forcing $sE=E$.

In (2) the cutting homomorphism has finite image. A multitwist fixes a curve only if the curve misses every member of its support. Indeed, test powers of the multitwist on a transversal to a single support curve missing all the others. If the fixed curve crossed this support curve, its intersection with the images of the transversal would grow by \eqref{eq:twist-estimate}. A multitwist belonging to both $T_E$ and $T_{sE}$ therefore has supports in the two expressions whose union is a multicurve. Independence of twists on a multicurve, again by testing transversals, proves the formula.
\end{proof}

\begin{lemma}\label{lem:move}
Use $C,E,H$ from Lemma~\ref{lem:multicurve} and set $J=J_E$.
\begin{enumerate}
    \item If $C$ contains a nonseparating curve $c$, then either $E=\{c\}$ and $H=D_c$, or there exist $l_1,l_2,\ldots\in G_c$ such that $J\cap hJh^{-1}$ is virtually contained in $D_c$ whenever $h=l_j^{-1}l_i$ and $i\ne j$.
    \item If all members separate, there exist $c\in C$, a nonseparating curve $d$ disjoint from $c$ and $l_1,l_2,\ldots\in G_c$ such that $J\cap hJh^{-1}$ is virtually contained in $G_c\cap G_d$ for each such $h$.
\end{enumerate}
\end{lemma}
\begin{proof}
In (1) let $R=S\setminus c$. Unless $C$ is a pants decomposition and $E=\{c\}$, there exists $e\in E\setminus\{c\}$ in $R$. Indeed, cutting the connected surface $R$ along the nonempty family $C\setminus\{c\}$ gives every resulting component a boundary in that family. In (2) the dual graph of $C$ is a tree. Take $c,e$ bounding two different leaves. These edges are distinct since $|C|\geqslant2$. Each leaf has positive genus, so $e\in E$. Let $R$ be the side of $c$ containing $e$ and choose $d$ nonseparating in the leaf bounded by $e$.

In either case take $l_i$ supported on $R$ with the $l_ie$ pairwise filling $R$ by Lemma~\ref{lem:filling}. For $h=l_j^{-1}l_i$ the curves $e,he$ fill $R$. A finite-index subgroup of $J\cap hJh^{-1}$ fixes both. If $c$ is nonseparating the result follows immediately from Lemma~\ref{lem:filling}(2). If $c$ separates, the curves disjoint from both $e,he$ consist of $c$ and the interior curves on the other side of $c$, by Lemma~\ref{lem:projection}. Among these, $c$ alone misses every other member, so it is fixed. The subgroup preserves $R$ and its image on the capped $R$ is finite by Lemma~\ref{lem:filling}(1). Passing to the kernel fixes $d$.
\end{proof}

\subsection{Recognizing a one-holed torus and its twists}

For the generating curves, we need to recognize geometric intersection number one using disjointness alone. We first recognize a one-holed torus and then use the Farey graph inside it. We include the details for closed surfaces.

\begin{lemma}[Recognizing the torus]\label{lem:toruscomponent}
Let $V$ be a component of $S\setminus d$ and let $x,y\in\CC(V)$ intersect. If $V$ has complexity greater than one, there exists $z\in\CC(V)$ distinct from $x$ with $i(x,z)=0$ and $i(y,z)>0$. Otherwise, $V$ is a one-holed torus, the unique such component of $S\setminus d$.
\end{lemma}
\begin{proof}
Take $x$ and $y$ to be in minimal position. Cutting $V$ along $x$ decreases the sum of the complexities by one. If a component $W$ of positive complexity remains, $y$ crosses $x$ into $W$ and must have an essential arc in $W$ by the bigon criterion \cite[Proposition~1.7]{FM}. Choose a curve of $\pi_W(y)$ and a transversal $z$ to it inside $W$. Lemma~\ref{lem:projection} gives $i(y,z)>0$. If $V$ has complexity one, it is a one-holed torus since cutting the closed surface along $d$ creates just two boundary circles in total. The other component has genus $g-1\geqslant2$.
\end{proof}

A regular neighborhood of two curves in minimal position with geometric intersection number 1 is a one-holed torus. Indeed, it retracts to a wedge of two circles, so has Euler characteristic -1, and cannot be a pair of pants because then any essential curve would be separating and so the pair would have even geometric intersection number. For such a torus $U$, the slopes of its curves are primitive vectors of $\Z^2$ up to sign, written as $\widehat{\mathbb Q}=\mathbb Q\cup\{\infty\}$. We denote the absolute determinant by $D$. The familiar description of curves on a torus \cite{FM} gives $i(x,y)=D(x,y)$ in $U$. To see why a single puncture does not affect this description, first isotope curves of equal slope on the closed torus. Adjust the final homeomorphism to fix the puncture by moving its image in the connected complement of the final curve. Composing the isotopy at each time with the translation taking the moving puncture back to its original point now gives an isotopy relative to the puncture. Straight representatives avoiding that point
realize the determinant.

\begin{lemma}[Detecting intersection one]\label{lem:torusarcs}
Let $U$ be a one-holed torus with boundary $c$ in $S$. For distinct $x,y\in\CC(U)$ we have $i(x,y)=1$ if and only if there are distinct disjoint curves $b_1,b_2$ in $S$ crossing $c$ such that $i(b_1,x)=i(b_2,y)=0$.
\end{lemma}
\begin{proof}
Given $b_1,b_2$, take geodesic representatives and an arc of each in $U$. Both arcs are essential by minimality. Upon collapsing $c$ to a point, they give essential simple loops with slopes $x$ and $y$, respectively, since each misses a representative of the indicated slope. They meet only at the collapsed point. A small perturbation there gives at most one intersection, and the slopes are distinct.

Conversely, on the closed torus, remove a small disk about the unique crossing of two straight representatives. We obtain two disjoint essential arcs in $U$ with alternating ends on $c$, each missing a parallel copy of the corresponding curve. On the other side of $c$, choose a second such pair of arcs, obtained on a one-holed torus and then adding handles away from the arcs. Match the alternating endpoints along $c$ to close up the arcs in pairs. The resulting curves are disjoint and meet $c$ minimally, since the arcs on both sides are essential. Their arcs in $U$ have different slopes, so the curves are distinct.
\end{proof}

\begin{lemma}[Common neighbors of slopes]\label{lem:fareycounts}
Write $N(i)=\{j\in\widehat{\mathbb Q}:D(i,j)=1\}$. Two distinct slopes $i,j$ have at most two common neighbors, with exactly two if and only if $D(i,j)\in\{1,2\}$. For nonadjacent distinct slopes, $D(i,j)=3$ if and only if they have exactly one common neighbor and there is an $l\in N(i)$ with $D(l,j)=2$. If $D(i,j)=1$, we can take $i=\infty$, $j=0$ in suitable coordinates. Then $z=1/3$ satisfies
\[
 D(i,z)=3,\qquad N(i)\cap N(z)=\{j\}.
\]
\end{lemma}
\begin{proof}
Choose a basis sending $i$ to $\infty$ and write $j=a/b$ in lowest terms with $b>0$. Then $b=D(i,j)$ and $N(i)=\Z$. The common neighbors are the integers $k$ with $|a-bk|=1$. Two solutions force $b$ to divide $2$, and both $b=1$ and $b=2$ give two solutions. If also $|a-bl|=2$ for some integer $l$, then $b$ divides $1$ or $3$. For $b=3$ both equations have solutions since $3\nmid a$. The last assertion follows by using the two adjacent slopes as a basis and solving $|1-3k|=1$.
\end{proof}

\begin{lemma}[Consistency of twist signs]\label{lem:twistsigns}
For $i(x,y)=1$ the two common neighbors inside their one-holed torus are $T_x y$ and $T_x^{-1}y$, and $T_y x=T_x^{-1}y$. If distinct disjoint curves $y,z$ both meet $x$ once, all pairwise intersection numbers among $x,y,z,T_x y,T_x z$ are at most one, and
\[
 i(T_x y,T_x z)=0,\qquad i(T_x y,T_x^{-1} z)=2.
\]
Finally, any two members of the Humphries system $F$ of Lemma~\ref{lem:surface} meet at most once, and for each $a\in F$ there is an edge of its intersection graph fixed pointwise by $T_a$.
\end{lemma}
\begin{proof}
In the basis given by $x,y$, the two slopes adjacent to both are represented by $x+y$ and $x-y$. The action of a twist on homology adds the twisting class multiplied by the signed intersection number. Skew symmetry gives the stated identity of unoriented slopes. The twist intersection estimate \eqref{eq:twist-estimate} gives $i(T_x^n y,z)=|n|$ when $i(y,z)=0$ and both curves meet $x$ once. Apply this for $n=1,2$, and use invariance of intersection under $T_x$. For the final assertion, the two end edges of the chain are $\{x_1,x_2\}$ and $\{x_{2g-1},x_{2g}\}$. Since $2g\geqslant6$ and $x_0$ meets only $x_4$, every $a\in F$ has zero intersection with both ends of at least one of these edges.
\end{proof}

\section{Proof of Theorem~\ref{thm:main}}\label{sec:main}

Let $\Gamma=\Mod(S_g)$, $g\geqslant3$, and let
$\theta:\vN(\Gamma)\to\vN(\Lambda)$ be a $*$-isomorphism.
Using $\theta$, we identify $\M=\vN(\Gamma)=\vN(\Lambda)$ and
denote by $(u_h)_{h\in\Gamma}$ and $(v_t)_{t\in\Lambda}$ the
corresponding canonical unitaries. Thus $v_t=\theta^{-1}(\lambda_t)$
for all $t\in\Lambda$. Since $\Gamma$ is icc by
Lemma~\ref{lem:surface}, $\M$ is a $\mathrm{II}_1$ factor and hence
$\Lambda$ is icc as well.

Let $\N=\M\bt\M=\vN(\Gamma\times\Gamma)$ and let
$\Delta=\Delta_\Lambda:\M\to\N$ be the comultiplication given by
$\Delta(v_t)=v_t\otimes v_t$ for all $t\in\Lambda$. Consider the following algebras
\[
 \mathcal D=\Delta(\M),\qquad \HH=L^2(\N),\qquad
 \B_H=\vN(H)\bt\M,\, \text{ for all }\, H\leqslant\Gamma.
\]
For every $a\in\CC$, let
\[
 \A_a=\vN(D_a)=\vN(\langle T_a\rangle)
 \qquad\text{and}\qquad
 \Q_a=\vN(G_a).
\]

Since $\Gamma$ is perfect, Proposition~\ref{prop:height} reduces
the proof to finding a subgroup $\mathscr G\leqslant\Gamma\times\Gamma$
whose projection onto the first coordinate is $\Gamma$ and such that
\[
 \vN(\mathscr G)\prec_\N\mathcal D.
\]
By Theorem~\ref{thm:popa}(2), it suffices to find a nonzero projection
$P\in L(\vN(\mathscr G))'\cap R(\mathcal D)'$ on $\HH$ such that
$\Tr_{\mathcal D}(P)<\infty$. We divide the proof into ten steps.

\begin{mainstep}{Intertwining into a curve stabilizer}\label{sec:loc}
There exists a curve $a\in\CC$ such that
\begin{equation}\label{eq:first}
 \Delta(\A_d)\prec_\N\B_{G_a},\, \text{ for all nonseparating curves }\, d\in\CC.
\end{equation}
\end{mainstep}

\begin{stepproof}
Fix a nonseparating curve $d_0\in\CC$. By Lemma~\ref{lem:surface}(2),
$\A_{d_0}$ is diffuse, $\A_{d_0}\subset\mathcal Z(\Q_{d_0})$
and $\Q_{d_0}$ is nonamenable. Hence $\Delta(\A_{d_0})$ is diffuse
and its relative commutant in $\N$ is nonamenable since
\[
 \Delta(\Q_{d_0})\subset\Delta(\A_{d_0})'\cap\N.
\]
Moreover, by Lemma~\ref{lem:surface}, $\Gamma$ is exact. Thus
$C_r^*(\Gamma\times\Gamma)$ is exact and hence locally reflexive.
Applying \cite[Corollary 5.17]{Ch} to $\Delta(\A_{d_0})\subset\N$
with $G=\Gamma\times\Gamma$ and $B=\C$, we obtain a curve
$a\in\CC$ such that
\[
 \Delta(\A_{d_0})\prec_\N\Q_a\bt\M
 \qquad\text{or}\qquad
 \Delta(\A_{d_0})\prec_\N\M\bt\Q_a.
\]
Since the flip automorphism of $\N$ fixes $\Delta(\M)$ pointwise,
in either case we have
\[
 \Delta(\A_{d_0})\prec_\N\Q_a\bt\M=\B_{G_a}.
\]

Now let $d\in\CC$ be any nonseparating curve. By
Lemma~\ref{lem:surface}(1), there exists $h\in\Gamma$ such that
$hd_0=d$. Since $hT_{d_0}h^{-1}=T_d$, we get  $\Delta(\A_d)
 =\Delta(u_h)\Delta(\A_{d_0})\Delta(u_h)^*
 \prec_\N\B_{G_a}$, which proves \eqref{eq:first}.
\end{stepproof}

\begin{mainstep}{Pass to the common stabilizer of two curves}
Let $a\in\CC$ be as in Step~\ref{stage:1}. There exists a curve
$b\in\CC\setminus\{a\}$ with $i(a,b)=0$ such that
\begin{equation}\label{eq:pair}
 \Delta(\A_d)\prec_\N\B_{G_a\cap G_b},\, \text{ for all nonseparating curves }\, d\in\CC.
\end{equation}
\end{mainstep}

\begin{stepproof}
Let $H=G_a$. We apply Lemma~\ref{lem:supports} to the trivial
action of $\Gamma$ on $\M$, identifying $\M\rtimes\Gamma$ with
$\N$ via $xw_g\mapsto u_g\otimes x$, where $(w_g)_{g\in\Gamma}$
are the canonical unitaries of the crossed product. Thus
$\M\rtimes H$ is identified with $\B_H$ and
$\pi(g)=R(u_g^*\otimes1)$ for all $g\in\Gamma$.

For every nonseparating curve $d\in\CC$, denote by
\[
 \PP_d=\Delta(\A_d)\qquad\text{and}\qquad z_d=z_H(\PP_d).
\]
By \eqref{eq:first} and \eqref{eq:zh}, $z_d\ne0$ for all such $d$.
We claim that there exist a nonseparating curve $d_0\in\CC$ and
$g\in\Gamma\setminus H$ such that
\begin{equation}\label{eq:zoverlap}
 z_{d_0}\pi(g)z_{d_0}\ne0.
\end{equation}

Assume otherwise. Then for every nonseparating curve $d$ and all $g,k\in\Gamma$
with $gH\ne kH$, we have
\[
 \big(\pi(g)z_d\pi(g)^*\big)\big(\pi(k)z_d\pi(k)^*\big)
 =\pi(g)z_d\pi(g^{-1}k)z_d\pi(k)^*=0.
\]
Hence, by \eqref{eq:supporttrace}, we have
\[
 S_H(z_d)=\sum_{gH\in\Gamma/H}\pi(g)z_d\pi(g)^*\leqslant1,
 \qquad
 \Tr_{\B_H}(z_d)=\tau(S_H(z_d))\leqslant1.
\]

Now let $d,e$ be disjoint nonseparating curves. Since
$\PP_e\subset\PP_d'\cap\N$, by \eqref{eq:zcomm} we have
\[
 z_d\in L(\PP_e)'\cap R(\B_H)'.
\]
As $\Tr_{\B_H}(z_d)<\infty$, the definition of $z_H(\PP_e)$
gives $z_d\leqslant z_e$. By symmetry, $z_d=z_e$.
Since the disjointness graph of nonseparating curves is connected
by Lemma~\ref{lem:surface}(1), all $z_d$ coincide with a projection
$z$. Moreover, since the nonseparating twists generate $\Gamma$ we further get
\[
 \bigvee_{d\text{ nonseparating}}\PP_d=\Delta(\M).
\]
Since $z=z_d$ commutes with $L(\PP_d)$ for every such $d$, we get
\[
 0\ne z\in L(\Delta(\M))'\cap R(\B_H)',\qquad
 \Tr_{\B_H}(z)\leqslant1.
\]
Thus, by Theorem~\ref{thm:popa}(2), we get $\Delta(\M)\prec_\N\B_H$. Now 
Lemma~\ref{lem:slice}(1) further gives $[\Gamma:G_a]<\infty$,
contradicting Lemma~\ref{lem:surface}(2). This proves
\eqref{eq:zoverlap}.

Fix $d_0$ and $g$ as in \eqref{eq:zoverlap}. Using \eqref{eq:zcov}, we get
\[
 0\ne z_{d_0}\pi(g)z_{d_0}\pi(g)^*
 =z_H(\PP_{d_0})z_{gHg^{-1}}(\PP_{d_0}).
\]
Hence, by \eqref{eq:zero},
\[
 \PP_{d_0}\prec_\N\B_J,\qquad
 J=H\cap gHg^{-1}=G_a\cap G_{ga}.
\]
Since $ga\ne a$, Lemma~\ref{lem:pair-geometry} gives a curve
$b\ne a$ disjoint from $a$ and a subgroup $K\leqslant J$ such that
$[J:K]<\infty$ and $K\leqslant G_a\cap G_b$.
Applying Lemma~\ref{lem:finiteindex} to
$K\times\Gamma\leqslant J\times\Gamma\leqslant\Gamma\times\Gamma$,
we obtain
\[
 \Delta(\A_{d_0})\prec_\N\B_K\subset\B_{G_a\cap G_b}.
\]
As in the proof of Step~\ref{stage:1}, all $\Delta(\A_d)$ with $d$
nonseparating are unitarily conjugate in $\N$. This proves
\eqref{eq:pair}.
\end{stepproof}

\begin{mainstep}{Concentration of Fourier coefficients}
Let $J=G_a\cap G_b$, where $a,b\in\CC$ are as in Step~\ref{stage:2}.
Then there exist pairwise distinct $t_j\in\Lambda$ such that
\begin{equation}\label{eq:pairdetected}
 \inf_{j\geqslant1}\|{\mathbb E}_{\vN(J)}(v_{t_j})\|_2>0.
\end{equation}
\end{mainstep}

\begin{stepproof}
Assume by contradiction that
$\|{\mathbb E}_{\vN(J)}(v_t)\|_2\to0$ as $t\to\infty$ in $\Lambda$.
Since $rts\to\infty$ for all fixed $r,s\in\Lambda$, by Fourier
approximation in the $\Lambda$-basis we get
\begin{equation}\label{eq:translated-decay}
 \lim_{t\to\infty}\|{\mathbb E}_{\vN(J)}(xv_ty)\|_2=0,\,
 \text{ for all }\, x,y\in\M.
\end{equation}

Fix a nonseparating curve $d\in\CC$ and let
$w_n=u_{T_d^n}\in\U(\A_d)$. Since $T_d$ has infinite order,
$(w_n)_n$ converges weakly to zero. Letting
$w_n=\sum_{t\in\Lambda}c_{n,t}v_t$, we have
\[
 \sum_{t\in\Lambda}|c_{n,t}|^2=1,\qquad
 \lim_{n\to\infty}c_{n,t}=0,\, \text{ for all }\, t\in\Lambda.
\]
For all $x,y\in\M$, we have
\[
 {\mathbb E}_{\B_J}\big((x\otimes1)\Delta(w_n)(y\otimes1)\big)
 =\sum_{t\in\Lambda}c_{n,t}\,
   {\mathbb E}_{\vN(J)}(xv_ty)\otimes v_t.
\]
Thus, by orthogonality in the second tensor factor,
\begin{equation}\label{eq:mass}
 \big\|{\mathbb E}_{\B_J}\big((x\otimes1)\Delta(w_n)(y\otimes1)\big)
 \big\|_2^2
 =\sum_{t\in\Lambda}|c_{n,t}|^2
   \|{\mathbb E}_{\vN(J)}(xv_ty)\|_2^2.
\end{equation}
Given $\varepsilon>0$, by \eqref{eq:translated-decay} there exists
a finite set $F\subset\Lambda$ such that
$\|{\mathbb E}_{\vN(J)}(xv_ty)\|_2<\varepsilon$ for all $t\notin F$.
Thus the right-hand side of \eqref{eq:mass} is bounded above by
\[
 \|x\|_\infty^2\|y\|_\infty^2
 \sum_{t\in F}|c_{n,t}|^2+\varepsilon^2
 \to\varepsilon^2.
\]
Since $\varepsilon>0$ is arbitrary, the expression in
\eqref{eq:mass} converges to zero. As $1\otimes\M\subset\B_J$,
bimodularity and $\|\cdot\|_2$-approximation give
\[
 \lim_{n\to\infty}\|{\mathbb E}_{\B_J}(X\Delta(w_n)Y)\|_2=0,\,
 \text{ for all }\, X,Y\in\N.
\]
Using Theorem~\ref{thm:popa}(4), this contradicts
$\Delta(\A_d)\prec_\N\B_J$ from Step~\ref{stage:2}.
\end{stepproof}

\begin{mainstep}{Isolation of cyclic twist groups}\label{sec:twist}
For every nonseparating curve $d\in\CC$ we have
\begin{equation}\label{eq:twistdetected}
 \limsup_{t\to\infty}\|{\mathbb E}_{\A_d}(v_t)\|_2>0.
\end{equation}
\end{mainstep}

\begin{stepproof}
Let
\begin{equation*}
 \mathscr F=\left\{K\leqslant\Gamma\ \middle|\
 \limsup_{t\to\infty}\|{\mathbb E}_{\vN(K)}(v_t)\|_2>0\right\}.
\end{equation*}
For $S\subset\Gamma$, let $P_S=P_S^\Gamma: L^2(\M)\to \ell^2(S)$ be the orthogobal projection (w.r.t.\ $\Gamma$-basis).
If $K\notin\mathscr F$, then, arguing as in
\eqref{eq:translated-decay}, for all $r,s\in\Gamma$ we have
\begin{equation}\label{eq:coset-decay}
 \|P_{rKs}(v_t)\|_2
 =\|{\mathbb E}_{\vN(K)}(u_r^*v_tu_s^*)\|_2
 \to 0,\, \text{ as }\, t\to\infty.
\end{equation}
Consequently, for all $H,K\leqslant\Gamma$ and $g\in\Gamma$, we have
\begin{equation}\label{eq:virtual-mass}
 H\in\mathscr F,\quad [H:H\cap gKg^{-1}]<\infty
 \quad\Longrightarrow\quad K\in\mathscr F.
\end{equation}
Indeed, this follows because $H$ contained in a finite union of sets of the form
$rKg^{-1}$, with $r\in\Gamma$.
\smallskip 

\step{Choosing a multicurve}
From Step~\ref{stage:3}, the family of multicurves $C$ with
$|C|\geqslant2$ and $G_C\in\mathscr F$ is nonempty.
If possible, choose $C$ of maximal cardinality among those containing
a nonseparating curve. Otherwise, choose $C$ of maximal cardinality
in the entire family. In either case, we have
\begin{equation*}
 G_{C\cup\{q\}}\notin\mathscr F,\, \text{ for all }\, q\notin C\text{ disjoint from }C.
\end{equation*}

Now pick $\varnothing\ne E\subseteq C$ and $H\leqslant G_C$ as in
Lemma~\ref{lem:multicurve} so that
\begin{equation}\label{eq:smallmeet}
 H\in\mathscr F,\qquad
 H\cap sHs^{-1}\notin\mathscr F,\, \text{ for all }\, s\in\Gamma\setminus J_E.
\end{equation}
Indeed, if $C$ is not a pants decomposition, then let $E,H$ be as in
Lemma~\ref{lem:multicurve}(1). Since $[G_C:H]<\infty$, then using \eqref{eq:virtual-mass}, we have
$H\in\mathscr F$. When $s\notin J_E$,
the group $H\cap sHs^{-1}$ is virtually contained in a conjugate of
$G_{C\cup\{q\}}$ for some $q\notin C$ disjoint from $C$. Thus
\eqref{eq:virtual-mass} and the choice of $C$ yield \eqref{eq:smallmeet}.

If $C$ is a pants decomposition, then using
Lemma~\ref{lem:multicurve}(2) we have $[G_C:T_C]<\infty$ and so $T_C\in\mathscr F$. Choose
$E\subseteq C$ minimal with $H=T_E\in\mathscr F$. Since
$T_\varnothing=\{1\}\notin\mathscr F$, we have $E\ne\varnothing$.
For $s\notin J_E$, Lemma~\ref{lem:multicurve}(2) gives $H\cap sHs^{-1}=T_{E\cap sE}\notin\mathscr F$, where the last assertion follows from $E\cap sE\subsetneq E$
and the minimality of $E$.

\step{The Fourier support of the conditional expectation}
Since $H\in\mathscr F$, choose pairwise distinct $t_n\in\Lambda$ such
that $x_n={\mathbb E}_{\vN(H)}(v_{t_n})$ satisfies
$\inf_n\|x_n\|_2>0$. Set
\begin{equation*}
 X=(x_n)_\Om,\qquad V=(v_{t_n})_\Om,\qquad
 F_0={\mathbb E}_\M(X^*V).
\end{equation*}
Then
\begin{equation*}
 \tau(F_0)=\lim_{n\to\Om}\tau(x_n^*v_{t_n})
 =\lim_{n\to\Om}\|x_n\|_2^2=\|X\|_2^2>0.
\end{equation*}
We claim that
\begin{equation}\label{eq:JE-support}
 {\mathbb E}_\M(X^*yX)\in\vN(J_E),\, \text{ for all }\, y\in\M.
\end{equation}
Indeed, arguing as in the proof of Corollary~\ref{lem:weak}(1),
fix $\ell\in\Gamma$ and $s\in\Gamma\setminus J_E$. Since
$H\cap\ell Hs^{-1}$ is either empty or a left coset of
$H\cap sHs^{-1}$, by \eqref{eq:smallmeet} and
\eqref{eq:coset-decay} we have
\begin{equation*}
 |\tau(u_s^*x_n^*u_\ell x_n)|
 =|\langle u_\ell x_nu_s^*,x_n\rangle|
 \leqslant\|x_n\|_2\,
 \|P_{H\cap\ell Hs^{-1}}(v_{t_n})\|_2\to0.
\end{equation*}
Taking the limit along $\Om$ and using $\|\cdot\|_2$-density
gives \eqref{eq:JE-support}.

\step{Intersecting conjugates of $J_E$}
We claim that for every $c\in C$ and every sequence
$(l_i)_i\subset G_c$, there exist $i\ne j$ such that
\begin{equation}\label{eq:move-intersection}
 J_E\cap hJ_Eh^{-1}\in\mathscr F,\, \text{ where }\, h=l_j^{-1}l_i.
\end{equation}
Indeed, let $F_i=u_{l_i}F_0u_{l_i}^*$. If the $F_i$ were pairwise
orthogonal, Bessel's inequality applied to $\widehat1$ would give
\begin{equation*}
 m|\tau(F_0)|^2=\sum_{i=1}^m|\tau(F_i)|^2
 \leqslant\|F_0\|_2^2,\, \text{ for all }\, m\geqslant1,
\end{equation*}
a contradiction. Hence for some $i\ne j$ and $h=l_j^{-1}l_i$, we have
\begin{equation*}
 0\ne\langle F_i,F_j\rangle=\tau(F_0^*u_hF_0u_h^*).
\end{equation*}
In particular, we get $F_0^*u_hF_0\ne0$. Since $H\leqslant G_C\leqslant G_c$
and $h\in G_c$, we have $X\in\Q_c^\Om$ and $u_h\in\Q_c$.
Thus the diffuse algebra $\A_c\subset\mathcal Z(\Q_c)$ commutes
with both $X$ and $u_h$. Applying Lemma~\ref{lem:intersect-twist}
with $J=J_E$ and $\B_0=\A_c$, in view of \eqref{eq:JE-support},
we obtain \eqref{eq:move-intersection}.

Suppose that every curve in $C$ is separating. Choose $c,d$ and
$(l_i)_i$ as in Lemma~\ref{lem:move}(2). For $h$ as in
\eqref{eq:move-intersection}, the group $J_E\cap hJ_Eh^{-1}$ is
virtually contained in $G_c\cap G_d$. Hence, by \eqref{eq:virtual-mass},
$G_{\{c,d\}}=G_c\cap G_d\in\mathscr F$. Since $c,d$ are disjoint
and $d$ is nonseparating, this contradicts the choice of $C$.

Thus $C$ contains a nonseparating curve $c$. If $H=D_c$, then
$D_c\in\mathscr F$ by \eqref{eq:smallmeet}. Otherwise choose
$(l_i)_i\subset G_c$ as in Lemma~\ref{lem:move}(1).
For $h$ given by \eqref{eq:move-intersection}, the group
$J_E\cap hJ_Eh^{-1}$ is virtually contained in $D_c$, so again
$D_c\in\mathscr F$ by \eqref{eq:virtual-mass}.
Since $\Gamma$ acts transitively on nonseparating curves and
$gD_cg^{-1}=D_{gc}$ for all $g\in\Gamma$, using again
\eqref{eq:virtual-mass} we get \eqref{eq:twistdetected}.
\end{stepproof}

\begin{mainstep}{Construction of two ultrapower vectors}\label{sec:local}
Let $d\in\CC$ and let $0\neq p\in\Q_d'\cap\M$ be a projection.
There exist a subgroup $D_d\leqslant J\leqslant G_d$ with
$[J:D_d]<\infty$, a unitary $X\in\U(\M^\Om)$ and a sequence
$(t_n)_n\subset\Lambda$ such that, setting $B=\vN(J)$ and
$V=(v_{t_n})_\Om$, we have $p\in\mathcal Z(B)$ and
\begin{equation}\label{eq:module}
 {\mathbb E}_\M(X^*zX)={\mathbb E}_B(z),\, \text{ for all }\, z\in\M,
 \qquad \tau(pX^*V)\ne0.
\end{equation}
\end{mainstep}

\begin{stepproof}
By Lemma~\ref{lem:filling}(3), choose a filling pair of nonseparating
curves in each component of $S\setminus d$. Denote these pairs by
$(a_{2k-1},a_{2k})$, $1\leqslant k\leqslant m/2$, where $m=2$ if
$d$ is nonseparating and $m=4$ otherwise. Consider the following
\begin{equation*}
 J=\bigcap_{i=1}^m G_{a_i}\,\text{ and }\, B=\vN(J).
\end{equation*}
From Lemma~\ref{lem:filling}(2), we have
\begin{equation*}
 D_d\leqslant J\leqslant G_d,\qquad [J:D_d]<\infty,\qquad
 \FC_{G_d}(\Gamma)\leqslant J.
\end{equation*}
Since $p\in\Q_d'\cap\M$, its  support is contained in
$\FC_{G_d}(\Gamma)$. Thus $p\in B\subset\Q_d$, whence
$p\in\mathcal Z(B)$.

\step{The two maps associated with each curve}
Let
\begin{equation*}
 \mathscr V=\{(v_{s_n})_\Om\mid (s_n)_n\in\Lambda^{\mathbb N}\}
 \qquad\text{and}\qquad \PP=\mathscr V''\subset\M^\Om.
\end{equation*}
Since $\mathscr V$ contains all constant group unitaries, we have $\M\subset\PP$.
Fix $1\leqslant i\leqslant m$. By Step~\ref{stage:4}, there exist
pairwise distinct $s_{i,n}\in\Lambda$ such that
\begin{equation*}
 \inf_n\|{\mathbb E}_{\A_{a_i}}(v_{s_{i,n}})\|_2>0.
\end{equation*}
Since $(v_{s_{i,n}})_n$ converges weakly to zero, by
Proposition~\ref{lem:unitary} there exists a sequence
$(x_i(n))_n\subset\U(\A_{a_i})$ converging weakly to zero such that
\begin{equation*}
 \tau(x_i(n)^*v_{s_{i,n}})
 =\|{\mathbb E}_{\A_{a_i}}(v_{s_{i,n}})\|_2^2,\, \text{ for all }\, n\in\mathbb N.
\end{equation*}
Let $X_i=(x_i(n))_\Om$, $Y_i={\mathbb E}_\PP(X_i)$ and
$U_i=(v_{s_{i,n}})_\Om$. Then
\begin{equation*}
 {\mathbb E}_\M(X_i)=0,\qquad
 \tau(Y_i^*U_i)=\tau(X_i^*U_i)
 =\lim_{n\to\Om}\|{\mathbb E}_{\A_{a_i}}(v_{s_{i,n}})\|_2^2>0.
\end{equation*}
In particular, $Y_i\ne0$. Since $\A_{a_i}\subset\mathcal Z(\Q_{a_i})$
and $\Q_{a_i}\subset\PP$, both $X_i$ and $Y_i$ commute with $\Q_{a_i}$.

For $Z\in\M^\Om$ and $z\in\M$, let
$\Phi_i^Z(z)={\mathbb E}_\M(X_i^*zZ)$. By
Lemma~\ref{lem:surface}(2), for every $g\in\Gamma\setminus G_{a_i}$
we have
\begin{equation*}
 D_{a_i}\cap gD_{a_i}g^{-1}=\{1\},\qquad
 [G_{a_i}:G_{a_i}\cap gG_{a_i}g^{-1}]=\infty.
\end{equation*}
Moreover, since $a_i$ is nonseparating,
$\Q_{a_i}'\cap\M=\A_{a_i}$ by Lemma~\ref{lem:surface}(3).
Thus Corollary~\ref{lem:weak}(2)--(3) and
Theorem~\ref{thm:weakmixing} give
\begin{equation}\label{eq:joint}
 \Phi_i^{X_i}(z)={\mathbb E}_{\Q_{a_i}}(z),\qquad
 \Phi_i^{Y_i}(z)={\mathbb E}_{\Q_{a_i}}(z)b_i,\, \text{ for all }\, z\in\M,
\end{equation}
where
\begin{equation*}
 b_i={\mathbb E}_\M(X_i^*Y_i)
 ={\mathbb E}_\M(Y_i^*Y_i)\in\A_{a_i}^+,\qquad
 \tau(b_i)=\|Y_i\|_2^2>0.
\end{equation*}

\step{Composing the maps}
By \eqref{eq:joint} and \eqref{eq:subgroupproj}, we have
\begin{equation*}
 \Phi_m^{X_m}\circ\cdots\circ\Phi_1^{X_1}
 ={\mathbb E}_{\Q_{a_m}}\circ\cdots\circ{\mathbb E}_{\Q_{a_1}}
 ={\mathbb E}_B.
\end{equation*}
We claim that
\begin{equation}\label{eq:positive}
 \tau\big(p(\Phi_m^{Y_m}\circ\cdots\circ\Phi_1^{Y_1})(1)\big)
 =\tau(p)\prod_{i=1}^m\tau(b_i)>0.
\end{equation}
Indeed, let $i=2k-1$ and $j=2k$. Since $a_i$ and $a_j$ intersect,
Lemma~\ref{lem:surface}(2) gives
$D_{a_i}\cap G_{a_j}=D_{a_j}\cap G_{a_i}=\{1\}$. Hence we have
\begin{equation*}
 {\mathbb E}_{\Q_{a_j}}(b_i)=\tau(b_i)1,\qquad
 {\mathbb E}_{\Q_{a_i}}(b_j)=\tau(b_j)1.
\end{equation*}
Thus, for every $z\in\Q_{a_i}\cap\Q_{a_j}$, by \eqref{eq:joint}
and the fact that $p\in B\subset\Q_{a_i}$, we get
\begin{equation*}
 \fitdisplay[\quad]{%
   (\Phi_j^{Y_j}\circ\Phi_i^{Y_i})(z)
   ={\mathbb E}_{\Q_{a_j}}(zb_i)b_j=\tau(b_i)zb_j,%
 }{%
   \tau\big(p(\Phi_j^{Y_j}\circ\Phi_i^{Y_i})(z)\big)
   =\tau(b_i)\tau\big(pz{\mathbb E}_{\Q_{a_i}}(b_j)\big)
   =\tau(pz)\tau(b_i)\tau(b_j).%
 }
\end{equation*}
Taking $z=1$ for the first pair gives \eqref{eq:positive} when $m=2$.
If $m=4$, the curves $a_3,a_4$ are disjoint from $a_2$, so
\begin{equation*}
 (\Phi_2^{Y_2}\circ\Phi_1^{Y_1})(1)
 =\tau(b_1)b_2\in\A_{a_2}\subset\Q_{a_3}\cap\Q_{a_4}.
\end{equation*}
Applying the same computation to the second pair gives
\eqref{eq:positive}.

\step{Choosing a common sequence of indices}
The multilinear form on $\PP^m$ given by
\begin{equation*}
 (Z_1,\ldots,Z_m)\mapsto
 \tau\big(p(\Phi_m^{Z_m}\circ\cdots\circ\Phi_1^{Z_1})(1)\big)
\end{equation*}
is separately normal since $(z,Z)\mapsto\Phi_i^Z(z)$ is normal in
each variable. Since $\mathscr V$ is a group generating $\PP$, its
linear span is weak$^*$-dense in $\PP$. Thus, by \eqref{eq:positive},
we can successively replace each $Y_i$ by some
$V_i=(v_{t_{i,n}})_\Om\in\mathscr V$ so that
\begin{equation*}
 \lambda=\tau\big(p(\Phi_m^{V_m}\circ\cdots\circ\Phi_1^{V_1})(1)\big)
 \ne0.
\end{equation*}
For $\mathbf n=(n_1,\ldots,n_m)\in\mathbb N^m$, consider
\begin{equation*}
 x(\mathbf n)=x_1(n_1)\cdots x_m(n_m),\qquad
 t(\mathbf n)=t_{1,n_1}\cdots t_{m,n_m}.
\end{equation*}
Taking the limits first in $n_1$, then in $n_2$, and so on, we apply
Proposition~\ref{lem:compose} simultaneously to the families
$(X_i,X_i)_i$ and $(X_i,V_i)_i$. We obtain a sequence
$(\mathbf n(k))_k\subset\mathbb N^m$ such that
\begin{equation*}
 \mathrm{w}\!-\!\lim_{k\to\infty}
 x(\mathbf n(k))^*z x(\mathbf n(k))
 ={\mathbb E}_B(z),\, \text{ for all }\, z\in\M,\qquad
 \lim_{k\to\infty}\tau\big(p x(\mathbf n(k))^*v_{t(\mathbf n(k))}\big)
 =\lambda\ne0.
\end{equation*}
Hence the elements $X=(x(\mathbf n(k)))_\Om$ and $V=(v_{t(\mathbf n(k))})_\Om$
satisfy \eqref{eq:module}.
\end{stepproof}

\begin{mainstep}{Recovery of an abelian subgroup and an exact intertwiner}
Let $d\in\CC$. For every projection $0\neq p\in\Q_d'\cap\M$,
there exist an infinite abelian subgroup $C\leqslant\Lambda$,
a homomorphism $\alpha:C\to\U(\A_d)$ and a nonzero partial isometry
$\xi\in p\M$ such that
\begin{equation}\label{eq:localgoal}
 \vN(C)\prec_\M\A_dp,\qquad
 \xi v_s=\alpha_s\xi,\, \text{ for all }\, s\in C.
\end{equation}
Moreover, as $C$ and $\alpha$ vary, the solutions of the above
intertwining equations in $L^2(\M)$ span a dense subspace of $L^2(\M)$.
\end{mainstep}

\begin{stepproof}
Fix a projection $0\neq p\in\Q_d'\cap\M$ and let $J$, $B=\vN(J)$,
$X$ and $V=(v_{t_n})_\Om$ be as in Step~\ref{stage:5}. Set
\begin{equation*}
 t=(t_n)_\Om\in\Lambda^\Om,\qquad
 \Sigma=\Lambda\cap t^{-1}\Lambda t.
\end{equation*}
Using \eqref{eq:module}, for every $u\in\U(B)$ we have
\begin{equation*}
 \|uX-Xu\|_2^2
 =2-2\operatorname{Re}\tau\big({\mathbb E}_\M(X^*u^*X)u\big)
 =2-2\operatorname{Re}\tau(u^*u)=0.
\end{equation*}
Thus $X\in B'\cap\M^\Om$. Since $\A_d\subset B$ and
$p\in\mathcal Z(B)$, setting $W=Xp=pXp$, we get
\begin{equation*}
 W\in\U(p\M^\Om p)\cap(\A_dp)',\qquad
 \tau(W^*V)=\tau(pX^*V)\ne0.
\end{equation*}

\step{Intertwining in both directions}
Since $p\in\A_d'\cap\M$, the map $\A_d\ni a\mapsto ap\in\A_dp$
is a normal surjective $*$-homomorphism. Hence one can find a
projection $0\neq z\in\A_d$ so that $\rho:\A_dz\to\A_dp$ given by $ \rho(a)=ap$, is a $*$-isomorphism; in particular, $\A_dp$ is diffuse. Thus
Proposition~\ref{lem:transfer}(1) gives
\begin{equation*}
 \A_dp\prec_\M\vN(\Sigma)\qquad\text{and}\qquad |\Sigma|=\infty.
\end{equation*}
On the other hand, by \eqref{eq:module}, for every $x\in\M$ we have
\begin{equation*}
 {\mathbb E}_\M(W^*xW)=p{\mathbb E}_B(x)p\in Bp.
\end{equation*}
Since $[J:D_d]<\infty$, choose $r_1,\ldots,r_k\in J$ such that
$J=\bigsqcup_{i=1}^k r_iD_d$. As $p\in\mathcal Z(B)$, we get
\begin{equation*}
 L^2(B)p
 =\overline{\sum_{i=1}^k u_{r_i}p(\A_dp)}^{\|\cdot\|_2}.
\end{equation*}
Thus $L^2(B)p$ has finite right $\A_dp$-dimension and
Proposition~\ref{lem:transfer}(2) yields
\begin{equation}\label{eq:reverse}
 \vN(\Sigma)\prec_\M\A_dp.
\end{equation}

\step{Finding an infinite abelian subgroup of $\Sigma$}
Since $\A_dp$ is abelian, by \eqref{eq:reverse} and
Theorem~\ref{thm:popa}(1), there is a nonzero projection
$q\in\vN(\Sigma)$ such that $q\vN(\Sigma)q$ is abelian.

\clarification{Indeed, let $\varphi:e\vN(\Sigma)e\to f(\A_dp)f$ be the
normal unital $*$-homomorphism given by Theorem~\ref{thm:popa}(1).
Write $\ker\varphi=z_0(e\vN(\Sigma)e)$ for a central projection
$z_0\in e\vN(\Sigma)e$. Then $q=e-z_0\ne0$ and $\varphi$ is injective
on $q\vN(\Sigma)q$. Since its image is abelian, so is $q\vN(\Sigma)q$.} 

Let $\FC(\Sigma)$ be the FC-radical of $\Sigma$. We claim that $\FC(\Sigma)$ is infinite.
Since $\Sigma$ is infinite, $\vN(\Sigma)$ is diffuse. Thus $q\vN(\Sigma)q
 =\mathcal Z(q\vN(\Sigma)q)
 =\mathcal Z(\vN(\Sigma))q$ is also diffuse. In particular, $\mathcal Z(\vN(\Sigma))$ is infinite
dimensional. Since the Fourier coefficients of every central element
are constant on conjugacy classes and are square summable, we have $\mathcal Z(\vN(\Sigma))\subset\vN(\FC(\Sigma))$. This yields the claim.

For every finite subset $F\subset\FC(\Sigma)$, we have $[\FC(\Sigma):C_{\FC(\Sigma)}(F)]<\infty$.
Hence we can pick inductively pairwise distinct $s_n\in\FC(\Sigma)$
so that $s_ns_j=s_js_n$ for all $j<n$. Thus
$C=\langle s_n\mid n\in\mathbb N\rangle$ is an infinite abelian
subgroup of $\Sigma$. Since $\vN(C)\subset\vN(\Sigma)$ is unital,
by \eqref{eq:reverse} and Theorem~\ref{thm:popa}(4) we get
\begin{equation*}
 \vN(C)\prec_\M\A_dp.
\end{equation*}

\step{An exact intertwining relation on $C$}
By Theorem~\ref{thm:popa}(1), there exist nonzero projections
$e\in\vN(C)$ and $f\in\A_dp$, a normal unital $*$-homomorphism
$\theta_0:e\vN(C)e\to f(\A_dp)f$ and a nonzero partial isometry
$\xi\in f\M e$ so that
\begin{equation*}
 \xi x=\theta_0(x)\xi,\, \text{ for all }\, x\in e\vN(C)e.
\end{equation*}
Since $C$ is abelian, $e\in\mathcal Z(\vN(C))$ and hence
\begin{equation*}
 \xi v_s=\xi(ev_s)=\theta_0(ev_s)\xi,\, \text{ for all }\, s\in C.
\end{equation*}
Let $f_0=\rho^{-1}(f)\in\A_dz$ and set
\begin{equation*}
 \alpha_s=\rho^{-1}(\theta_0(ev_s))+1-f_0,\, \text{ for all }\, s\in C.
\end{equation*}
Since $s\mapsto ev_s$ is a unitary representation of $C$ in
$e\vN(C)e$, it follows that $\alpha:C\to\U(\A_d)$ is a homomorphism.
Moreover, we have $f_0p=f$ and $\xi=f\xi=p\xi$, so
\begin{equation*}
 \alpha_s\xi=\alpha_sp\xi=\theta_0(ev_s)\xi=\xi v_s,\,
 \text{ for all }\, s\in C.
\end{equation*}
This proves \eqref{eq:localgoal}.

\step{Totality of the solutions}
For every infinite abelian subgroup $C\leqslant\Lambda$ and every
homomorphism $\alpha:C\to\U(\A_d)$, let
\begin{equation}\label{eq:localspace}
 H(d,C,\alpha)=
 \overline{\bigcup_{\substack{C_0\leqslant C\\{}[C:C_0]<\infty}}
 \{\eta\in L^2(\M)\mid \eta v_s=\alpha_s\eta,\, \text{ for all }\, s\in C_0\}}^{\|\cdot\|_2}.
\end{equation}
Since the intersection of two finite-index subgroups of $C$ has
finite index in $C$, the above union is a linear space. Moreover,
for every finite-index subgroup $C_0\leqslant C$ we have
\begin{equation*}
 H(d,C,\alpha)=H(d,C_0,\alpha|_{C_0}).
\end{equation*}
Denote by $p(d,C,\alpha)$ the orthogonal projection onto
$H(d,C,\alpha)$. We claim that
\begin{equation}\label{eq:total}
 \mathcal K_d:=
 \overline{\operatorname{span}}^{\|\cdot\|_2}
 \bigcup_{C,\alpha}H(d,C,\alpha)=L^2(\M).
\end{equation}
Indeed, since $\A_d\subset\mathcal Z(\Q_d)$, each $H(d,C,\alpha)$
is invariant under $L(\Q_d)$. Also, for every $t\in\Lambda$, we have
\begin{equation*}
 H(d,C,\alpha)v_t=H(d,t^{-1}Ct,\alpha^t),\qquad
 \alpha^t_{t^{-1}st}=\alpha_s,\, \text{ for all }\, s\in C.
\end{equation*}
Thus $\mathcal K_d$ is invariant under both $L(\Q_d)$ and $R(\M)$.
Consequently, the orthogonal projection onto $\mathcal K_d^\perp$
belongs to
\begin{equation*}
 L(\Q_d)'\cap R(\M)'=L(\Q_d'\cap\M).
\end{equation*}
If $\mathcal K_d\ne L^2(\M)$, then $\mathcal K_d^\perp=p_0L^2(\M)$
for some nonzero projection $p_0\in\Q_d'\cap\M$. Applying
\eqref{eq:localgoal} to $p_0$, we obtain $C,\alpha$ and a nonzero
partial isometry $\xi\in p_0\M$ such that
\begin{equation*}
 \widehat\xi\in H(d,C,\alpha)\cap\mathcal K_d^\perp=\{0\},
\end{equation*}
a contradiction. This proves \eqref{eq:total}. Since each $C_0$ in
\eqref{eq:localspace} is infinite, the last assertion follows by
considering the pairs $(C_0,\alpha|_{C_0})$.
\end{stepproof}

\begin{mainstep}{Comparison of curves over a common subgroup}\label{sec:compare}
For every $a,b\in\CC$, let
\begin{equation}\label{eq:q}
 q_{a,b}=\bigvee_{C,\alpha,\beta}
 p(a,C,\alpha)\otimes p(b,C,\beta),
\end{equation}
where $C\leqslant\Lambda$ ranges over all infinite abelian subgroups
and $\alpha:C\to\U(\A_a)$ and $\beta:C\to\U(\A_b)$ range over all
homomorphisms with the same domain $C$. Then $q_{a,b}\in R(\mathcal D)'$
and, denoting by $\mathcal S$ the tensor flip on $\HH$,  for all $g,h\in \Gamma$, we have
\begin{equation}\label{eq:cov}
 L(u_g\otimes u_h)q_{a,b}L(u_g\otimes u_h)^*=q_{ga,hb},\qquad
 \mathcal S q_{a,b}\mathcal S^*=q_{b,a}.
\end{equation}
Moreover, for all $a,b,c,f\in\CC$ we have
\begin{equation}\label{eq:incidence}
 q_{a,b}q_{c,f}\ne0\quad\Longrightarrow\quad
 \big(a=c\Longleftrightarrow b=f\big)
 \,\text{ and }\, \big(i(a,c)=0\Longleftrightarrow i(b,f)=0\big).
\end{equation}
If $i(a,c)=0$ or $i(b,f)=0$, then $q_{a,b}$ and $q_{c,f}$ commute.
\end{mainstep}

\begin{stepproof}
By Step~\ref{stage:6}, for every $t\in\Lambda$ we have
\begin{equation*}
 H(a,C,\alpha)v_t=H(a,t^{-1}Ct,\alpha^t),\qquad
 \alpha^t_{t^{-1}st}=\alpha_s,\, \text{ for all }\, s\in C.
\end{equation*}
Thus conjugation by $R(\Delta(v_t))=R(v_t)\otimes R(v_t)$
permutes the projections in \eqref{eq:q}. Hence $q_{a,b}\in R(\mathcal D)'$.
Similarly, since $u_g\A_a u_g^*=\A_{ga}$, we have
\begin{equation*}
 u_gH(a,C,\alpha)=H(ga,C,\Ad(u_g)\circ\alpha).
\end{equation*}
Applying this identity in both coordinates gives the first equality
in \eqref{eq:cov}. The second follows directly from \eqref{eq:q}.

\step{Orthogonality of the translates}
For every infinite abelian subgroup $C\leqslant\Lambda$, let
\begin{equation*}
 K_C=\{t\in\Lambda\mid [C:C_C(t)]<\infty\},
 \qquad C_C(t)=\{s\in C\mid st=ts\}.
\end{equation*}
Thus $t\in K_C$ if and only if $t$ commutes with a finite-index
subgroup of $C$. It follows that $K_C\leqslant\Lambda$ and
$K_{C_0}=K_C$ for every finite-index subgroup $C_0\leqslant C$.

Let $H=H(a,C,\alpha)$ and $p=p(a,C,\alpha)$. For every $s\in C$,
the equation $\xi v_s=\alpha_s\xi$ is equivalent to
$L(\alpha_s)R(v_s^*)\xi=\xi$. Taking the projections onto the common
fixed vectors and then their join as in \eqref{eq:localspace}, we get
\begin{equation*}
 p\in L(\A_a)\vee R(\vN(C))\subset L(\Q_a)'.
\end{equation*}
If $t\in K_C$, by Step~\ref{stage:6} we also have
\begin{equation*}
 p=p(a,C_C(t),\alpha|_{C_C(t)})
 \in L(\A_a)\vee R(\vN(C_C(t)))\subset\{R(v_t)\}'.
\end{equation*}
In particular, $p\in L(\Q_a)'\cap R(\vN(K_C))'$.

We claim that
\begin{equation}\label{eq:localtranslates}
 u_gH\perp u_hH,\, \text{ whenever }\, gG_a\ne hG_a,\qquad
 Hv_t\perp Hv_r,\, \text{ whenever }\, K_Ct\ne K_Cr.
\end{equation}
By \eqref{eq:localspace}, it suffices to consider $\xi,\eta\in H$
such that, for some finite-index subgroup $C_0\leqslant C$,
\begin{equation*}
 \xi v_s=\alpha_s\xi,\qquad \eta v_s=\alpha_s\eta,\, \text{ for all }\, s\in C_0.
\end{equation*}
For every $t\in\Lambda$ and $s\in C_0$ we have
\begin{equation*}
 \langle\xi v_t,\eta\rangle
 =\langle\xi v_tv_s,\eta v_s\rangle
 =\langle\alpha_s\xi v_{s^{-1}ts},\alpha_s\eta\rangle
 =\langle\xi v_{s^{-1}ts},\eta\rangle.
\end{equation*}
If $t\notin K_C$, then $\{s^{-1}ts\mid s\in C_0\}$ is infinite.
Since the matrix coefficients of the right regular representation
vanish at infinity, $\langle\xi v_t,\eta\rangle=0$. This proves
the second assertion of \eqref{eq:localtranslates}.

Let $e\in\A_a$ be the smallest projection satisfying
$e\xi=\xi$ and $e\eta=\eta$. We claim that
\begin{equation}\label{eq:weakalpha}
 \alpha_s e\to0\,\text{weakly as }\, s\to\infty\text{ in }C_0.
\end{equation}
Indeed, since $\alpha_s e\xi=\xi v_s$ and $\alpha_s e\eta=\eta v_s$
converge weakly to zero, every weak operator cluster point
$x\in\A_a e$ of $(\alpha_s e)_{s\in C_0}$ at infinity satisfies
$x\xi=x\eta=0$. Hence $e-\supp(|x|)$ fixes both $\xi$ and $\eta$.
By the minimality of $e$, we get $x=0$, proving \eqref{eq:weakalpha}.

Now let $g\notin G_a$. Since $D_a\cap gD_ag^{-1}=\{1\}$ by
Lemma~\ref{lem:surface}(2), applying Corollary~\ref{lem:weak}(1)
to $D_a\leqslant G_a\leqslant\Gamma$ and using \eqref{eq:weakalpha},
we obtain
\begin{equation*}
 \langle u_g\xi,\eta\rangle
 =\langle u_g\xi v_s,\eta v_s\rangle
 =\langle(\alpha_s e)^*u_g(\alpha_s e)\xi,\eta\rangle
 \to0,\, \text{ as }\, s\to\infty\text{ in }C_0.
\end{equation*}
This proves the first assertion of \eqref{eq:localtranslates}.
Consequently,
\begin{equation*}
 \sum_{gG_a\in\Gamma/G_a}L(u_g)pL(u_g)^*\leqslant1,\qquad
 \sum_{K_Ct\in K_C\backslash\Lambda}R(v_t)pR(v_t)^*\leqslant1.
\end{equation*}
Evaluating both sums at $\widehat1$ and using the inverse coset
representatives in \eqref{eq:moduletrace}, we get
\begin{equation}\label{eq:localdimensions}
 \Tr^\ell_{G_a}(p)\leqslant1,\qquad
 \Tr^r_{K_C}(p)\leqslant1.
\end{equation}

\step{Recognizing equality and disjointness of curves}
Let $p=p(a,C,\alpha)$ and $p'=p(b,C',\beta)$ satisfy $pp'\ne0$.
We claim that
\begin{equation}\label{eq:overlap}
 a=b\Longleftrightarrow
 K_C\text{ and }K_{C'}\text{ are commensurable},\qquad
 i(a,b)=0\Longleftrightarrow [C':C'\cap K_C]<\infty.
\end{equation}
Set $K=K_C\cap K_{C'}$. Assume first that $a=b$ and let
$F\subset K_{C'}$ be a finite set such that the cosets $K_Ct$,
$t\in F$, are pairwise distinct. Since $R(v_t)$ commutes with $p'$ and belongs
to $L(\Q_a)'$ for every $t\in F$, by \eqref{eq:localtranslates} and
\eqref{eq:localdimensions} we get
\begin{equation*}
 |F|\Tr^\ell_{G_a}(p'pp')
 =\sum_{t\in F}\Tr^\ell_{G_a}\big(p'R(v_t)pR(v_t)^*p'\big)
 \leqslant\Tr^\ell_{G_a}(p')\leqslant1.
\end{equation*}
Since $p'pp'\ne0$, it follows that $[K_{C'}:K]<\infty$.
Interchanging $p$ and $p'$ gives $[K_C:K]<\infty$.

Conversely, assume that $K_C$ and $K_{C'}$ are commensurable.
By \eqref{eq:localdimensions} and finite-index restriction,
\begin{equation*}
 \Tr^r_K(p')=[K_{C'}:K]\Tr^r_{K_{C'}}(p')<\infty.
\end{equation*}
Let $F\subset G_b$ be a finite set such that the cosets $gG_a$,
$g\in F$, are pairwise distinct. Since $p'$ commutes with $L(u_g)$
for all $g\in F$, the same argument gives
\begin{equation*}
 |F|\Tr^r_K(p'pp')
 =\sum_{g\in F}\Tr^r_K\big(p'L(u_g)pL(u_g)^*p'\big)
 \leqslant\Tr^r_K(p')<\infty.
\end{equation*}
Thus $[G_b:G_b\cap G_a]<\infty$. Hence the $G_b$-orbit of $a$ is
finite and Lemma~\ref{lem:surface}(2) gives $a=b$.

\step{The disjointness criterion}
Since $pp'\ne0$, by \eqref{eq:localspace} we can choose
$\eta\in H(b,C',\beta)$ and a finite-index subgroup $C'_0\leqslant C'$
such that
\begin{equation*}
 \zeta=p\eta\ne0,\qquad
 \eta v_s=\beta_s\eta,\, \text{ for all }\, s\in C'_0.
\end{equation*}
For every $s\in C'_0$, let $\zeta_s=\beta_s^*\zeta v_s$. Then
\begin{equation}\label{eq:constant-pairing}
 \langle\zeta_s,\eta\rangle
 =\langle\zeta v_s,\beta_s\eta\rangle
 =\langle\zeta v_s,\eta v_s\rangle=\|\zeta\|_2^2>0.
\end{equation}

Assume that $i(a,b)=0$. Then $\A_b\subset\Q_a$ and hence
$\beta_s^*\zeta\in H$ for all $s\in C'_0$. Thus $\zeta_s\in Hv_s$.
By \eqref{eq:localtranslates}, the vectors $\zeta_s$ corresponding
to distinct cosets $K_Cs$ are orthogonal. Since
$\|\zeta_s\|_2=\|\zeta\|_2$, Bessel's inequality and
\eqref{eq:constant-pairing} give
\begin{equation*}
 [C'_0:C'_0\cap K_C]\|\zeta\|_2^2\leqslant\|\eta\|_2^2.
\end{equation*}
Consequently, $[C':C'\cap K_C]<\infty$.

Conversely, assume that $[C':C'\cap K_C]<\infty$. Replacing $C'_0$
by $C'_0\cap K_C$, we may assume that $C'_0\leqslant K_C$.
In particular, $\zeta v_s\in H$ for every $s\in C'_0$.
If $i(a,b)>0$, then $D_b\cap G_a=\{1\}$ by
Lemma~\ref{lem:surface}(2). Thus \eqref{eq:localtranslates} gives
$pL(u_{T_b^n})p=0$ for every $n\in\Z\setminus\{0\}$. By normality,
\begin{equation*}
 pL(x)p=\tau(x)p,\, \text{ for all }\, x\in\A_b.
\end{equation*}
Therefore, for every fixed $r\in C'_0$, we have
\begin{equation*}
 \langle\zeta_s,\zeta_r\rangle
 =\langle\beta_r\beta_s^*\zeta v_s,\zeta v_r\rangle
 =\tau(\beta_r\beta_s^*)\langle\zeta v_s,\zeta v_r\rangle
 \to0,\, \text{ as }\, s\to\infty\text{ in }C'_0.
\end{equation*}
As in the proof of Proposition~\ref{lem:transfer}, it follows that
$\zeta_s\to0$ weakly, contradicting \eqref{eq:constant-pairing}.
This proves \eqref{eq:overlap}.

We also claim that $p$ and $p'$ commute whenever $i(a,b)=0$.
Indeed, if $pp'\ne0$, by \eqref{eq:overlap} the subgroup
$C'_1=C'\cap K_C$ has finite index in $C'$. Hence
\begin{equation*}
 p'=p(b,C'_1,\beta|_{C'_1})
 \in L(\A_b)\vee R(\vN(C'_1))
 \subset L(\Q_a)\vee R(\vN(K_C))\subset\{p\}'.
\end{equation*}
If $pp'=0$, the assertion is immediate.

\step{Comparing the two coordinates}
Assume that $q_{a,b}q_{c,f}\ne0$. By \eqref{eq:q}, there exist
infinite abelian subgroups $C,C'\leqslant\Lambda$ and homomorphisms
$\alpha,\beta,\alpha',\beta'$ as in \eqref{eq:q} such that
\begin{equation*}
 p(a,C,\alpha)p(c,C',\alpha')\ne0,\qquad
 p(b,C,\beta)p(f,C',\beta')\ne0.
\end{equation*}
Applying \eqref{eq:overlap} in both coordinates, we obtain
\begin{equation*}
 \fitdisplay[\qquad]{%
   a=c\Leftrightarrow
   K_C\text{ and }K_{C'}\text{ are commensurable}
   \Leftrightarrow b=f,%
 }{%
   i(a,c)=0\Leftrightarrow
   [C':C'\cap K_C]<\infty
   \Leftrightarrow i(b,f)=0.%
 }
\end{equation*}
This proves \eqref{eq:incidence}.

Finally, assume that $i(a,c)=0$ or $i(b,f)=0$. Any two tensor
projections in the respective joins in \eqref{eq:q} are either
orthogonal or, by the preceding argument, commute in both coordinates.
Thus $q_{a,b}$ and $q_{c,f}$ commute. The same argument shows that
both \eqref{eq:incidence} and the commutation assertion hold when
either join is taken over an arbitrary subfamily.
\end{stepproof}

When $\Lambda=\Gamma$ and $v_g=u_g$ for all $g\in\Gamma$, we have
\begin{equation*}
 q_{a,b}(\widehat{u_g}\otimes\widehat{u_h})
 =1_{\{g^{-1}a=h^{-1}b\}}\,\widehat{u_g}\otimes\widehat{u_h}.
\end{equation*}
Indeed, let $c=g^{-1}a$ and $b_0=hc$. Taking $C=D_c$,
$\alpha_s=u_gu_su_g^*$ and $\beta_s=u_hu_su_h^*$ in \eqref{eq:q}
gives $\widehat{u_g}\otimes\widehat{u_h}\in\Ran q_{a,b_0}$.
For $b\ne b_0$, we have $q_{a,b}q_{a,b_0}=0$ by \eqref{eq:incidence}.

\begin{mainstep}{Proving completeness in both coordinates}\label{sec:full}
For every $a,b\in\CC$, we have
\begin{equation}\label{eq:full}
 \sum_{f\in\CC}q_{a,f}=1=\sum_{c\in\CC}q_{c,b}.
\end{equation}
\end{mainstep}

\begin{stepproof}
By \eqref{eq:incidence}, the projections in each row and each column
of $(q_{a,b})_{a,b\in\CC}$ are mutually orthogonal. For every
$a\in\CC$, let
\begin{equation*}
 r_a=\sum_{b\in\CC}q_{a,b}.
\end{equation*}
By \eqref{eq:total}, there exist $C,\alpha$ such that
$p(a,C,\alpha)\ne0$. Hence
\begin{equation*}
 0\ne p(a,C,\alpha)\otimes p(a,C,\alpha)
 \leqslant q_{a,a}\leqslant r_a.
\end{equation*}
Moreover, by Step~\ref{stage:7}, $r_a$ and $r_d$ commute whenever
$i(a,d)=0$.

\step{Filling the complement of a curve}
Let $d\in\CC$ and denote by $Y_1,\ldots,Y_m$ the components of
$S\setminus d$, where $m\in\{1,2\}$. For every $1\leqslant i\leqslant m$,
let $(a_i,a_{m+i})$ be a filling pair in $Y_i$. We claim that
\begin{equation}\label{eq:fillrows}
 (1-r_d)r_{a_1}\cdots r_{a_m}r_{a_{m+1}}\cdots r_{a_{2m}}=0.
\end{equation}

For every $1\leqslant i\leqslant 2m$, choose $b_i\in\CC$ and a
projection $P_i=p_i\otimes p'_i$ occurring in the join defining
$q_{a_i,b_i}$ in \eqref{eq:q}. Thus
\begin{equation*}
 p_i=p(a_i,C_i,\alpha_i),\qquad p'_i=p(b_i,C_i,\beta_i).
\end{equation*}
Set
\begin{equation*}
 U=p_1\cdots p_{2m},\qquad V=p'_1\cdots p'_{2m},\qquad
 J=\bigcap_{i=1}^{2m}G_{a_i},\quad
 J'=\bigcap_{i=1}^{2m}G_{b_i},\quad
 K=\bigcap_{i=1}^{2m}K_{C_i}.
\end{equation*}
We first show that
\begin{equation}\label{eq:filltensors}
 (1-r_d)P_1\cdots P_{2m}=(1-r_d)(U\otimes V)=0.
\end{equation}
We may assume that $U\ne0$ and $V\ne0$.

For every $i$, \eqref{eq:localtranslates} gives
\begin{equation*}
 \sum_{gG_{a_i}\in\Gamma/G_{a_i}}L(u_g)p_iL(u_g)^*\leqslant1,
 \qquad
 \sum_{gG_{b_i}\in\Gamma/G_{b_i}}L(u_g)p'_iL(u_g)^*\leqslant1.
\end{equation*}
We apply Lemma~\ref{lem:sum} to each family of projections.
Evaluating the resulting inequalities at $\widehat1$ and using
\eqref{eq:moduletrace}, we get
\begin{equation}\label{eq:producttraces}
 \Tr^\ell_J(UU^*)\leqslant1,\qquad
 \Tr^\ell_{J'}(VV^*)\leqslant1.
\end{equation}
Since $D_d\leqslant J$ and $[J:D_d]<\infty$ by
Lemma~\ref{lem:filling}(2), it follows that
\begin{equation}\label{eq:twisttrace}
 \Tr^\ell_{D_d}(UU^*)=[J:D_d]\Tr^\ell_J(UU^*)<\infty.
\end{equation}

\step{Finding a common disjoint curve in the second coordinate}
Since $U\ne0$, by \eqref{eq:total} there exists $p=p(d,C,\alpha)$
such that $pU\ne0$. As $i(d,a_i)=0$ for every $i$, by
Step~\ref{stage:7} we have $pp_i=p_ip$ and hence $pp_i\ne0$
for every $i$. Applying \eqref{eq:overlap} to $p_i$ and $p$, we get
\begin{equation*}
 [C:C\cap K_{C_i}]<\infty,\, \text{ for all }\, i,\qquad
 [C:C\cap K]\leqslant\prod_{i=1}^{2m}[C:C\cap K_{C_i}]<\infty.
\end{equation*}
In particular, $K$ is infinite.

We claim that $J'$ is infinite. Otherwise, since $\Tr^\ell_{\{1\}}$
is the usual operator trace on $L^2(\M)$, by \eqref{eq:producttraces}
we have
\begin{equation*}
 \sum_{t\in\Lambda}\|V^*\widehat{v_t}\|_2^2
 =\Tr^\ell_{\{1\}}(VV^*)
 =|J'|\Tr^\ell_{J'}(VV^*)\leqslant |J'|<\infty.
\end{equation*}
On the other hand, since $p'_i\in R(\vN(K_{C_i}))'$ for every $i$,
we have $V^*\in R(\vN(K))'$. Thus
\begin{equation*}
 \|V^*\widehat{v_{ts}}\|_2
 =\|R(v_s)V^*\widehat{v_t}\|_2
 =\|V^*\widehat{v_t}\|_2,\, \text{ for all }\, t\in\Lambda,\ s\in K.
\end{equation*}
Since $K$ is infinite, this implies that $V=0$, a contradiction.
Hence $J'$ is infinite and Lemma~\ref{lem:filling}(1) implies that
$b_1,\ldots,b_{2m}$ do not fill $S$. Thus there exists $e\in\CC$
such that
\begin{equation*}
 i(e,b_i)=0,\, \text{ for all }\, 1\leqslant i\leqslant 2m.
\end{equation*}

\step{Using the same subgroup in both coordinates}
Let $p'=p(e,C',\beta)$ be arbitrary. Since $i(e,b_i)=0$ for all
$i$, by Step~\ref{stage:7} we have $p'p'_i=p'_ip'$ and hence
$p'V=Vp'$. Assume that $p'V\ne0$. Then $p'_ip'\ne0$ for every $i$.
Let $C'_0=C'\cap K$. Applying \eqref{eq:overlap} to $p'_i$ and $p'$
and using Step~\ref{stage:6}, we get
\begin{equation*}
 [C':C'_0]<\infty,\qquad
 p'=p(e,C'_0,\beta|_{C'_0}).
\end{equation*}

Since $D_d\leqslant J$ and $C'_0\leqslant K$, by Step~\ref{stage:7}
and \eqref{eq:twisttrace} we have
\begin{equation*}
 UU^*\in L(\A_d)'\cap R(\vN(C'_0))',
 \qquad \Tr^\ell_{\A_d}(UU^*)<\infty.
\end{equation*}
Applying Lemma~\ref{lem:spectral} to $UU^*$ and the infinite abelian
group $C'_0$, we obtain
\begin{equation*}
 \overline{\Ran U}=\overline{\Ran(UU^*)}
 \subseteq\overline{\operatorname{span}}^{\|\cdot\|_2}
 \bigcup_{\gamma\in\operatorname{Hom}(C'_0,\U(\A_d))}
 H(d,C'_0,\gamma).
\end{equation*}
Since $\Ran(Vp')\subseteq H(e,C'_0,\beta|_{C'_0})$, by
\eqref{eq:q} it follows that
\begin{equation*}
 \Ran(U\otimes Vp')\subseteq\Ran q_{d,e}.
\end{equation*}
Consequently, for every $p'=p(e,C',\beta)$, including those
satisfying $p'V=0$, we have
\begin{equation*}
 (1-q_{d,e})(U\otimes V)(1\otimes p')=0.
\end{equation*}
Since $\bigvee_{C',\beta}p(e,C',\beta)=1$ by \eqref{eq:total},
we obtain $(1-q_{d,e})(U\otimes V)=0$. As $q_{d,e}\leqslant r_d$,
this proves \eqref{eq:filltensors}.

\step{Passing to the joins}
By our choice of the filling pairs, the curves $a_1,\ldots,a_m$
are pairwise disjoint, and so are $a_{m+1},\ldots,a_{2m}$.
Moreover, all these curves are disjoint from $d$. Thus, by
Step~\ref{stage:7}, both
\begin{equation*}
 (1-r_d)P_1\cdots P_m
 \qquad\text{and}\qquad P_{m+1}\cdots P_{2m}
\end{equation*}
are products of commuting projections. By \eqref{eq:filltensors},
these two projections are orthogonal for every choice of the $P_i$.

Recall that if a projection $f$ commutes with every member of a
family of projections $(e_j)_j$, then
$f(\bigvee_j e_j)=\bigvee_j fe_j$. Thus, taking the joins over
the two families independently and using $\bigvee_{P_i}P_i=r_{a_i}$,
we get
\begin{equation*}
 (1-r_d)r_{a_1}\cdots r_{a_m}
 \perp r_{a_{m+1}}\cdots r_{a_{2m}}.
\end{equation*}
This proves \eqref{eq:fillrows}.

\step{The finite trace argument}
By \eqref{eq:cov}, for all $g,h\in\Gamma$ and $a\in\CC$ we have
\begin{equation*}
 L(u_g\otimes u_h)r_aL(u_g\otimes u_h)^*
 =\sum_{b\in\CC}q_{ga,hb}=r_{ga}.
\end{equation*}
In particular, $r_a$ commutes with $L(1\otimes\M)$. Since
$r_a\in R(\mathcal D)'$, we get
\begin{equation*}
 r_a,\ L(u_g\otimes1)\in
 \mathcal R:=\big(R(\mathcal D)\cup L(1\otimes\M)\big)'.
\end{equation*}
By \eqref{eq:finiteR}, $\mathcal R$ is finite. Let $\tau_{\mathcal R}$
be a faithful normal tracial state on $\mathcal R$.

Let $a,d\in\CC$ be distinct disjoint nonseparating curves. By
Lemma~\ref{lem:filling}(1), there exists a sequence $(h_j)_j\subset G_d$
such that any two of the curves $c_j=h_ja$ fill $S\setminus d$.
Since $r_d$ commutes with every $r_{c_j}$, by \eqref{eq:fillrows}
the projections
\begin{equation*}
 (1-r_d)r_{c_j}
 =L(u_{h_j}\otimes1)(1-r_d)r_aL(u_{h_j}\otimes1)^*
\end{equation*}
are pairwise orthogonal. Hence, for every $n\geqslant1$,
\begin{equation*}
 n\tau_{\mathcal R}((1-r_d)r_a)
 =\sum_{j=1}^n\tau_{\mathcal R}((1-r_d)r_{c_j})
 \leqslant1.
\end{equation*}
It follows that $r_a\leqslant r_d$ and, by symmetry, $r_a=r_d$.

By Lemma~\ref{lem:surface}(1), the disjointness graph of
nonseparating curves is connected. Thus there exists a nonzero
projection $r$ such that $r_a=r$ for every nonseparating curve $a$.
By covariance and \eqref{eq:diagcomm}, we get
\begin{equation*}
 r\in L(\N)'\cap R(\mathcal D)'=\C1,
\end{equation*}
and hence $r=1$.

If $d$ is separating, Lemma~\ref{lem:filling}(3) allows us to choose
the filling pairs $(a_1,a_3)$ and $(a_2,a_4)$ in
the two components of $S\setminus d$ so that all four curves are
nonseparating. Thus \eqref{eq:fillrows} gives
\begin{equation*}
 1-r_d=(1-r_d)r_{a_1}r_{a_2}r_{a_3}r_{a_4}=0.
\end{equation*}
This proves the first equality in \eqref{eq:full}. Finally, by
\eqref{eq:cov}, for every $b\in\CC$ we have
\begin{equation*}
 \sum_{c\in\CC}q_{c,b}=\mathcal S r_b\mathcal S^*=1.\qedhere
\end{equation*}
\end{stepproof}

\begin{mainstep}{Matching of the generating twists}\label{sec:orient}
Let $F\subset\CC$ be the Humphries system from
Lemma~\ref{lem:surface}(1). There exist curves $c_a\in\CC$, $a\in F$,
a sign $\varepsilon\in\{-1,1\}$ and a nonzero projection
$P\in R(\mathcal D)'$ such that
\begin{equation}\label{eq:orient}
 P=\prod_{a\in F}q_{a,c_a},\qquad
 [P,L(u_{T_a}\otimes u_{T_{c_a}^{\varepsilon}})]=0,\,
 \text{ for all }\, a\in F.
\end{equation}
Moreover,
\begin{equation}\label{eq:Pfinite}
 0<\Tr_{\mathcal D}(P)\leqslant1.
\end{equation}
\end{mainstep}

\begin{stepproof}
We first show that whenever $x,y\in\CC$ satisfy $i(x,y)=1$, for all
$X,Y\in\CC$ we have
\begin{equation}\label{eq:adjacent}
 [q_{x,X},q_{y,Y}]=0,\qquad
 q_{x,X}q_{y,Y}\ne0\quad\Longrightarrow\quad i(X,Y)=1.
\end{equation}

\step{Restricting to a one-holed torus}
Let $U\subset S$ be a one-holed torus with boundary $c$ and let
$d\in\CC$ be such that $Q=q_{c,d}\ne0$. By Step~\ref{stage:7},
$Q$ commutes with $q_{x,X}$ for all $x\in\CC(U)$ and $X\in\CC$.

Fix $x\in\CC(U)$. Since $\sum_{X\in\CC}Qq_{x,X}=Q\ne0$ by
\eqref{eq:full}, we can choose $X\in\CC$ such that $Qq_{x,X}\ne0$.
For any such $X$ and every $y\in\CC(U)\setminus\{x\}$, another
application of \eqref{eq:full} gives $Y\in\CC$ such that
\begin{equation*}
 0\ne Qq_{x,X}q_{y,Y}=q_{x,X}q_{y,Y}Q.
\end{equation*}
Since $i(x,y)>0$, by \eqref{eq:incidence} we get
\begin{equation*}
 X,Y\ne d,\qquad i(X,d)=i(Y,d)=0,\qquad i(X,Y)>0.
\end{equation*}
Thus $X,Y$ lie in the same component $V$ of $S\setminus d$.
If $V$ has complexity greater than one, by
Lemma~\ref{lem:toruscomponent} there exists $Z\in\CC(V)$ such that
$Z\ne X$, $i(Z,X)=0$ and $i(Z,Y)>0$. Since $\sum_zq_{z,Z}=1$,
there exists $z\in\CC$ such that
\begin{equation*}
 0\ne q_{x,X}Qq_{z,Z}Qq_{y,Y}
 =Qq_{x,X}q_{z,Z}q_{y,Y}Q.
\end{equation*}
Applying \eqref{eq:incidence} to the consecutive factors in these
two expressions gives
\begin{equation*}
 z\notin\{c,x\},\qquad i(z,c)=i(z,x)=0,\qquad i(z,y)>0.
\end{equation*}
Hence $z\in\CC(U)$, contradicting the fact that any two distinct
curves in $\CC(U)$ intersect.

Thus $V$ is the unique one-holed torus cut off by $d$, by
Lemma~\ref{lem:toruscomponent}. Applying the same argument after
the tensor flip, we obtain
\begin{equation*}
 Qq_{x,X}\ne0\quad\Longrightarrow\quad
 \big(x\in\CC(U)\ \Longleftrightarrow\ X\in\CC(V)\big).
\end{equation*}
Consequently, setting $p_{x,X}=Qq_{x,X}$ for $x\in\CC(U)$ and
$X\in\CC(V)$, by \eqref{eq:full} we have
\begin{equation}\label{eq:toruspartitions}
 \sum_{Y\in\CC(V)}p_{x,Y}=Q=\sum_{y\in\CC(U)}p_{y,X}.
\end{equation}

\step{Preserving intersection number one}
Assume that $p_{x,X}p_{y,Y}\ne0$ and $i(x,y)=1$.
By Lemma~\ref{lem:torusarcs}, there exist distinct disjoint curves
$b_1,b_2$ crossing $c$ such that $i(b_1,x)=i(b_2,y)=0$.
Using \eqref{eq:full} successively for the rows of $b_1$ and $b_2$,
we find $B_1,B_2\in\CC$ such that
\begin{equation*}
 0\ne Qq_{x,X}q_{b_1,B_1}q_{b_2,B_2}q_{y,Y}Q
 =q_{x,X}Qq_{b_1,B_1}q_{b_2,B_2}Qq_{y,Y}.
\end{equation*}
By \eqref{eq:incidence}, we have $X\ne Y$ and the first expression gives
\begin{equation*}
 B_1\ne B_2,\qquad i(B_1,B_2)=i(B_1,X)=i(B_2,Y)=0,
\end{equation*}
while the second gives $i(B_1,d)>0$ and $i(B_2,d)>0$.
Applying Lemma~\ref{lem:torusarcs} in $V$, we get $i(X,Y)=1$.
By the tensor flip, the converse holds as well. Thus
\begin{equation}\label{eq:torusadjacency}
 p_{x,X}p_{y,Y}\ne0\quad\Longrightarrow\quad
 \big(i(x,y)=1\ \Longleftrightarrow\ i(X,Y)=1\big).
\end{equation}

\step{Commutation of the rows corresponding to adjacent slopes}
Identify $\CC(U)$ and $\CC(V)$ with $\widehat{\mathbb Q}$ and use
the notation of Lemma~\ref{lem:fareycounts}. Fix adjacent slopes
$x,y$ in $U$ and a slope $\alpha$ in $V$. To show that $p_{y,\alpha}$
commutes with every projection in the row of $x$, it suffices to show
that
\begin{equation*}
 p_{x,\beta}p_{y,\alpha}p_{x,\beta'}=0,\, \text{ whenever }\, \beta\ne\beta'.
\end{equation*}
By \eqref{eq:torusadjacency}, we may assume that
$\beta,\beta'\in N(\alpha)$. Choose coordinates in the two tori
such that $x=\infty$ and $\alpha=\infty$. Then $y,\beta,\beta'\in\Z$.
For every $k\in\Z$, set
\begin{equation*}
 A_k=p_{\infty,\beta}p_{k,\infty}p_{\infty,\beta'}.
\end{equation*}
By \eqref{eq:toruspartitions} and \eqref{eq:torusadjacency},
\begin{equation}\label{eq:neighborsums}
 \sum_{j\in N(k)}p_{j,\infty}
 =\sum_{\gamma\in\Z}p_{k,\gamma}.
\end{equation}
Indeed, denoting the two projections by $A$ and $B$, respectively,
\eqref{eq:torusadjacency} gives $A(Q-B)=(Q-A)B=0$, whence $A=AB=B$.

Multiply \eqref{eq:neighborsums} on the left by $p_{\infty,\beta}$
and on the right by $p_{\infty,\beta'}$. Since
$N(\infty)\cap N(k)=\{k-1,k+1\}$, by \eqref{eq:torusadjacency} we get
\begin{equation*}
 A_{k-1}+A_{k+1}
 =\sum_{\gamma\in\Z\cap N(\beta)\cap N(\beta')}
 p_{\infty,\beta}p_{k,\gamma}p_{\infty,\beta'}.
\end{equation*}
If $\beta,\beta'$ have no common neighbor in $\Z$, then
$A_{k-1}+A_{k+1}=0$ for all $k\in\Z$. Otherwise, since $\infty$
is also a common neighbor, by Lemma~\ref{lem:fareycounts} there
exists $\gamma_0\in\Z$ such that
$N(\beta)\cap N(\beta')=\{\infty,\gamma_0\}$. In this case,
\begin{equation*}
 0=p_{\infty,\beta}Qp_{\infty,\beta'}
 =A_k+p_{\infty,\beta}p_{k,\gamma_0}p_{\infty,\beta'}
   =A_{k-1}+A_k+A_{k+1}.
\end{equation*}
Thus $A_{k+4}=A_k$ in the first case and $A_{k+3}=A_k$ in the
second. Since the projections $(p_{k,\infty})_{k\in\Z}$ are
pairwise orthogonal, $A_k\to0$ strongly as $k\to\infty$.
Hence $A_k=0$ for every $k\in\Z$, proving the desired commutation.

For arbitrary $x,y\in\CC$ with $i(x,y)=1$, let $U$ be a regular
neighborhood of $x\cup y$ and let $c=\partial U$. Since the
projections $(q_{c,d})_{d\in\CC}$ sum to $1$ and commute with
both rows, the preceding two arguments give \eqref{eq:adjacent}.

\step{Consistency of the twist signs}
Let $i(x,y)=1$. For $X,Y\in\CC$ such that $E=q_{x,X}q_{y,Y}\ne0$,
we claim that
\begin{equation}\label{eq:twistchoices}
 E=Eq_{T_x y,T_X Y}+Eq_{T_x y,T_X^{-1}Y}.
\end{equation}
Indeed, the rows corresponding to $x,y,T_x y$ commute pairwise by
\eqref{eq:adjacent}. If $Eq_{T_x y,Z}\ne0$, choose $d\in\CC$ such
that $q_{c,d}Eq_{T_x y,Z}\ne0$, where $c$ is as above.
Then $X,Y,Z$ lie in the same one-holed torus cut off by $d$ and
\begin{equation*}
 i(X,Y)=i(X,Z)=i(Y,Z)=1.
\end{equation*}
By Lemma~\ref{lem:twistsigns}, $Z\in\{T_X Y,T_X^{-1}Y\}$.
Thus \eqref{eq:twistchoices} follows from \eqref{eq:full}.

For $\delta\in\{-1,1\}$, let
\begin{equation*}
 s_{xy}(\delta)=\sum_{i(X,Y)=1}
 q_{x,X}q_{y,Y}q_{T_x y,T_X^\delta Y}.
\end{equation*}
The summands are mutually orthogonal projections. By
\eqref{eq:full}, \eqref{eq:adjacent} and \eqref{eq:twistchoices},
\begin{equation*}
 s_{xy}(1)+s_{xy}(-1)=1.
\end{equation*}
We first claim that $s_{xy}(\delta)=s_{yx}(\delta)$. Indeed, by
Lemma~\ref{lem:twistsigns},
\begin{equation*}
 T_y x=T_x^{-1}y\ne T_x y,\qquad T_Y^{-\delta}X=T_X^\delta Y.
\end{equation*}
Hence, on each $E=q_{x,X}q_{y,Y}\ne0$, column orthogonality gives
\begin{equation*}
 Es_{xy}(\delta)s_{yx}(-\delta)
 =Eq_{T_x y,T_X^\delta Y}q_{T_y x,T_X^\delta Y}=0.
\end{equation*}
Summing over $X,Y$ gives $s_{xy}(\delta)s_{yx}(-\delta)=0$
for both choices of $\delta$, proving the claim.

Next, let $y,z$ be distinct disjoint curves such that
$i(x,y)=i(x,z)=1$. By Lemma~\ref{lem:twistsigns}, Step~\ref{stage:7}
and \eqref{eq:adjacent}, the rows corresponding to
$x,y,z,T_x y,T_x z$ commute pairwise. If
$s_{xy}(\delta)s_{xz}(-\delta)\ne0$, then there exist $X,Y,Z\in\CC$
such that
\begin{equation*}
 q_{x,X}q_{y,Y}q_{z,Z}q_{T_x y,T_X^\delta Y}
 q_{T_x z,T_X^{-\delta}Z}\ne0.
\end{equation*}
By \eqref{eq:incidence} and \eqref{eq:adjacent}, we have
\begin{equation*}
 Y\ne Z,\qquad i(Y,Z)=0,\qquad i(X,Y)=i(X,Z)=1.
\end{equation*}
Since $i(T_x y,T_x z)=0$, another application of
\eqref{eq:incidence} and Lemma~\ref{lem:twistsigns} gives
\begin{equation*}
 0=i(T_X^\delta Y,T_X^{-\delta}Z)=2,
\end{equation*}
a contradiction. Thus $s_{xy}(\delta)=s_{xz}(\delta)$.

\step{A common sign for the generating twists}
By Lemma~\ref{lem:surface}(1), the intersection graph of $F$ is
a tree. In particular, any two distinct neighbors of a vertex are
disjoint. By the preceding argument and connectedness, there exists
a projection $s\in R(\mathcal D)'$ such that
\begin{equation*}
 s=s_{xy}(1),\, \text{ for all }\, x,y\in F\text{ with }i(x,y)=1.
\end{equation*}
For $g,h\in\Gamma$, let $W_{g,h}=L(u_g\otimes u_h)$. By
\eqref{eq:cov} and the identity $gT_xg^{-1}=T_{gx}$, we have
\begin{equation*}
 W_{g,h}s_{xy}(1)W_{g,h}^*=s_{gx,gy}(1).
\end{equation*}
In particular, $s$ commutes with $L(1\otimes\M)$. For every $a\in F$,
by Lemma~\ref{lem:twistsigns} there exists an edge $\{x,y\}$ of
the intersection graph of $F$ fixed pointwise by $T_a$. Hence
\begin{equation*}
 W_{T_a,1}sW_{T_a,1}^*=s_{T_a x,T_a y}(1)=s_{xy}(1)=s.
\end{equation*}
Since $(T_a)_{a\in F}$ generate $\Gamma$, by \eqref{eq:diagcomm}
we get
\begin{equation*}
 s\in L(\N)'\cap R(\mathcal D)'=\C1.
\end{equation*}
Let $\varepsilon=1$ if $s=1$ and $\varepsilon=-1$ if $s=0$.
Then $s_{ab}(\varepsilon)=1$ for every $a,b\in F$ with $i(a,b)=1$.
Consequently, for all $a,b\in F$ and $X,Y\in\CC$, we have
\begin{equation}\label{eq:matchedtwists}
 q_{a,X}q_{b,Y}\leqslant q_{T_a b,T_X^\varepsilon Y}.
\end{equation}
Indeed, if $i(a,b)=1$, this follows by multiplying
$s_{ab}(\varepsilon)=1$ by $q_{a,X}q_{b,Y}$. If $i(a,b)=0$ and
$q_{a,X}q_{b,Y}\ne0$, then $T_a b=b$ and $T_X^\varepsilon Y=Y$
by \eqref{eq:incidence}.

\step{A common invariant projection of finite trace}
Since any two curves in $F$ meet at most once, by Step~\ref{stage:7}
and \eqref{eq:adjacent} the corresponding rows commute pairwise.
Thus, by \eqref{eq:full}, we can choose $c_a\in\CC$ for every $a\in F$
such that
\begin{equation*}
 0\ne P=\prod_{a\in F}q_{a,c_a}\in R(\mathcal D)'.
\end{equation*}
For every $g\in\Gamma\setminus\{1\}$, Lemma~\ref{lem:surface}(1)
gives $a\in F$ such that $ga\ne a$. By \eqref{eq:cov} and
\eqref{eq:incidence},
\begin{equation*}
 P\leqslant q_{a,c_a},\qquad
 W_{g,1}PW_{g,1}^*\leqslant q_{ga,c_a},\qquad
 q_{a,c_a}q_{ga,c_a}=0.
\end{equation*}
Thus the projections $(W_{g,1}^*PW_{g,1})_{g\in\Gamma}$ are
pairwise orthogonal.

The elements $(t,1)$, $t\in\Lambda$, form a set of representatives
for the left cosets of the diagonal subgroup in $\Lambda\times\Lambda$.
Thus the right module trace formula gives
\begin{equation}\label{eq:diagtrace}
 \Tr_{\mathcal D}(P)
 =\sum_{t\in\Lambda}\|P\widehat{v_t\otimes1}\|_2^2
 =\sum_{g\in\Gamma}\|P\widehat{u_g\otimes1}\|_2^2
 =\sum_{g\in\Gamma}
   \langle W_{g,1}^*PW_{g,1}\widehat1,\widehat1\rangle
 \leqslant1.
\end{equation}
The second equality follows since both families are orthonormal
bases of $L^2(\M\otimes1)$. This proves \eqref{eq:Pfinite}.

Finally, for every $a\in F$, let $W_a=W_{T_a,T_{c_a}^\varepsilon}$.
By \eqref{eq:matchedtwists} and \eqref{eq:cov}, we have
\begin{equation*}
 P\leqslant\prod_{b\in F}q_{T_a b,T_{c_a}^\varepsilon c_b}
 =W_aPW_a^*.
\end{equation*}
Since $W_a\in L(\N)\subset R(\mathcal D)'$, we get
$\Tr_{\mathcal D}(W_aPW_a^*)=\Tr_{\mathcal D}(P)<\infty$.
Hence $W_aPW_a^*=P$, proving \eqref{eq:orient}.
\end{stepproof}

\begin{mainstep}{Deriving a uniform lower bound on the height}
We have
\begin{equation}\label{eq:uniformheight}
 \inf_{g\in\Gamma}h_\Lambda(u_g)
 =\inf_{g\in\Gamma}\max_{t\in\Lambda}|\tau(v_t^*u_g)|>0.
\end{equation}
\end{mainstep}

\begin{stepproof}
Let $F$, $(c_a)_{a\in F}$, $\varepsilon$ and $P$ be as in
Step~\ref{stage:9}. Set
\begin{equation*}
 \mathscr G=\langle (T_a,T_{c_a}^{\varepsilon})\mid a\in F\rangle
 \leqslant\Gamma\times\Gamma.
\end{equation*}
By Lemma~\ref{lem:surface}(1), the projection of $\mathscr G$ onto
the first coordinate is
\begin{equation*}
 \operatorname{pr}_1(\mathscr G)=\langle T_a\mid a\in F\rangle=\Gamma.
\end{equation*}
Moreover, by \eqref{eq:orient}, we have
\begin{equation*}
 [P,L(u_g\otimes u_h)]=0,\, \text{ for all }\, (g,h)\in\mathscr G.
\end{equation*}
Since $P\in R(\mathcal D)'$, by \eqref{eq:Pfinite} we get
\begin{equation*}
 P\in L(\vN(\mathscr G))'\cap\langle\N,e_{\mathcal D}\rangle,
 \qquad 0<\Tr_{\mathcal D}(P)\leqslant1.
\end{equation*}
Thus Theorem~\ref{thm:popa}(2) gives
\begin{equation*}
 \vN(\mathscr G)\prec_\N\mathcal D=\Delta_\Lambda(\M).
\end{equation*}
Applying Proposition~\ref{prop:height}, $(3)\Rightarrow(4)$, we
obtain \eqref{eq:uniformheight}.
\end{stepproof}

By \eqref{eq:uniformheight}, we can now apply the height criterion
of Ioana, Popa and Vaes \cite[Theorem 3.1]{IPV}, recalled in
Proposition~\ref{prop:height}. Thus there exist a group isomorphism
$\delta:\Gamma\to\Lambda$, a character $\chi:\Gamma\to\T$ and
a unitary $z\in\U(\M)$ such that
\begin{equation*}
 u_g=\chi(g)zv_{\delta(g)}z^*,\, \text{ for all }\, g\in\Gamma.
\end{equation*}
Since $\Gamma$ is perfect by Lemma~\ref{lem:surface}, we have
$\chi=1$. Recalling that $v_t=\theta^{-1}(\lambda_t)$ for all
$t\in\Lambda$ and setting $w=\theta(z)\in\U(\vN(\Lambda))$, we get
\begin{equation*}
 \theta(u_g)=w\lambda_{\delta(g)}w^*,\, \text{ for all }\, g\in\Gamma.
\end{equation*}
This completes the proof of Theorem~\ref{thm:main}.\hfill$\square$

\begin{additions}
\section{Proof of Theorem~\ref{thm:braid}}\label{sec:braid}

Throughout this section let $m=n+1\geqslant6$, $S=S_{0,m}$ and
$\Gamma=\PMod(S)$. We denote by $\Mod(S)$ the group of
orientation-preserving mapping classes, allowing permutations of
the punctures, and by $\Modpm(S)$ the extended mapping class group.
We keep the notation $\CC$, $D_a$, $G_a$ and $G_E$ from
Section~\ref{sec:geometry}, taking all stabilizers in $\Gamma$.
We denote by $\two$ the set of 2-curves in $\CC$,
that is, the curves bounding a twice-punctured disk.

Two distinct disjoint curves give different partitions of the
punctures, since otherwise they cobound an unpunctured annulus.
Thus every element of $\Gamma$ preserving a multicurve fixes
each of its members and preserves both sides of each curve.
In particular, it preserves each complementary component and
induces a pure mapping class on the surface obtained by replacing
its boundary circles by punctures. We use the cutting homomorphism
of Section~\ref{sec:geometry}. Its kernel is generated by the
twists about the members of the multicurve.

\subsection{Curves and their stabilizers}

\begin{lemma}\label{lem:pb-surface}
The group $\Gamma$ is torsion-free, icc and exact. Moreover,
\begin{enumerate}
\item $\Gamma$ is generated by the twists about 2-curves. The
disjointness graph on $\two$ is connected.
\item Each $G_a$ is nonamenable and has infinite index.
Its only finite orbit in $\CC$ is $\{a\}$. We have
$D_a\cong\Z$, $D_a\leqslant\mathcal Z(G_a)$ and
$D_a\cap D_b=\{1\}$ for $a\ne b$. If $i(a,b)=0$, then
$D_a\leqslant G_b$. Otherwise $D_a\cap G_b=\{1\}$.
\item For each $a\in\CC$, $\FC_{G_a}(\Gamma)=D_a$, where the
left side consists of the elements with finite $G_a$-conjugacy class.
In particular $\vN(G_a)'\cap\vN(\Gamma)=\vN(D_a)$.
\end{enumerate}
\end{lemma}

\begin{proof}
The Birman exact sequence, successively forgetting punctures down
to the thrice-punctured sphere, has free kernels. This proves
torsion-freeness and exactness, also for the pure groups on all
capped components. See \cite[Section~2.5]{CIK}.
The standard pure braid generators are squares of half-twists
along arcs, hence project to twists about 2-curves \cite[Chapter~9]{FM}.

To see connectedness, take a simple cycle of arcs through all $m$
punctures. The boundaries of small disks about its edges form a
connected subgraph for disjointness, since nonconsecutive edges
give disjoint curves and the graph-theoretic complement of an $m$-cycle is connected.
The half-twist about each edge fixes the corresponding 2-curve,
so it preserves this connected component. These half-twists
generate $\Mod(S)$, as is seen by deleting one edge and using the
standard braid generators, or by \cite[Section~4]{AL}.
Since the full group is transitive on $\two$, this proves (1).

For all $h\in\Gamma$ we have $hT_ah^{-1}=T_{ha}$.
The twist estimate \eqref{eq:twist-estimate} also holds on $S$.
Taking $c=b$ in this estimate gives the fixed curves of every
nonzero power of $T_a$.
Twisting about a transversal gives infinitely many images of $a$.
For two disjoint distinct curves a transversal to either missing
the other is obtained by completing them to a pants decomposition.
These observations prove the assertions about the twist groups.
If $b\ne a$, twisting $b$ about $a$ when $i(a,b)>0$, and about
a transversal of $b$ disjoint from $a$ otherwise, gives infinitely
many elements in the $G_a$-orbit of $b$. At least one side of $a$ has positive complexity.
Two intersecting curves there have intersection at least two, so
their twists generate a free group of rank two \cite[Theorem~3.14]{FM}.

An element with finite $G_a$-conjugacy class commutes with some
nonzero power of each $T_b$ with $i(a,b)=0$, including $b=a$.
It therefore fixes all these curves. A pure mapping class of a
punctured sphere fixing every curve is trivial. Indeed, fix a pants
decomposition and cut. The pure mapping class group of a pair of
pants with ends capped is trivial. The remaining multitwist is
trivial since it fixes a transversal to each pants curve. Applying
this to the components cut along $a$ gives (3), using the Fourier
support observation in Section~\ref{sec:oa}. The same reasoning
on $S$ shows that any element with finite $\Gamma$-conjugacy
class is trivial.
\end{proof}

\subsection{Relative solidity for the product group}
\begin{proposition}\label{prop:pb-cover}
Let $\M=\vN(\Gamma)$ and $\N=\M\bt\M$. If $\PP\subset\N$
is a unital diffuse von Neumann subalgebra and $\PP'\cap\N$ is nonamenable, then for some
$a\in\CC$ we have
\[
 \PP\prec_\N\vN(G_a)\bt\M
 \qquad\text{or}\qquad
 \PP\prec_\N\M\bt\vN(G_a).
\]
\end{proposition}

\begin{proof}
We reduce to the closed-surface statement of
\cite[Corollary~5.17]{Ch}. Consider the cyclic cover of degree $m$
of the sphere with monodromy $1\in\Z/m\Z$ around each of its
$m$ marked points. The sum of the meridians maps to zero. The
cover is connected and fully ramified. Its closed total space
$\widehat S$ has genus $(m-1)(m-2)/2\geqslant3$ by Riemann--Hurwitz.

We first construct a homomorphism $\iota:\Gamma\to\Mod(\widehat S)$
which lifts the action on the sphere.
Delete a small open disk around the last marked point. The inverse
image of the boundary circle is connected, since its monodromy
generates $\Z/m\Z$. A pure braid on the remaining $m-1$ points,
represented by a homeomorphism fixing the boundary pointwise,
preserves the monodromy. Its unique lift fixing one specified
boundary point fixes the entire boundary circle. This choice
respects composition and isotopy relative to the boundary.
Extending by the identity over the missing disk upstairs gives
a homomorphism $P_{m-1}\to\Mod(\widehat S)$.

The linking number of strands one and two sends the central full
twist to $1$. Its kernel therefore maps isomorphically onto
$\Gamma$ under capping downstairs \cite[Section~2]{LM}. Restrict
the lifting homomorphism to this kernel and denote it by $\iota$.
The Birman--Hilden property for regular branched covers
\cite[Theorem~2.2 and Proposition~3.1]{MW} gives a well-defined
descent on the subgroup of symmetric mapping classes upstairs.
Composed with $\iota$ it is the identity on $\Gamma$. This proves
injectivity.

If $g\in\Gamma$ is pseudo-Anosov, then $\iota(g)$ is pseudo-Anosov.
Indeed, lift an isotopy to a pseudo-Anosov representative relative
to the marked points. The lifted invariant measured foliations
have the same stretch factor, and a $k$-prong at a marked point
becomes an $mk$-prong. Thus even a one-prong downstairs gives a
valid singularity on the closed surface.

Apply \cite[Corollary~5.17]{Ch} with both factors $\iota(\Gamma)$
and scalar base. The required local reflexivity follows from
exactness. In one of the two coordinates we obtain the subgroup
$K=\iota^{-1}(\Stab_{\Mod(\widehat S)}(b))$ for some essential
curve $b$ upstairs. It contains no pseudo-Anosov element of
$\Gamma$. If $K$ is infinite, Ivanov's subgroup theorem
\cite[Introduction, Theorem~1, and Theorem~6.3]{Iv92} implies that
$K$ preserves a nonempty multicurve downstairs. Purity gives
$K\leqslant G_a$ for each of its members $a$.
A finite $K$ is trivial. Enlarging the target gives the assertion.
\end{proof}

\subsection{Filling pairs on the punctured sphere}

Lemma~\ref{lem:projection} applies without change to the components
of positive complexity of the sphere cut along a multicurve.
We also have the conclusion of Lemma~\ref{lem:pair-geometry}.
Indeed, let $a,b\in\CC$ be distinct. If $i(a,b)=0$, take $q=b$.
Otherwise choose a component $Y$ of positive complexity of
$S\setminus a$. Such a component exists since $m\geqslant6$.
The group $G_a\cap G_b$ preserves $Y$ and the finite nonempty set
$\pi_Y(b)$. The stabilizer of any $q\in\pi_Y(b)$ in $G_a\cap G_b$
has finite index and is contained in $G_a\cap G_q$.

\begin{lemma}\label{lem:pb-filling}
\begin{enumerate}
\item A filling family on a positive-complexity component $Y$, or
on $S$, has finite stabilizer in the mapping class group of the
capped surface. Any interior curve has infinitely many translates
by pure mapping classes supported in $Y$ such that any two fill $Y$.
\item Let $a_1,\ldots,a_r$ be curves in the positive-complexity
components of $S\setminus d$ which fill each of these components.
Then $d$ is the unique curve disjoint from all $a_i$ and
$\bigcap_i G_{a_i}=D_d$.
\item In each positive-complexity component of $S\setminus d$
one may choose a filling pair of 2-curves. Its members intersect.
\end{enumerate}
\end{lemma}

\begin{proof}
A filling family cuts the surface into disks and once-punctured
disks. Only finitely many curves have bounded total intersection
with it. Indeed the number of arcs in the complementary regions
is bounded and there are finitely many endpoint orders, pairings
and choices of side for a puncture. The stabilizer has finite
orbits on a pants decomposition and its transversals. Fixing these
and all punctures leaves only the identity by the cutting argument
in Lemma~\ref{lem:pb-surface}. Take sufficiently spaced powers of a
pure pseudo-Anosov on the capped component \clarification{when its complexity is at least two}. Positive translation
length on the curve graph \cite{MM1} gives the filling assertion,
since distance at least three implies filling. In complexity one
any two distinct curves fill.
\clarification{As in the proof of Lemma~\ref{lem:filling}(1), powers
of a twist about a transversal give the required translates in this
case, since the twist fixes each puncture.} Such classes extend by the identity
off the component after choosing representatives fixing the
boundary pointwise.

Every $d$ has at least one positive-complexity side. Any curve
crossing $d$ would project to such a side by
Lemma~\ref{lem:projection}, so it cannot miss the filling family.
Among curves missing $d$, only $d$ itself can miss the family.
The common stabilizer therefore fixes $d$ and has finite image on
each capped side. These images are trivial by torsion-freeness
and purity, proving (2). For (3), choose a curve enclosing two
original punctures in the given side, and use (1).
\end{proof}

\begin{lemma}\label{lem:pb-oneside}
Suppose $R$ is a positive-complexity side of $c$ and $x,y$
are interior curves filling $R$. Then $G_x\cap G_y$ fixes $c$
and every interior curve in $R$. If $c\in\two$, then
$G_x\cap G_y=D_c$.
\end{lemma}

\begin{proof}
By subsurface projection, the curves disjoint from $x,y$ consist
of $c$ and the interior curves on the opposite side. Among these,
$c$ is the only one disjoint from every member of the set, since
every interior curve admits a transversal there. Thus $G_x\cap G_y$
fixes $c$. Its pure image on the capped $R$ is finite and therefore
trivial. For a 2-curve apply Lemma~\ref{lem:pb-filling}(2).
\end{proof}

We will also use Lemma~\ref{lem:multicurve} for a multicurve
$C$ on $S$. In the notation of that lemma, $J_E=G_E$ and we can
take $H=G_C$ in part (1), since every element of $G_C$ preserves
each component and each cut side. The proof of (1) uses only
subsurface projection on the components of positive complexity
and applies verbatim. If $C$ is a pants decomposition, then
$G_C=T_C$, since the pure mapping class group of a thrice-punctured
sphere is trivial. The proof of (2) using transversals to the
curves in the support of a multitwist gives
\[
 T_E\cap sT_Es^{-1}=T_{E\cap sE},\, \text{ for all }\, E\subseteq C\text{ and }s\in\Gamma.
\]

\subsection{Intertwining into the stabilizer of two curves}\label{sec:pb-loc}

Let $\theta$ be as in Theorem~\ref{thm:braid}. As in
Section~\ref{sec:main}, we use $\theta$ to identify
$\M=\vN(\Gamma)=\vN(\Lambda)$ and set $v_t=\theta^{-1}(\lambda_t)$
for all $t\in\Lambda$. By Lemma~\ref{lem:pb-surface}, $\Gamma$ is
icc and hence so is $\Lambda$. We use the notation
\[
 \N=\M\bt\M,\qquad \HH=L^2(\N),\qquad
 \mathcal D=\Delta_\Lambda(\M),\qquad \B_H=\vN(H)\bt\M,\,
 \text{ for all }\, H\leqslant\Gamma.
\]
For $a\in\CC$, let $\A_a=\vN(D_a)$ and $\Q_a=\vN(G_a)$.
As before, we write $\Delta=\Delta_\Lambda$.

\begin{lemma}\label{lem:pb-pair}
There exist distinct disjoint curves $a,b\in\CC$ and a 2-curve
$d_0$ such that
\begin{equation}\label{eq:pb-pair}
 \Delta(\A_{d_0})\prec_\N\B_{G_a\cap G_b}.
\end{equation}
In particular,
\begin{equation}\label{eq:pb-mass}
 \limsup_{t\to\infty}
 \|{\mathbb E}_{\vN(G_a\cap G_b)}(v_t)\|_2>0.
\end{equation}
\end{lemma}

\begin{proof}
Fix $d_*\in\two$. Since $\A_{d_*}$ is diffuse and
$\Delta(\A_{d_*})'\cap\N$ contains the nonamenable algebra
$\Delta(\Q_{d_*})$, by Proposition~\ref{prop:pb-cover} and the
tensor flip we can find $a\in\CC$ such that
$\Delta(\A_{d_*})\prec_\N\B_{G_a}$. We keep this $a$ fixed.
Unlike in Step~\ref{stage:1}, we do not know that the same
intertwining holds for every $d\in\two$.

Let $H=G_a$, $\pi(g)=R(u_g^*\otimes1)$ and
$\PP_d=\Delta(\A_d)$ for $d\in\two$. Consider the projections
$z_d=z_H(\PP_d)$ from Lemma~\ref{lem:supports}. We have $z_{d_*}\ne0$.
Assume that $z_d\pi(g)z_d=0$ for every $d\in\two$ and $g\notin H$.
The translates of each $z_d$ indexed by $\Gamma/H$ are mutually
orthogonal. By \eqref{eq:supporttrace}, we have
\[
 \Tr_{\B_H}(z_d)=\tau\left(\sum_{gH\in\Gamma/H}
           \pi(g)z_d\pi(g)^*\right)\leqslant1.
\]
If $d,e\in\two$ are disjoint, then $\PP_e\subset\PP_d'\cap\N$.
By \eqref{eq:zcomm}, $z_d$ commutes with $L(\PP_e)$. As $z_d$
has finite right $\B_H$-trace, the definition of $z_e$ gives
$z_d\leqslant z_e$. By symmetry, $z_d=z_e$. This also holds if
one of the two projections is zero.

By Lemma~\ref{lem:pb-surface}(1), all the $z_d$ coincide with
$z_{d_*}\ne0$. Since the twists about 2-curves generate $\Gamma$,
this common projection commutes with $L(\Delta(\M))$. It follows
that $\Delta(\M)\prec_\N\B_H$, contradicting Lemma~\ref{lem:slice}(1)
since $[\Gamma:H]=\infty$.

Thus $z_{d_0}\pi(g)z_{d_0}\ne0$ for some $d_0\in\two$ and $g\notin H$.
By \eqref{eq:zcov} and \eqref{eq:zero}, we get
$\PP_{d_0}\prec_\N\B_{G_a\cap G_{ga}}$. Since $ga\ne a$, the
observation preceding Lemma~\ref{lem:pb-filling} and
Lemma~\ref{lem:finiteindex} give \eqref{eq:pb-pair}. Finally,
the proof of Step~\ref{stage:3} with $d=d_0$ and $J=G_a\cap G_b$
gives \eqref{eq:pb-mass}.
\end{proof}

\subsection{Isolation of cyclic twist groups}\label{sec:pb-twist}

Let $\mathscr F$ be the family of all subgroups $K\leqslant\Gamma$
satisfying
\[
 \limsup_{t\to\infty}\|{\mathbb E}_{\vN(K)}(v_t)\|_2>0.
\]
As in Step~\ref{stage:4}, \eqref{eq:coset-decay} and
\eqref{eq:virtual-mass} hold for this family. We record the
following consequence of the argument giving
\eqref{eq:move-intersection}, as we will use it twice.

\begin{lemma}\label{lem:pb-move}
Let $c\in\CC$ and let $H,J\leqslant\Gamma$ be subgroups such that
$H\leqslant G_c$ and
\begin{equation}\label{eq:pb-smallmeet}
 H\in\mathscr F,\qquad H\cap sHs^{-1}\notin\mathscr F,\,
 \text{ for all }\, s\in\Gamma\setminus J.
\end{equation}
Then for every sequence $(l_i)_i\subset G_c$, there exist $i\ne j$
such that
\begin{equation}\label{eq:pb-move}
 J\cap hJh^{-1}\in\mathscr F,\, \text{ where }\, h=l_j^{-1}l_i.
\end{equation}
\end{lemma}

\begin{proof}
Choose pairwise distinct $t_n\in\Lambda$ such that
$x_n={\mathbb E}_{\vN(H)}(v_{t_n})$ satisfies $\inf_n\|x_n\|_2>0$.
Set $X=(x_n)_\Om$, $V=(v_{t_n})_\Om$ and
$F_0={\mathbb E}_\M(X^*V)$. Then $\tau(F_0)=\|X\|_2^2>0$.
The proof of \eqref{eq:JE-support} uses only
\eqref{eq:coset-decay} and the second condition in
\eqref{eq:pb-smallmeet}. Thus
\[
 {\mathbb E}_\M(X^*yX)\in\vN(J),\, \text{ for all }\, y\in\M.
\]
Since the vectors $u_{l_i}F_0u_{l_i}^*$ have the same nonzero
trace and the same $2$-norm, they cannot be pairwise orthogonal.
Hence $F_0^*u_hF_0\ne0$ for some $h=l_j^{-1}l_i$ with $i\ne j$.
As $H\leqslant G_c$ and $h\in G_c$, the diffuse algebra
$\A_c\subset\mathcal Z(\Q_c)$ commutes with both $X$ and $u_h$.
Applying Lemma~\ref{lem:intersect-twist} with $\B_0=\A_c$
gives \eqref{eq:pb-move}.
\end{proof}

\begin{proposition}\label{prop:pb-detection}
For every $d\in\two$ we have
\begin{equation}\label{eq:pb-twistdetected}
 \limsup_{t\to\infty}\|{\mathbb E}_{\A_d}(v_t)\|_2>0.
\end{equation}
\end{proposition}

\begin{proof}
\step{Obtaining one cyclic twist group}
By \eqref{eq:pb-mass} the collection of multicurves $C$ with
$|C|\geqslant 2$ and $G_C\in\mathscr F$ is nonempty. If possible,
choose $C$ of maximal size among such multicurves containing a
2-curve. Otherwise choose $C$ of maximal size in the collection.
The number of members is at most $m-3$. In either case,
\[
 G_{C\cup\{q\}}\notin\mathscr F,\, \text{ for all }\, q\notin C\text{ disjoint from }C.
\]
We verify \eqref{eq:pb-smallmeet} with $H\leqslant G_C$ and
$J=J_E=G_E$ for some nonempty $E\subseteq C$.

If $C$ is not a pants decomposition, use $H=G_C$ and let $E$
consist of the curves incident to a component of positive complexity.
Lemma~\ref{lem:multicurve}(1), purity and \eqref{eq:virtual-mass}
give \eqref{eq:pb-smallmeet}. If $C$ is a pants decomposition, then
$G_C=T_C$ since all the capped pairs of pants have trivial pure
group. Choose $E\subseteq C$ minimal such that $H=T_E\in\mathscr F$.
Finite groups do not belong to $\mathscr F$, so $E\ne\varnothing$.
For $s\notin J_E$ we have
$H\cap sHs^{-1}=T_{E\cap sE}\notin\mathscr F$
by Lemma~\ref{lem:multicurve}(2) and minimality.

We first show that $C$ contains a 2-curve. Otherwise each leaf
of the dual tree of $C$ has at least three original punctures
and hence positive complexity. Take distinct leaf edges $c,e$,
possible since $|C|\geqslant2$. In particular $C$ is not a
pants decomposition and $e\in E$. Let $R$ be the side of $c$
containing $e$, and let $d$ be a 2-curve inside the leaf bounded
by $e$. By Lemma~\ref{lem:pb-filling}(1), choose $l_i\in G_c$
supported in $R$ such that any two of the $l_i e$ fill $R$.
Use \eqref{eq:pb-move} for $H\leqslant G_c$ to obtain
$h=l_j^{-1}l_i$ with $i\ne j$ and
\[
 \mathscr F\ni J_E\cap hJ_Eh^{-1}
   \ \leqslant\ G_e\cap G_{he}\ \leqslant\ G_c\cap G_d.
\]
The last inclusion follows from Lemma~\ref{lem:pb-oneside} since
$e,he$ fill $R$. By \eqref{eq:virtual-mass}, we have
$G_{\{c,d\}}\in\mathscr F$. Since $c,d$ are disjoint and $d$ is
a 2-curve, this contradicts the choice of $C$.

Now take $c\in C\cap\two$ and let $R$ be the unique
positive-complexity side of $c$. If $C$ is a pants decomposition
and $E=\{e\}$, then $D_e\in\mathscr F$ already, even if $e$ is not
a 2-curve. In every other case $E$ contains some $e\ne c$.
Indeed, if $C$ is not a pants decomposition, cutting $R$ along the nonempty multicurve $C\setminus\{c\}$
leaves a positive-complexity component incident to at least one of
these new cuts. Choose $l_i\in G_c$ so that any two of the
curves $l_i e$ fill $R$. Applying Lemma~\ref{lem:pb-move} again,
for some $h=l_j^{-1}l_i$, $i\ne j$, we have
\[
   \mathscr F\ni J_E\cap hJ_Eh^{-1}
   \ \leqslant\ G_e\cap G_{he}=D_c.
\]
This proves that $D_x\in\mathscr F$ for at least one $x\in\CC$.

\step{Passing from one $\Gamma$-orbit to another}
Let $D_x\in\mathscr F$ and let $d\in\two$ be different from $x$ and
disjoint from it. We apply Lemma~\ref{lem:pb-move} with
\[
 H=D_x,\qquad J=G_x,\qquad c=d.
\]
Indeed, $H\leqslant G_d$ and $H\cap sHs^{-1}=\{1\}$ for
$s\notin J$. Choose $l_i\in G_d$ such that any two of the
$l_i x$ fill the positive-complexity side of $d$.
By \eqref{eq:pb-move} and Lemma~\ref{lem:pb-oneside},
for some $h=l_j^{-1}l_i$ with $i\ne j$ we have
\[
 \mathscr F\ni G_x\cap hG_xh^{-1}=G_x\cap G_{hx}=D_d.
\]
Every curve is disjoint from some distinct 2-curve. The
disjointness graph on $\two$ is connected by Lemma~\ref{lem:pb-surface}(1).
Induction along a path proves \eqref{eq:pb-twistdetected}.
\end{proof}

\subsection{Comparison of the two copies of the curve graph}\label{sec:pb-compare}

We now explain how to apply Steps~\ref{stage:5}--\ref{stage:8}
in the present setting. The only components we need to consider when cutting
along a curve are those of positive complexity.

\begin{proposition}\label{prop:pb-comparison}
For $a,b\in\CC$ let $q_{a,b}$ be the projections defined in
\eqref{eq:q}, using the spaces in \eqref{eq:localspace}. Then
$q_{a,b}\in R(\mathcal D)'$ and \eqref{eq:cov}, \eqref{eq:incidence}
and \eqref{eq:full} hold. Moreover, $q_{a,b}$ and $q_{c,f}$ commute
whenever $i(a,c)=0$ or $i(b,f)=0$.
\end{proposition}

\begin{proof}
\step{Construction of the ultrapower vectors}
Fix $d\in\CC$ and a nonzero projection $p\in\Q_d'\cap\M=\A_d$.
By Lemma~\ref{lem:pb-filling}, choose a filling pair of 2-curves
in each component of positive complexity of $S\setminus d$.
Denote the pairs by $(a_{2j-1},a_{2j})$, $1\leqslant j\leqslant r/2$,
where $r=2$ if $d\in\two$ and $r=4$ otherwise. We have
\[
 J=\bigcap_{i=1}^r G_{a_i}=D_d,\qquad B=\vN(J)=\A_d.
\]
In particular, $p\in\mathcal Z(B)$. By
Proposition~\ref{prop:pb-detection} we may choose $X_i,Y_i$ as
in Step~\ref{stage:5}. For $g\notin G_{a_i}$, we have
\[
 D_{a_i}\cap gD_{a_i}g^{-1}=\{1\},\qquad
 [G_{a_i}:G_{a_i}\cap gG_{a_i}g^{-1}]=\infty
\]
by Lemma~\ref{lem:pb-surface}(2). Moreover,
$\Q_{a_i}'\cap\M=\A_{a_i}$ by part (3) of the same lemma.
Thus \eqref{eq:joint} holds. The curves in each pair intersect
and curves belonging to different pairs are disjoint. Hence the
computation in \eqref{eq:positive} applies. Composing the maps and
choosing a common sequence of indices as in Step~\ref{stage:5},
we obtain $X\in\U(\M^\Om)$ and $V=(v_{t_n})_\Om$ such that
\begin{equation}\label{eq:pb-module}
 {\mathbb E}_\M(X^*zX)={\mathbb E}_{\A_d}(z),\, \text{ for all }\, z\in\M,\qquad \tau(pX^*V)\ne0.
\end{equation}

\step{Recovery of an abelian subgroup}
Let $t=(t_n)_\Om$ and $\Sigma=\Lambda\cap t^{-1}\Lambda t$.
By \eqref{eq:pb-module}, $X$ commutes with $\A_d$. Thus $W=Xp=pXp$
commutes with $\A_dp$, $\tau(W^*V)\ne0$ and
\[
 {\mathbb E}_\M(W^*zW)=p{\mathbb E}_{\A_d}(z)p\in\A_dp,\,
 \text{ for all }\, z\in\M.
\]
Proposition~\ref{lem:transfer} yields
$\A_dp\prec_\M\vN(\Sigma)$ and $\vN(\Sigma)\prec_\M\A_dp$.
In particular, $\Sigma$ is infinite. The second intertwining
gives a nonzero abelian corner of $\vN(\Sigma)$ by restricting
the homomorphism in Theorem~\ref{thm:popa}(1) to the complement
of the central projection generating its kernel. As in
Step~\ref{stage:6}, we obtain an infinite abelian subgroup
$C\leqslant\Sigma$ with $\vN(C)\prec_\M\A_dp$.
Here $p\in\A_d$, so in the notation of that step we may take
$z=p$ and $\rho=\id_{\A_dp}$. The homomorphism
$\alpha_s=\theta_0(ev_s)+1-f$ gives
\[
 0\ne\xi\in p\M,\qquad \xi v_s=\alpha_s\xi,\, \text{ for all }\, s\in C.
\]
Since $p$ was arbitrary, the last part of Step~\ref{stage:6}
gives \eqref{eq:total}.

\step{Comparison over a common subgroup}
We use \eqref{eq:q} with the same subgroup $C$ in both coordinates.
The proof of Step~\ref{stage:7} applies verbatim. Indeed, the
orthogonality of the translates uses the triviality of
$D_a\cap gD_ag^{-1}$ for $g\notin G_a$, and the recognition of
equality uses the fact that $\{a\}$ is the only finite $G_a$-orbit.
For disjointness one uses $D_b\leqslant G_a$ if $i(a,b)=0$ and
$D_b\cap G_a=\{1\}$ otherwise. All these properties follow from
Lemma~\ref{lem:pb-surface}. This proves \eqref{eq:cov},
\eqref{eq:incidence} and the commutation assertion, including the
commutation of the individual tensor projections used in
Step~\ref{stage:8} when the corresponding curves are disjoint.

\step{Completeness}
Let $r_a=\sum_b q_{a,b}$. As in Step~\ref{stage:8}, $r_a\ne0$
and $r_a,r_d$ commute if $i(a,d)=0$. Let $Y_1,\ldots,Y_k$ be the
components of positive complexity of $S\setminus d$, where
$k\in\{1,2\}$. This time index a filling pair in $Y_i$ by
$(a_i,a_{k+i})$. We claim that
\begin{equation}\label{eq:pb-fillrows}
 (1-r_d)r_{a_1}\cdots r_{a_k}r_{a_{k+1}}\cdots r_{a_{2k}}=0.
\end{equation}
Indeed, choose $P_i=p_i\otimes p'_i$ as in the proof of
\eqref{eq:filltensors} and use the notation $U,V,J,J',K$ of
Step~\ref{stage:8}. Assume $U,V\ne0$. By
Lemma~\ref{lem:pb-filling}(2) we have $J=D_d$. Hence
\eqref{eq:producttraces} gives
\[
 \Tr^\ell_{D_d}(UU^*)\leqslant1,\qquad
 \Tr^\ell_{J'}(VV^*)\leqslant1.
\]
As in Step~\ref{stage:8}, \eqref{eq:overlap} gives that $K$ is
infinite. Since $V^*$ commutes with $R(\vN(K))$, the second
inequality forces $J'$ to be infinite. By
Lemma~\ref{lem:pb-filling}(1), the curves $b_1,\ldots,b_{2k}$
do not fill $S$. Thus there exists $e\in\CC$ disjoint from all
of them. The argument following the choice of $e$ in
Step~\ref{stage:8} now gives $(1-r_d)(U\otimes V)=0$.
The curves $a_1,\ldots,a_k$ are pairwise disjoint, and so are
$a_{k+1},\ldots,a_{2k}$. Taking the joins over these two families
separately gives \eqref{eq:pb-fillrows}.

Let $a,d\in\two$ be distinct and disjoint. By
Lemma~\ref{lem:pb-filling}(1), choose $(h_j)_j\subset G_d$ so
that any two of the curves $h_ja$ fill the unique component of
positive complexity of $S\setminus d$. By \eqref{eq:pb-fillrows}
the projections
\[
 (1-r_d)r_{h_ja}=L(u_{h_j}\otimes1)(1-r_d)r_aL(u_{h_j}\otimes1)^*
\]
are pairwise orthogonal. By \eqref{eq:cov}, they are unitarily
conjugate in the finite von Neumann algebra in \eqref{eq:finiteR}.
It follows that $r_a\leqslant r_d$ and hence, by symmetry, $r_a=r_d$.
By connectedness, \eqref{eq:cov} and \eqref{eq:diagcomm}, we get
$r_a=1$ for every $a\in\two$. For $d\notin\two$ choose the pairs
$(a_1,a_3)$ and $(a_2,a_4)$ to consist of 2-curves. Then
\eqref{eq:pb-fillrows} gives $r_d=1$. Applying the flip proves
the column assertion in \eqref{eq:full}.
\end{proof}

\subsection{Arcs and four-punctured spheres}
An arc in $S$ will always join two different punctures and be
considered up to isotopy relative to the punctures. Taking the
boundary of a small regular neighborhood of the arc and its
endpoints gives a bijection from arcs to $\two$. Indeed, a
twice-punctured disk has a unique isotopy class of joining arc.
We will also use the letter for an arc to denote its 2-curve.

\begin{lemma}\label{lem:pb-guides}
For distinct 2-curves $x,y$ the following hold.
\begin{enumerate}
\item $i(x,y)=0$ if and only if the corresponding arcs have disjoint
representatives with no endpoint in common.
\item $i(x,y)=2$ if and only if the arcs have representatives with
disjoint interiors and exactly one common endpoint. In this case
$x,y$ lie in a disk with three punctures and essential boundary.
\end{enumerate}
For a finite system of arcs with pairwise disjoint interiors up
to isotopy, these representatives can be chosen simultaneously.
\end{lemma}

\begin{proof}
The two small disks of disjoint distinct 2-curves are disjoint.
Indeed they cannot be nested, since they have the same number
of punctures, or cover the sphere since $m\geqslant6$.
If two curves meet minimally twice, the four complementary bigons
each contain a puncture. The two bigons in the small disk of each
curve therefore contain one puncture each. Three bigons contain
one puncture each and the fourth contains $m-3$ punctures. In
the three small bigons one may draw joining arcs from the common
puncture to the other two, with disjoint interiors. A neighborhood
of the resulting path is a three-punctured disk. Conversely, small
neighborhoods of the indicated arcs give disjoint boundaries in
(1) and boundaries meeting twice in (2). In (2) disjointness is
impossible by (1), and intersection on a sphere is even. For
simultaneous representatives use ideal geodesics in a complete
finite-area hyperbolic metric, which realize minimal interior
intersection.
\end{proof}

\begin{lemma}\label{lem:pb-waves}
Let $U$ be a disk with three punctures and boundary $c$ in $S$.
For distinct $x,y\in\CC(U)$ we have $i(x,y)=2$ if and only if
there are distinct disjoint curves $b_1,b_2$ crossing $c$ such that
$i(b_1,x)=i(b_2,y)=0$.
\end{lemma}

\begin{proof}
An essential arc from $c$ to itself in $U$ cuts off a single
puncture on one side and two on the other. The unique interior
curve of $U$ disjoint from this arc surrounds the two on the
latter side. Take disjoint arcs of $b_1,b_2$ in $U$ using
representatives in simultaneous minimal position. They are
essential and their associated curves are $x,y$. They are
nonparallel since $x\ne y$. The two disks cut off on their
single-puncture sides have disjoint interiors. Indeed, if the
second arc lies in the first such disk, it is either inessential
or parallel to the first, and the same holds in the reverse
order. The remaining region contains the third puncture.
Join it to each isolated puncture by arcs with disjoint interiors
crossing only the corresponding cut. Their 2-curves are precisely
$x,y$, so Lemma~\ref{lem:pb-guides} gives $i(x,y)=2$.

Conversely, cap $c$ by a marked point $p$. Two curves meeting
twice cut this four-punctured sphere into four once-punctured
bigons. In the bigon containing $p$ draw two arcs issuing from
$p$ and exiting through different sides to the punctures of the
two neighboring bigons. One misses $x$ and the other misses $y$.
Removing a small disk about $p$ and taking thin neighborhoods
of these arcs together with their far endpoints gives two
disjoint returning arcs on $c$ with the required disjointness.
On the other side of $c$ close them by disjoint returning arcs
isolating different punctures there. The endpoints of each pair
are consecutive along $c$, so the closures may be chosen
simultaneously. Essentiality on both sides gives minimal
intersection with $c$. The two resulting curves are distinct
since their returning arcs in $U$ are nonparallel.
\end{proof}

We use the usual description of the curves of $U$ by slopes
$\widehat{\mathbb Q}=\mathbb Q\cup\{\infty\}$, with
$i(x,y)=2|ps-qr|$ for $x=p/q$, $y=r/s$ in lowest terms.
This is the four-punctured sphere model obtained from the torus
by the involution $z\mapsto-z$ \cite{FM,AL}. The preimage of
each curve consists of two parallel curves of the corresponding
slope. Thus adjacency for intersection two is Farey adjacency.
Write $N(j)$ for the Farey neighbors of $j$. We have
$N(\infty)=\Z$ and $N(\infty)\cap N(k)=\{k-1,k+1\}$ for
$k\in\Z$. Any two distinct slopes have at most two common
neighbors. After sending one slope to $\infty$ and writing the
other as $p/q$, these neighbors are the integers $l$ with
$|p-ql|=1$.

\subsection{Recognizing intersection number two}\label{sec:pb-farey}

\begin{lemma}\label{lem:pb-adjacency}
If $q_{x,X}\ne0$, then $x\in\two$ if and only if $X\in\two$.
Moreover, for $x,y\in\two$ with $i(x,y)=2$ and $X,Y\in\CC$ we have
\begin{equation}\label{eq:pb-adjacent}
 [q_{x,X},q_{y,Y}]=0,\qquad
 q_{x,X}q_{y,Y}\ne0\ \Longrightarrow\ i(X,Y)=2.
\end{equation}
\end{lemma}

\begin{proof}
\step{Separating the sides of a cut}
Fix $c,d\in\CC$ with $Q=q_{c,d}\ne0$. In the link of $c$ take
the vertices distinct from $c$ and disjoint from it, and define
the link of $d$ similarly. On these links the projections
$p_{x,X}=Qq_{x,X}$ have row and column sums $Q$ by
\eqref{eq:incidence} and \eqref{eq:full}. Indeed $Q$ commutes
with all the relevant entries, and all entries outside the
corresponding link vanish after multiplication by $Q$.

The connected components for the relation of \emph{positive}
intersection within a link are exactly the curve sets of the
positive-complexity sides. Within any one such side a curve
intersecting two given curves can be found by taking a sufficiently
large power of a pseudo-Anosov applied to a fixed curve. In
complexity one any two distinct curves already intersect.

Let $U,V$ be positive-complexity sides of $c,d$, respectively.
For $x\in\CC(U)$ and $X\in\CC(V)$ we claim that
\begin{equation}\label{eq:pb-side}
 E_{U,V}:=\sum_{Y\in\CC(V)}p_{x,Y}
        =\sum_{y\in\CC(U)}p_{y,X}.
\end{equation}
For intersecting $x,x'$ the first sum for $x$ is orthogonal to
the complementary sum for $x'$, since curves on opposite sides
are disjoint. Interchanging $x,x'$ gives equality of the two
sums over $V$. By connectedness the sum is independent of $x$.
The same argument applies to columns. Each $p_{x,X}$ of the
block is under both common sums, so taking joins first by row
and then by column proves equality. In particular the projections
in this block have all row and column sums equal to $E_{U,V}$.

If $U$ is a three-punctured disk and $E_{U,V}\ne0$, then $V$
is also a three-punctured disk. Indeed distinct disjoint
$X,Y\in\CC(V)$ would have orthogonal column sums in the block,
since there are no distinct disjoint curves in $U$. Every side
of complexity greater than one contains such a pair. Every
2-curve belongs to a three-punctured disk, obtained by adding
one puncture to its small side along an arc. Summing first over
the possible images of the boundary and then over the sides proves
that the image of a 2-curve is a 2-curve on every nonzero entry.
The flip gives the reverse implication. For $m=6$ both sides of
a cut of type $(3,3)$ have complexity one. Formula~\eqref{eq:pb-side}
allows both choices without identifying them.

\step{Recognizing Farey adjacency}
Fix a nonzero block $E=E_{U,V}$ with $U,V$ three-punctured disks.
Suppose $p_{x,X}p_{y,Y}\ne0$ and $i(x,y)=2$. Choose $b_1,b_2$
as in Lemma~\ref{lem:pb-waves}. Insert their row sums to find $B_1,B_2$
with
\[
 0\ne Qq_{x,X}q_{b_1,B_1}q_{b_2,B_2}q_{y,Y}Q
 =q_{x,X}Qq_{b_1,B_1}q_{b_2,B_2}Qq_{y,Y}.
\]
By \eqref{eq:incidence}, the first expression gives $B_1\ne B_2$,
$i(B_1,B_2)=i(X,B_1)=i(Y,B_2)=0$. The second gives
$i(d,B_1),i(d,B_2)>0$. By Lemma~\ref{lem:pb-waves} applied in $V$,
$i(X,Y)=2$. Applying the flip proves
\begin{equation}\label{eq:pb-farey}
  p_{x,X}p_{y,Y}\ne0\quad\Longrightarrow\quad
  \big(i(x,y)=2\ \Longleftrightarrow\ i(X,Y)=2\big).
\end{equation}

\step{Commutation on the Farey graph}
Use slope coordinates in the two disks. For adjacent $x,y$ we
must show $p_{x,\beta}p_{y,\alpha}p_{x,\beta'}=0$ whenever
$\beta\ne\beta'$. Normalize $x=\infty$ in $U$ and $\alpha=\infty$
in $V$. By \eqref{eq:pb-farey} it suffices to consider
$y,\beta,\beta'\in\Z$. Set
\[
 A_k=p_{\infty,\beta}p_{k,\infty}p_{\infty,\beta'},\,
 \text{ for all }\, k\in\Z.
\]
As in the proof of \eqref{eq:neighborsums}, it follows from
\eqref{eq:pb-side} and \eqref{eq:pb-farey} that
\[
    \sum_{j\in N(k)} p_{j,\infty}=\sum_{\gamma\in\Z}p_{k,\gamma}.
\]
Indeed each side is orthogonal to the complement in $E$ of the
other. Multiply on the left by $p_{\infty,\beta}$ and on the
right by $p_{\infty,\beta'}$. The left side becomes
$A_{k-1}+A_{k+1}$. In the whole $k$th row the only terms that
can survive have column in $N(\beta)\cap N(\beta')$, which
consists of $\infty$ and at most one other slope. The entire
compressed row sums to zero. Hence
\[
 A_{k-1}+A_{k+1}=-\delta A_k,\qquad
 \delta=1_{\{N(\beta)\cap N(\beta')\cap\Z\ne\varnothing\}}.
\]
The sequence has period four if $\delta=0$ and period three if
$\delta=1$. By column orthogonality it converges strongly to
zero as $k\to+\infty$. Thus $A_k=0$ for every $k$. This proves
commutation by decomposing $E$ along the row of $x$.

By Lemma~\ref{lem:pb-guides}, any two 2-curves meeting twice lie in
such a disk $U$. For each boundary image $d$, the blocks
$E_{U,V}$ sum to $Q$ and reduce the rows for $x,y$ in this
corner, since each is a subsum of each of the two rows.
Finally $\sum_d q_{c,d}=1$, and all these boundary projections
commute with both rows. This proves \eqref{eq:pb-adjacent}.
\end{proof}

\subsection{A cycle and one diagonal}\label{sec:pb-cycle}

\begin{proposition}\label{prop:pb-cycle}
There exist $f\in\Modpm(S)$ and a projection $P\in R(\mathcal D)'$
such that
\begin{equation}\label{eq:pb-orient}
 0<\Tr_{\mathcal D}(P)\leqslant1,\qquad
 [P,L(u_g\otimes u_{fgf^{-1}})]=0,\, \text{ for all }\, g\in\Gamma.
\end{equation}
\end{proposition}

\begin{proof}
\step{Choosing the projection}
We identify arcs with 2-curves as in Lemma~\ref{lem:pb-guides}. Choose a
simple closed curve through all $m$ punctures, in cyclic order
$p_1,\ldots,p_m$. Its edges $a_i$ join $p_i$ to $p_{i+1}$
with indices taken modulo $m$. Denote this cycle of arcs by $A$.
Each of its two faces is a disk with no punctures in its interior.
A \emph{diagonal} is an arc in one face joining nonconsecutive
vertices. Choose one such diagonal $e$, and let $F=A\cup\{e\}$.

All pairs in $F$ have disjoint interiors. Their 2-curves therefore
have intersection zero or two. By \eqref{eq:pb-adjacent} and
Proposition~\ref{prop:pb-comparison}, all entries in any two of these rows commute.
By \eqref{eq:full} we can choose $X_a$ for $a\in F$ such that
\begin{equation}\label{eq:pb-atom}
       0\ne P=\prod_{a\in F}q_{a,X_a}\in R(\mathcal D)'.
\end{equation}
The $X_a$ are distinct 2-curves. Their arcs have the same
endpoint incidences and may be realized with disjoint interiors.
Indeed nonconsecutive edges of $A$ have disjoint endpoint sets,
while consecutive ones share exactly one endpoint. In the target
the two neighbors of each edge must meet its different endpoints,
since the neighbors are disjoint. The successive shared endpoints
are all distinct, again by disjointness of nonconsecutive edges.
Thus the target edges form a simple cycle through all $m$ punctures.

The endpoints of a diagonal are determined by the cycle edges
incident to it. These are the two pairs of consecutive edges
at its endpoints. As a subgraph of the cycle the four edges form
either two paths of length two or one path of length four.
In the second case the first two and the last two must be paired.
Here we use $m\geqslant6$. The target of $e$ therefore has the
prescribed endpoints and lies in a single face. Match the two
cycles and choose the correspondence of the faces which sends
the face of $e$ to that of $X_e$. Extending over the two disks
gives a homeomorphism, possibly reversing orientation, with
mapping class $f\in\Modpm(S)$ and $fa=X_a$ for every $a\in F$.
In particular $f$ normalizes $\Gamma$.

\step{Determining the images of the diagonals}
We say that $P$ determines an arc $b$ if $P\leqslant q_{b,fb}$.
It determines the cycle and $e$. For any diagonal $b$ and
any $B$ with $Pq_{b,B}\ne0$, we have
\begin{equation}\label{eq:pb-propagate}
       q_{a,fa}q_{b,B}\ne0,\, \text{ for all arcs }\, a\text{ determined by }P.
\end{equation}
Indeed $P=Pq_{a,fa}$. This argument does not require $P$ to
commute with $q_{b,B}$. Using the cycle edges in
\eqref{eq:pb-propagate} and applying \eqref{eq:pb-adjacent} and
\eqref{eq:incidence} as above, the endpoints of $B$ are prescribed.
By Lemma~\ref{lem:pb-guides}, the arc $B$ can be realized simultaneously
with the image cycle, with disjoint interiors.
\clarification{Indeed, realize the punctured sphere as the double of
an ideal $m$-gon, with the edges of the image cycle given by the
sides of the polygon. Since ideal geodesics realize minimal
intersection, the geodesic representative of $B$ misses all these
sides in its interior and hence lies in a single face.} Thus the only two
possibilities for $B$ are the diagonals with these endpoints in
the two faces.
They are distinct since their union separates two nonempty sets
of other vertices. Once one diagonal on a given endpoint pair
is determined, the diagonal on the opposite face is determined
as well, by column orthogonality and the row sum.

Suppose that $a$ is a determined diagonal and that the endpoints
of $a$ and $b$ alternate around the cycle. In the same face the
arcs cross once, and in opposite faces they are disjoint. In the
first case the crossing is minimal by the bigon criterion, since
the endpoints are distinct. Thus exactly one of the candidates for
$B$ has the required disjointness relation to $fa$. By
\eqref{eq:pb-propagate} and \eqref{eq:incidence} only $B=fb$ can
survive. See Figure~\ref{fig:pb-cycle} for $m=6$. Summing
$Pq_{b,B}$ over the row gives $P=Pq_{b,fb}$.

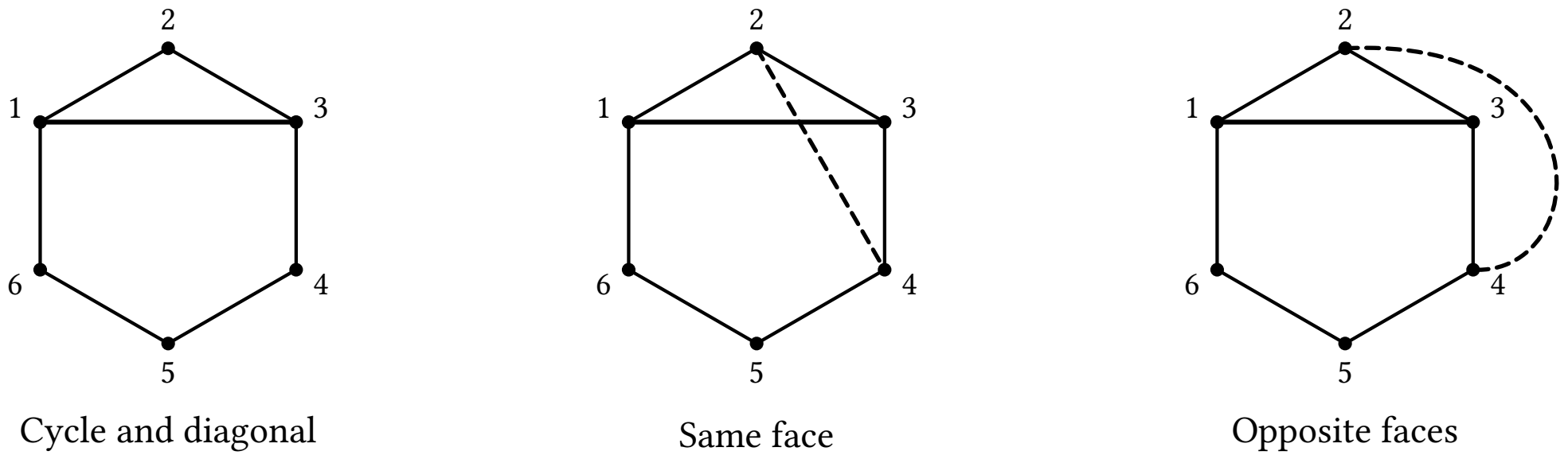
\begin{figure}[htbp]
\markadditions
\centering
\begin{tikzpicture}[scale=1.04, line cap=round, line join=round]
\ifshowchanges
  \colorlet{ink}{black}
  \colorlet{old}{black}
  \colorlet{new}{black}
\else
\definecolor{ink}{RGB}{42,56,72}
\definecolor{old}{RGB}{0,106,115}
\definecolor{new}{RGB}{172,76,24}
\fi
\foreach \offset/\idx in {0/1,4.7/2,9.4/3}{
\begin{scope}[shift={(\offset,0)}]
\foreach \i in {1,...,6} {
 \coordinate (v\i) at ({150-60*(\i-1)}:1.18);
}
\draw[ink,thick] (v1)--(v2)--(v3)--(v4)--(v5)--(v6)--cycle;
\draw[old,line width=1.15pt] (v1)--(v3);
\ifnum\idx=2
  \draw[new,line width=1pt,densely dashed] (v2)--(v4);
\fi
\ifnum\idx=3
  \draw[new,line width=1pt,densely dashed] (v2) .. controls (2.12,1.28) and (1.98,-.64) .. (v4);
\fi
\foreach \i in {1,...,6}{
 \fill[ink] (v\i) circle (1.55pt);
 \node[font=\footnotesize,ink] at ({150-60*(\i-1)}:1.41) {$\i$};
}
\ifnum\idx=1 \node[ink] at (0,-1.90) {\small Cycle and diagonal};\fi
\ifnum\idx=2 \node[ink] at (0,-1.90) {\small Same face};\fi
\ifnum\idx=3 \node[ink] at (0,-1.90) {\small Opposite faces};\fi
\end{scope}}
\end{tikzpicture}
\caption{Two diagonals on the six-punctured sphere.
The endpoints of the arcs joining $1$ to $3$ and $2$ to $4$
alternate. The two arcs are disjoint precisely when they lie in
opposite faces.}
\label{fig:pb-cycle}
\end{figure}

The graph of unordered diagonal endpoint pairs, joined when the
endpoints alternate, is connected. The short diagonals
$\{p_{i-1},p_{i+1}\}$ form a connected cycle in this graph,
and every diagonal with endpoint $p_i$ alternates with
$\{p_{i-1},p_{i+1}\}$. Starting with $e$, we conclude that
$P$ determines all diagonals in both faces.

\step{Moving the cycle}
Suppose $P$ determines a cycle through all punctures and all
its diagonals. A half-twist, or its inverse, along any edge of
this cycle fixes that edge as an unoriented arc and fixes the
nonincident edges. The two incident edges become diagonals of
the old cycle. Indeed, in a small neighborhood of the chosen edge
each new arc follows its old arc and then the chosen edge,
bypassing the old common endpoint on one side. It can be pushed
into the corresponding face. Thus $P$ determines the new cycle.
It also determines a diagonal of that cycle. Choose an old diagonal
avoiding both endpoints of the chosen edge, for instance the one
from $p_{i+2}$ to $p_{i+4}$ for the edge $p_i p_{i+1}$ in the
current cyclic order. It is fixed by the half-twist and remains
a diagonal. The preceding argument now gives all the diagonals
of the new cycle.

Let $H_a$ denote the half-twist about an edge of the original cycle.
For $s\in\Mod(S)$ the move from $sA$ to $sH_a^{\pm1}A$ is
the half-twist $H_{sa}^{\pm1}$ on the current cycle. Inducting
on words, since the $H_a$ generate $\Mod(S)$ and this group
is transitive on $\two$, we obtain
\begin{equation}\label{eq:pb-alltwo}
                   P\leqslant q_{x,fx},\, \text{ for all }\, x\in\two.
\end{equation}
Notice that we have only used the action of half-twists on arcs.
All applications of \eqref{eq:cov} involve elements of $\Gamma$.

\step{Invariance and trace}
For $g,h\in\Gamma$ write $W_{g,h}=L(u_g\otimes u_h)$.
For each $g\in\Gamma$ we have $fgf^{-1}\in\Gamma$, so by
\eqref{eq:cov}, \eqref{eq:pb-atom} and \eqref{eq:pb-alltwo},
\[
 W_{g,fgf^{-1}}P W_{g,fgf^{-1}}^*
    =\prod_{a\in F}q_{ga,fga}\geqslant P.
\]
Applying the same inequality to $g^{-1}$ gives equality.

The pointwise stabilizer of $A$ in $\Gamma$ is trivial. Indeed,
an essential curve disjoint from all its 2-curves cannot separate
the two endpoints of any edge. All punctures would have to lie on
one side, a contradiction. Hence the family fills $S$, so its pure
stabilizer is finite and torsion-free. For $g\ne1$ choose $a\in A$
with $ga\ne a$. We have $P\leqslant q_{a,fa}$ and
$W_{g,1}P W_{g,1}^*\leqslant q_{ga,fa}$. By column orthogonality
$P\perp W_{g,1}P W_{g,1}^*$. It follows that $(W_{g,1}^*P W_{g,1})_{g\in\Gamma}$ are pairwise
orthogonal. Since $(t,1)$, $t\in\Lambda$, represent the left
cosets of the diagonal subgroup of $\Lambda\times\Lambda$,
\begin{equation}\label{eq:pb-diagtrace}
 \Tr_{\mathcal D}(P)
 =\sum_{t\in\Lambda}\|P\widehat{v_t\otimes1}\|_2^2
 =\sum_{g\in\Gamma}\|P\widehat{u_g\otimes1}\|_2^2
 =\sum_{g\in\Gamma}
   \langle W_{g,1}^*PW_{g,1}\widehat1,\widehat1\rangle
 \leqslant1.
\end{equation}
The middle equality uses two orthonormal bases of the same
subspace $L^2(\M\otimes1)$. This proves \eqref{eq:pb-orient}.
\end{proof}

\subsection{Conclusion of the proof of Theorem~\ref{thm:braid}}
Let $f$ and $P$ be as in Proposition~\ref{prop:pb-cycle}. Since
$\Gamma$ is normal in $\Modpm(S)$, we may consider the subgroup
\[
 \mathscr G=\{(g,fgf^{-1})\mid g\in\Gamma\}
 \leqslant\Gamma\times\Gamma.
\]
By \eqref{eq:pb-orient}, we have
\[
 0\ne P\in L(\vN(\mathscr G))'\cap R(\mathcal D)',\qquad
 \Tr_{\mathcal D}(P)\leqslant1.
\]
Thus Theorem~\ref{thm:popa}(2) gives
$\vN(\mathscr G)\prec_\N\mathcal D$. The projection of
$\mathscr G$ onto the first coordinate is $\Gamma$. Hence,
as in Step~\ref{stage:10}, Proposition~\ref{prop:height} gives
\[
 \inf_{g\in\Gamma}h_\Lambda(u_g)>0.
\]
By \cite[Theorem~3.1]{IPV}, there exist a group isomorphism
$\delta:\Gamma\to\Lambda$, a character $\chi:\Gamma\to\T$ and
a unitary $z\in\U(\M)$ such that
$u_g=\chi(g)zv_{\delta(g)}z^*$ for all $g\in\Gamma$.
Applying $\theta$ and setting $w=\theta(z)$, we obtain
\[
 \theta(u_g)=\chi(g)w\lambda_{\delta(g)}w^*,\, \text{ for all }\, g\in\Gamma.
\]
This completes the proof of Theorem~\ref{thm:braid}.\hfill$\square$

\section{Proof of Theorem~\ref{thm:full-braid}}\label{sec:full-braid}

Let $S=S_{0,n+1}$, where $n\geqslant5$, and fix a puncture $p_\infty$ of $S$.
Capping the boundary of the punctured disk by a disk with marked point
$p_\infty$ gives the identification \cite[Section~9.2]{FM}
\[
 \Gamma=B_n/\mathcal Z(B_n)\cong\Stab_{\Mod(S)}(p_\infty).
\]
Thus $\Gamma_0=\PMod(S)$ is a normal subgroup of $\Gamma$ of index $n!$.
We take all stabilizers in $\Gamma$ and write
$G_a^0=G_a\cap\Gamma_0$ and $G_E^0=G_E\cap\Gamma_0$.
We explain the changes needed in the proof of Theorem~\ref{thm:braid}.

\step{Curve stabilizers}
All the assertions of Lemma~\ref{lem:pb-surface}(2) hold for $\Gamma$.
Indeed, the orbits of $\Gamma_0$ and $G_a^0$ can only increase
upon passing to $\Gamma$ and $G_a$, respectively. Also $G_a^0$
is nonamenable, and the assertions about twists follow from the
conjugacy formula and \eqref{eq:twist-estimate}.
If $a$ bounds a twice-punctured disk missing $p_\infty$, let
$\widetilde D_a=\langle H_a\rangle$, where $H_a$ is the positive
half-twist about the arc corresponding to $a$. Otherwise put
$\widetilde D_a=D_a$. We claim that
\begin{equation}\label{eq:full-braid-FC}
 \FC_{G_a}(\Gamma)=\widetilde D_a\leqslant\mathcal Z(G_a),\qquad
 \Q_a'\cap\vN(\Gamma)=\vN(\widetilde D_a).
\end{equation}
Whenever $H_a$ is defined, we have $H_a^2=T_a$ and every element
of $G_a$ preserves the unique isotopy class of the joining arc in
the twice-punctured disk. Hence $H_a$ is central in $G_a$. Conversely, an element
$h\in\FC_{G_a}(\Gamma)$ commutes with a nonzero power of each
$T_b$ with $i(a,b)=0$. Thus $h$ fixes $a$ and every curve
disjoint from $a$. It preserves both sides of $a$ since it fixes
$p_\infty$. On each capped side with at least three original
punctures it fixes the new puncture $p$ and every curve. For each
original puncture $x$ on that side, consider a curve enclosing
$p$ and $x$. As $p$ is fixed, the partition associated with this
curve forces $h$ to fix $x$. The only possible permutation left
is the exchange of two punctures in a twice-punctured disk missing
$p_\infty$. After multiplying by $H_a^{-1}$ if necessary, we obtain
an element of $\Gamma_0$ with finite $G_a^0$-conjugacy class. By
Lemma~\ref{lem:pb-surface}(3) this element belongs to $D_a$.
This proves \eqref{eq:full-braid-FC} by the Fourier support
observation in Section~\ref{sec:oa}.

In particular, $\Gamma$ is icc. Indeed, an element with finite
conjugacy class belongs to $\widetilde D_a$ for every $a$, and
for two distinct 2-curves whose small disks contain $p_\infty$
these groups are the corresponding twist groups and intersect
trivially.

\step{Relative solidity}
Let $\theta$ be as in Theorem~\ref{thm:full-braid} and use the
notation of Section~\ref{sec:pb-loc}. We first verify
Proposition~\ref{prop:pb-cover} for $\Gamma$. Put
$G=\Gamma\times\Gamma$, $G_0=\Gamma_0\times\Gamma_0$ and
$\N_0=\vN(G_0)$. Denote by $U_r$, $r\in G$, the canonical
unitaries of $\N=\vN(G)$. Writing $G=\bigsqcup_{i=1}^k r_iG_0$,
left multiplication on $\bigoplus_i U_{r_i}L^2(\N_0)$ gives the embedding
\[
 \Psi:\N\to M_k(\N_0),\qquad
 \Psi(x)_{ij}={\mathbb E}_{\N_0}(U_{r_i}^*xU_{r_j}),\, \text{ for all }\, x\in\N.
\]
Let $\PP\subset\N$ be a unital diffuse von Neumann subalgebra with
nonamenable relative commutant. Then $\Psi(\PP)'\cap M_k(\N_0)$
contains $\Psi(\PP'\cap\N)$ and is nonamenable. Apply \cite[Corollary~5.17]{Ch} as in the
proof of Proposition~\ref{prop:pb-cover}, using the same lift of
$\Gamma_0$ in both coordinates and the trivial action on the
amenable algebra $M_k(\C)$. Exactness of $G_0$ gives the required
local reflexivity. The argument there for the stabilizers upstairs
gives $\Psi(\PP)\prec_{M_k(\N_0)}M_k(\vN(K))$, where
$K=G_a^0\times\Gamma_0$ or $K=\Gamma_0\times G_a^0$ for some $a\in\CC$.
For $x\in\N$ we have
\[
 {\mathbb E}_{\vN(K)}(y\Psi(x)_{ij}z)
 ={\mathbb E}_{\vN(K)}(yU_{r_i}^*xU_{r_j}z),\, \text{ for all }\, y,z\in\N_0.
\]
If $\PP\nprec_\N\vN(K)$, applying $\Psi$ to the sequence given by
Theorem~\ref{thm:popa}(4) and using this identity entry by entry
would give $\Psi(\PP)\nprec_{M_k(\N_0)}M_k(\vN(K))$, a contradiction.
Enlarging the target gives the assertion.

\step{Detection of the twist groups}
Argue as in the proof of Lemma~\ref{lem:pb-pair}. Under the
assumption that $z_d\pi(g)z_d=0$ for every $d\in\two$ and $g\notin G_a$,
all the $z_d$ coincide with a nonzero projection $z$ satisfying
$\Tr_{\B_{G_a}}(z)\leqslant1$. Since the twists about 2-curves generate
$\Gamma_0$, we have $z\in L(\Delta(\vN(\Gamma_0)))'$. Thus
\[
 0\ne\sum_{r\Gamma_0\in\Gamma/\Gamma_0}
 L(\Delta(u_r))zL(\Delta(u_r))^*
 \in L(\Delta(\M))'\cap R(\B_{G_a})'.
\]
This positive operator has $\Tr_{\B_{G_a}}$-trace at most
$[\Gamma:\Gamma_0]$, giving the same contradiction to
Lemma~\ref{lem:slice}(1). The rest of the proof, including the
passage to a finite-index subgroup using subsurface projection,
gives \eqref{eq:pb-mass}.

Define $\mathscr F$ as in Section~\ref{sec:pb-twist}, using the
group unitaries of $\Lambda$ in $\M$. By \eqref{eq:virtual-mass},
\[
 K\in\mathscr F\quad\Longleftrightarrow\quad
 K\cap\Gamma_0\in\mathscr F,\, \text{ for all }\, K\leqslant\Gamma.
\]
Choose $C$ as in Proposition~\ref{prop:pb-detection}. If $C$ is
not a pants decomposition, take $H=G_C^0$ and the same set $E$
of curves incident to components of positive complexity. Otherwise
$G_C^0=T_C$ and we choose $E$ minimal with $H=T_E\in\mathscr F$.
In both cases take $J=J_E=\{s\in\Gamma\mid sE=E\}$.
For $s\notin J_E$ the proof of Lemma~\ref{lem:multicurve}(1)
applies in the first case since $H$ preserves the components and
cut sides and $sHs^{-1}$ fixes $sC$ pointwise. In the second case
$H\cap sHs^{-1}=T_{E\cap sE}$ as before. Thus maximality of $C$
in the first case and minimality of $E$ in the second give
\eqref{eq:pb-smallmeet}.

Lemma~\ref{lem:pb-move} uses only the centrality of $D_c$ in $G_c$
and the Fourier estimates of Step~\ref{stage:4}. Choose all the
$l_i$ in $G_c^0$ as in Proposition~\ref{prop:pb-detection}.
For $h=l_j^{-1}l_i$ given by that lemma we get
\[
 \mathscr F\ni (J_E\cap hJ_Eh^{-1})\cap\Gamma_0
 =G_E^0\cap hG_E^0h^{-1}\leqslant G_e^0\cap G_{he}^0,\, \text{ for all }\, e\in E.
\]
Here we used that a pure mapping class preserving $E$ fixes each
member of $E$. If $C$ contains no 2-curve, the choice of the two
leaf edges $c,e$ in Proposition~\ref{prop:pb-detection} and
Lemma~\ref{lem:pb-oneside} give $G_e^0\cap G_{he}^0\leqslant
G_c^0\cap G_d^0$ for a 2-curve $d$ disjoint from $c$, contradicting
the choice of $C$. If $C$ is a pants decomposition and $E=\{x\}$, then
$H=D_x$. In all other cases, taking $c\in C\cap\two$ and
$e\in E\setminus\{c\}$ as in that proof, we obtain
$G_e^0\cap G_{he}^0=D_c$. Thus $D_x\in\mathscr F$ for some $x\in\CC$. For a 2-curve $d\ne x$
disjoint from $x$, apply Lemma~\ref{lem:pb-move} with $H=D_x$,
$J=G_x$ and $c=d$. Taking the $l_i$ in $G_d^0$ so that any two
of the $l_i x$ fill the positive-complexity side of $d$, we obtain
\[
 \mathscr F\ni (G_x\cap G_{hx})\cap\Gamma_0=G_x^0\cap G_{hx}^0=D_d.
\]
Connectedness gives \eqref{eq:pb-twistdetected} for all 2-curves.

\step{Comparison of curves}
We keep $\A_a=\vN(D_a)$ for every $a$. For a curve $d$ choose
the filling pairs of 2-curves $a_i$ as in
Proposition~\ref{prop:pb-comparison} and put $J=\bigcap_iG_{a_i}$.
By uniqueness of the common disjoint curve and
Lemma~\ref{lem:pb-filling}(2),
\[
 \widetilde D_d\leqslant J\leqslant G_d,\qquad
 J\cap\Gamma_0=D_d,\qquad [J:D_d]<\infty.
\]
Indeed, a half-twist about $d$, when defined, is supported in the
twice-punctured disk disjoint from the filling pairs. Thus
$\Q_d'\cap\M\subset\mathcal Z(\vN(J))$ by \eqref{eq:full-braid-FC}.

In Step~\ref{stage:5} we still take $X_i\in\U(\A_{a_i}^\Om)$.
In \eqref{eq:joint} we now have $b_i\in\vN(\widetilde D_{a_i})^+$
by \eqref{eq:full-braid-FC}. If $i(a_i,a_j)>0$, then
$\widetilde D_{a_i}\cap G_{a_j}=\{1\}$, since the square of every
nontrivial element of $\widetilde D_{a_i}$ is a nonzero power of
$T_{a_i}$. Hence $\mathbb E_{\Q_{a_j}}(b_i)=\tau(b_i)1$.
For disjoint curves we have $\widetilde D_{a_i}\leqslant G_{a_j}$
by disjointness of supports. This proves \eqref{eq:positive}
as before. We can therefore apply Steps~\ref{stage:5}--\ref{stage:8}
with the finite-index inclusion $D_d\leqslant J$ as in the
closed surface case. In the last part of Step~\ref{stage:8} we
use pure translates and connectedness of the graph of 2-curves
as in Proposition~\ref{prop:pb-comparison}. The common row sum
for 2-curves is invariant under $\Gamma$ in the first coordinate
since $\Gamma$ preserves $\two$. This gives all the conclusions
of Proposition~\ref{prop:pb-comparison}.

\step{The lower bound on the height}
Lemma~\ref{lem:pb-adjacency} applies without change. The construction
of the cycle and the argument determining the images of its diagonals
in Proposition~\ref{prop:pb-cycle} give \eqref{eq:pb-alltwo} as before. Thus we obtain $f\in\Modpm(S)$ and a nonzero
projection $P\in R(\mathcal D)'$ as in \eqref{eq:pb-atom} satisfying
$P\leqslant q_{x,fx}$ for every 2-curve $x$. An element of $\Gamma$
fixing all the edges of the cycle preserves each unordered pair
of endpoints. Intersecting consecutive pairs shows that it fixes
every puncture. It therefore belongs to $\Gamma_0$ and is trivial
by the proof of Proposition~\ref{prop:pb-cycle}. Thus
\eqref{eq:pb-diagtrace} gives $\Tr_{\mathcal D}(P)\leqslant1$.

We do not know at this point that $f$ fixes $p_\infty$. Since
$f$ normalizes $\Gamma_0$,
the invariance argument of Proposition~\ref{prop:pb-cycle} gives
\[
 P\in L(\vN(\mathscr G))',\qquad
 \mathscr G=\{(g,fgf^{-1})\mid g\in\Gamma_0\}\leqslant\Gamma\times\Gamma.
\]
By Theorem~\ref{thm:popa}(2) we have $\vN(\mathscr G)\prec_\N\mathcal D$.
Applying the estimate in the proof of
Proposition~\ref{prop:height}, $(3)\Rightarrow(4)$, to the
elements of $\mathscr G$ gives $\inf_{g\in\Gamma_0}h_\Lambda(u_g)>0$.

If $h_\Lambda(u_{g_j})\to0$ for some sequence in $\Gamma$, passing
to a subsequence we may write $g_j=rk_j$ with $r\in\Gamma$ fixed
and $k_j\in\Gamma_0$. For every finite sum $x=\sum_{s\in F}c_s v_s$
we have
\[
 h_\Lambda(u_{k_j})\leqslant
 \|u_r^*-x\|_2+\Big(\sum_{s\in F}|c_s|\Big)h_\Lambda(u_{g_j}).
\]
Approximating $u_r^*$ in $\|\cdot\|_2$ gives $h_\Lambda(u_{k_j})\to0$,
a contradiction. Thus $\inf_{g\in\Gamma}h_\Lambda(u_g)>0$ and
Proposition~\ref{prop:height} yields Theorem~\ref{thm:full-braid}.\hfill$\square$
\end{additions}

\medskip
\noindent\begin{minipage}{\linewidth}
\small
\textbf{Ionuț Chifan} and \textbf{Zachary Flood}\\
Department of Mathematics, The University of Iowa, 14 MacLean Hall, Iowa City, IA 52242-1419, USA\\
\href{mailto:ionut-chifan@uiowa.edu}{\texttt{ionut-chifan@uiowa.edu}}\qquad
\href{mailto:zachary-flood@uiowa.edu}{\texttt{zachary-flood@uiowa.edu}}

\medskip
\textbf{Yuhei Suzuki}\\
Department of Mathematics, Faculty of Science, Hokkaido University, Kita 10, Nishi 8, Kita-ku,\\
Sapporo, Hokkaido 060-0810, Japan\\
\href{mailto:yuhei@math.sci.hokudai.ac.jp}{\texttt{yuhei@math.sci.hokudai.ac.jp}}
\end{minipage}

\end{document}